\documentclass[11 pt]{article}
\usepackage{amssymb, amsmath, amsfonts,amsthm}
\usepackage[a4paper,vmargin={3.5cm,3.5cm},hmargin={2.5cm,2.5cm}]{geometry}
\usepackage{mathrsfs} 
\usepackage[usenames,dvipsnames,svgnames,table]{xcolor}
\usepackage{url} 
\usepackage{enumitem} 
\setlist[enumerate,1]{label={(\roman*)}}
\usepackage{bbm} 
\usepackage{mathtools} 
\mathtoolsset{showonlyrefs}
\usepackage[normalem]{ulem}
\usepackage{tikz}
\usetikzlibrary{arrows.meta}

\usepackage{setspace}
\usepackage[colorlinks,
linkcolor=Blue,
anchorcolor=red,
citecolor=RoyalPurple,
]{hyperref} 

\usepackage{titlesec} 
\titleformat{\section}[block]
{\normalfont \large\bfseries}
{\thesection}{1.2em}{\bfseries}
\titleformat{\subsection}[block]
{\normalfont \normalsize \bfseries}
{\thesubsection}{0.9em}{\bfseries}
\titlespacing{\paragraph}{%
	0pt}{
	0.5\baselineskip}{
	1em}

\makeatletter
\def\th@plain{%
	\thm@notefont{}
	\itshape 
}
\def\th@definition{%
	\thm@notefont{}
	\normalfont 
}
\makeatother

\newtheorem{theorem}{Theorem}[section]
\newtheorem{corollary}[theorem]{Corollary}
\newtheorem{lemma}[theorem]{Lemma}
\newtheorem{proposition}[theorem]{Proposition}
\newtheorem{remark}[theorem]{Remark}

\newtheorem{definition}[theorem]{Definition}
\numberwithin{equation}{section}

\newtheorem{assumption}[theorem]{Assumption}

\newcommand{\ee}{\mathrm{e}} 
\newcommand{\NN}{\mathbb{N}}

\newcommand{\RR}{\mathbb{R}}
\newcommand{\ind}[1]{\mathbbm{1}_{\left\{ #1 \right\} } } 
\newcommand{\dd}{\mathrm{d}} 

\newcommand{\EE}{\mathbb{E}} %
\newcommand{\PP}{\mathbb{P}} 

\newcommand{\Pc}{\mathcal{P}} %
\newcommand{\Fc}{\mathcal{F}}
\newcommand{\Gc}{\mathcal{G}} 
\newcommand{\Zc}{\mathcal{Z}} %
\newcommand{\Uc}{\mathcal{U}} %

\newcommand{\eqdis}{\overset{d}{=}}

\newcommand{\Xs}{\mathbf{X}} %
\newcommand{\Ys}{\mathbf{Y}} %
\newcommand{\xs}{\mathbf{x}} %
\newcommand{\ys}{\mathbf{y}} %

\newcommand{\fx}{\mathbf{x}} %

\usepackage{xcolor}

\newsavebox{\mathstrikebox}

\title{\textsc{Branching L\'evy processes with selection}}
\author{%
    Ruiqi Ding\textsuperscript{1,2}
    \and
    Quan Shi\textsuperscript{1}%
}
\date{\today}
\begin{document}
	\maketitle
    \begingroup
\renewcommand{\thefootnote}{}
\footnotetext[0]{%
    \parbox[t]{0.95\linewidth}{%
        \raggedright
        \textsuperscript{1}\,State Key Laboratory of Mathematical Sciences, Academy of Mathematics and Systems Science, Chinese Academy of Sciences, Beijing, China.\\
        \textsuperscript{2}\,School of Mathematical Sciences, University of Chinese Academy of Sciences, Beijing, China.\\[2pt]
        \nolinkurl{dingruiqi@amss.ac.cn
} (Ruiqi Ding)\qquad
        \nolinkurl{quan.shi@amss.ac.cn
} (Quan Shi)%
    }%
}
\endgroup
	\begin{abstract}
    Building on the branching L\'evy processes of Bertoin and Mallein \cite{Ber16, BeM18} which allow infinite branching rate, we construct a selected version by keeping only the $N$ rightmost particles after each reproduction event.  The process is obtained as the local limit of truncated systems, in a setting that goes beyond the usual exponential-integrability assumptions of \cite{Ber16, BeM18}. 
    We characterize when the system has a finite asymptotic linear velocity $v_N^{\mathrm{BLP}}$ with a necessary and sufficient condition. 
    Moreover, under suitable integrability assumptions  and $\alpha$-stable spine assumptions, we establish Brunet--Derrida behaviour in the form
\[
    v_N^{\mathrm{BLP}}\sim -C^*\frac{\mathscr{L}(\log N)}{(\log N)^\alpha},
\]
where $\mathscr{L}$ is slowly varying and $\alpha\in(0,2]$ is the stable index. 
To establish this result, we develop the coupling between $N$-BLPs and a BLP killed below a linear space barrier.
	\end{abstract}

\section{Introduction}
The study of branching-selection particle systems is motivated in part
by the work of Brunet and Derrida~\cite{BD97,BD01} on front propagation
for equations of Fisher--Kolmogorov--Petrovsky--Piskunov (F-KPP) type. Through
cutoff approximations or a noisy version, they highlight the influence of particle discreteness and fluctuations
near the leading edge on the propagation speed. More precisely, they predicted that a finite population of size $N$ slows the front by a correction of order $(\log N)^{-2}$. This Brunet--Derrida prediction was later rigorously proved  for the class of noisy F-KPP equation by Mueller, Mytnik and Quastel~\cite{MMQ11}.

This viewpoint motivated the study of stochastic branching-selection systems, which provide a microscopic setting for investigating the Brunet--Derrida prediction. 
In the $N$-branching random walk
($N$-BRW), introduced and studied by Brunet and
collaborators~\cite{BDMM07},   at each generation every particle independently produces a random family of offspring
whose positions are given relative to their parent's position and only the $N$ rightmost particles are retained. The population
therefore combines spatial spread and reproduction with competition for
a fixed number of places. For a class of binary $N$-BRWs,
B\'erard and Gou\'er\'e~\cite{BG10} proved that
\[
 v_\infty^{\mathrm{BRW}}-v_N^{\mathrm{BRW}}
 \sim \frac{c_2}{(\log N)^2},
 \qquad N\to\infty,
\]
 where $v_N^{\mathrm{BRW}}$ is the common asymptotic speed
of the~$N$ particles in $N$-BRW,
$v_\infty^{\mathrm{BRW}}$ is the asymptotic speed of the
rightmost particle in BRW (without selection),  and $c_2>0$. This justifies the Brunet--Derrida prediction. 
Mallein~\cite{Ma2018a} extended this result to branching random walks
whose spine belongs to the domain of
attraction of an $\alpha$-stable law. In that setting, the correction has
order $L_*(\log N)/(\log N)^\alpha$, with $\alpha\in(0,2]$ and $L_*$
slowly varying.
In continuous time, $N$-branching Brownian motion ($N$-BBM) combines
independent Brownian motions with reproduction at exponential times and
the removal of the leftmost particles whenever the population exceeds
$N$. It is a prototype for noisy F-KPP fronts, sharing the mechanisms
of reproduction, dispersal and finite-population competition.
Maillard~\cite{Mai16} established a limit theorem for its front
fluctuations on the time scale $(\log N)^3$, with a centering that
contains the Brunet--Derrida speed correction. 

The present paper studies this question for branching L\'evy processes
(BLPs) introduced by~\cite{Ber16,BeM18}, allowing
nonlocal displacements, dependence between displacement and reproduction,
and notably infinite birth rate, such that in any finite time there are infinitely many branching events. 
We incorporate selection into this framework and construct
\emph{$N$-branching L\'evy processes}, abbreviated as $N$-BLPs. 
Informally speaking, selection keeps the population size fixed by always retaining the $N$ rightmost particles in the particle system. 
Our aims are twofold. First, we seek to extend the branching L\'evy framework by constructing these selected systems under weaker assumptions and understanding the effect of selection in the presence of an infinite birth rate. Second, we aim to   characterize when their asymptotic speed exists and determine its leading correction
as $N\to\infty$, thereby extending the study of $N$-BBM and $N$-BRW to this setting.

\subsection{The model and its construction}\label{sec:intro_construct}

We briefly describe the dynamics, referring to
Section~\ref{sec:construction_N_BLP} for the precise construction. Let us first recall the BLP (without selection) introduced in \cite{Ber16,BeM18}. 
 To this end,
we consider the space $\mathcal{P}$ of non-increasing sequences $\xs$ on $[-\infty,\infty)$ whose coordinates converge to $-\infty$, i.e.\ 
\begin{equation}\label{eq:SpaceP}
\mathcal{P} = \left\{ \xs=(x_1, x_2,\ldots) \in [-\infty,\infty)^\NN : x_1\ge x_2\ge \cdots \text{ and } \lim_{n \to \infty} x_n = -\infty \right\}.     
\end{equation}
Finite sequences are included in $\Pc$ by filling up with coordinates equal to $-\infty$.  We equip $\mathcal{P}$ with the metric
\[
    d(\mathbf{x},\mathbf{y})
    := \sup_{i\ge1}\bigl|e^{x_i}-e^{y_i}\bigr|, \qquad \mathbf{x},\mathbf{y} \in \mathcal{P},
\]
with the convention $e^{-\infty}=0$.
\footnote{This gives the same topology as
in \cite{BCR24}, which is weaker than the exponentially weighted
topology used in \cite{BeM18} on their common domain.}

A BLP is a continuous-time particle system characterized by a triplet~$(\sigma^2,a,\Lambda)$, where~$\sigma^2\ge0$ is the Gaussian coefficient, $a\in\RR$ is the drift and~$\Lambda$ is a $\sigma$-finite measure on~$\Pc$.
 More precisely, 
each particle moves according to a L\'evy process with characteristic
triplet $(\sigma^2,a, \Lambda(\dd x_1,\Pc))$, where the L\'evy measure is the first coordinate marginal of $\Lambda$. The particle's jumps and reproduction events, which may occur
separately or simultaneously, are recorded by a single Poisson
point process on~$(0,\infty)\times\Pc$ with intensity~$\dd t\,\Lambda(\dd\xs)$. At each atom~$(t,\xs)$, the particle jumps from its current
position~$y$ to~$y+x_1$ and gives birth to one child at~$y+x_i$
for each~$i\ge2$ with~$x_i>-\infty$.
 The children particles then evolve in the same way independently of each other.

The BLP construction assumes that, 
\begin{equation}\label{eq:assumption-LevyMeasure}
    \int_{\Pc}(1\wedge x_1^2)\,\Lambda(\dd\xs)<\infty, 
\end{equation}
which is the requirement for L\'evy measure, 
and additionally, for some 
$\theta\ge0$,
\begin{equation}\label{eq:intro-exponential}
 \int_{\Pc}\bigg(
 e^{\theta x_1}\ind{x_1>1}
 +\sum_{j\ge2}e^{\theta x_j}\ind{x_j>-\infty}
 \bigg)\Lambda(\dd\xs)<\infty.
\end{equation}
This condition ensures that the expected total exponential weight is finite, thereby controlling the number of particles above any fixed level in the unrestricted system~\cite{BeM18}. Without \eqref{eq:intro-exponential}, such local finiteness is not guaranteed. Moreover, under these two conditions, \cite{BeM18} characterizes BLPs as precisely the $\mathcal{P}$-valued c\`adl\`ag processes satisfying the branching property and an exponential integrability condition (see Section~\ref{subsec:pre}). BLPs thus provide a general framework encompassing branching Brownian motion, continuous-time branching random walks~\cite{Uch82}, and (the logarithmic representations of) homogeneous fragmentation~\cite{BeR05} and compensated fragmentation processes~\cite{Ber16}.

For the $N$-BLP, we incorporate the selection mechanism in the same way as $N$-BRW or $N$-BBM: after each branching event characterised by $\Lambda$, only the $N$ rightmost particles are retained. 
For the construction, we assume
\begin{equation}\label{eq:intro-construction}
 \int_{\Pc}(1\wedge x_1^2)\,\Lambda(\dd\xs)<\infty,
 \qquad
 \Lambda\{\xs:x_2\ge-b\}<\infty
 \quad\text{for every }b>0. 
\end{equation} 
We also assume for simplicity the exclusion of death and ineffective events in
\eqref{eq:assumption-kill}. 
The second condition in \eqref{eq:intro-construction} requires that births with displacements bounded from below occur at a finite rate, which is weaker than \eqref{eq:intro-exponential}. 
Although  the latter is required to construct the BLP, we do not require it to construct the selected process. Indeed, selection removes offspring born sufficiently far behind the
current population before they can produce any descendants; this makes
it possible to define the $N$-BLP directly, without first constructing an unrestricted BLP with the same characteristics.

More precisely, we retain the parent's motion and suppress offspring
displacements below  $-b$, obtaining a system with finite birth rate,
called an $(N,b)$-BLP. Proposition~\ref{Prop_def_NBLP} shows that these
systems can be coupled so that, on every bounded time interval, their
paths almost surely agree for all sufficiently large $b$. Their common
local limit defines a c\`adl\`ag $N$-particle process called $N$-BLPs.  The
construction therefore extends the range of admissible branching
mechanisms beyond \eqref{eq:intro-exponential}.

This issue is specific to the continuous-time construction. An $N$-BRW
may also have an infinite offspring cloud, but selection is performed at
successive generations. For an $N$-BLP with infinite birth rate there
need not be a next reproduction time, so the dynamics cannot be defined
by simply iterating the selection rule over all birth events. Local
agreement of the truncated systems resolves this difficulty.

\subsection{Main results: asymptotic velocity and Brunet--Derrida behaviour}
In Section~\ref{sec:velocity}  we give a first-moment criterion
for the existence of a finite asymptotic velocity for the $N$-BLP. Consider the $N$-BLP started from $N$ particles at the origin.
For $t\ge0$, let $M_t^N$ and $L_t^N$ denote the positions of
the rightmost and leftmost particles at time $t$, respectively. In Proposition~\ref{thm:exist}, we show that  the first-moment
condition on the L\'evy motion \begin{equation}\label{eq:intro-speed-assumptions}
    \int_{\{|x_1|>1\}} |x_1|\,\Lambda(\dd\xs)<\infty
\end{equation}
is necessary and sufficient for the existence of a deterministic
$v_N^{\mathrm{BLP}}\in\RR$ such that
\begin{equation}\label{eq:intro-velocity}
    \lim_{t\to\infty}\frac{M_t^N}{t}
    =\lim_{t\to\infty}\frac{L_t^N}{t}
    =v_N^{\mathrm{BLP}}
    \qquad\text{almost surely and in }\mathcal L^1.
\end{equation}
Thus, under this condition, all $N$ particles have the same
asymptotic speed.

Section \ref{sec:eg_N_BLP} collects several examples illustrating very different behaviours that general $N$-BLPs can exhibit.
\begin{itemize}
    \item In Section~\ref{sec:eg_exp}, we find a continuous-time version of the exponential model in~\cite[Section~III]{BDMM07}, which is exactly solvable.  We find that it satisfies \eqref{eq:intro-velocity} and 
    \[
      v_N^{\mathrm{BLP}}
        =\frac{1}{N\,\EE\!\left[\left(1+\sum_{i=1}^{N-1}\ee^{E_i}\right)^{-1}\right]}
        =\log N+\log\log N+o(1)\qquad\text{as }N\to\infty\,,
    \]
    where $E_1,E_2, \cdots \overset{\mathrm{i.i.d.}}{\sim}\mathrm{Exp}(1)$.
    \item In Section~\ref{sec:eg_BBM}, we construct an example in which each particle moves as a standard Brownian motion and every child is born strictly to the left of its parent. Nevertheless, the system satisfies \eqref{eq:intro-velocity},  moving to the right at a speed $v_N^{\mathrm{BLP}}\to \infty$ as~$N\to\infty$.
    \item 
    Kagan and V\'echambre~\cite{KV26} introduced a branching subordinator without exponential moments and showed that the distance of the rightmost particle from the origin grows sublinearly in time. In Section~\ref{sec:eg_sub}, we prove that selection makes this growth become linear for every
    sufficiently large fixed~$N$. Moreover, $M_t^N/t$ converges
    almost surely to a finite negative constant~$v_N$, whereas
    $L_t^N/t$ converges to~$v_N$ in probability but not almost surely.
\end{itemize}
Moreover, under appropriate assumptions, we can still establish the classical Brunet--Derrida behaviour.
Assume
\eqref{eq:intro-exponential} holds for some~$\theta>0$, so that the BLP (without selection) in the sense of \cite{BeM18} is well-defined 
and its cumulant $\kappa(\theta)<\infty$ in \eqref{eqn:cumulantDef}. 
Then $\sum_{u\in \mathcal{U}_t} e^{\theta X_u(t)- t\kappa(\theta)}$ is a martingale and the associated change of measure gives a well-known spine decomposition \cite{BeM18b}, whose spine is a  L\'evy process
$\xi$ with characteristic exponent $\Psi(r)=\kappa(\theta+ir)- \kappa(\theta)$. 

The large-$N$ correction is determined by the spine $\xi$. 
Assume that the process
\[
    \left(\xi_t-\frac{\kappa(\theta)}{\theta}t\right)_{t\ge0}
\]
belongs, without further centring, to the domain of attraction
 of a non-degenerate $\alpha$-stable law~$Z$ satisfying $0<\PP(Z>0)<1$ and $\alpha\in(0,2]$. 
Assume further that the transformed BLP with positions
$X'_u(t)=\theta X_u(t)-t\kappa(\theta)$ satisfies the tail conditions
in Assumptions~\ref{ass_int} and~\ref{Assum:levy_pth_mom}.
Our main result
(Theorem~\ref{v_finite}, as restated in Remark~\ref{rem:general-theta})
states that under the preceding assumptions, for the original $N$-BLP  one has
\begin{equation}\label{eq:intro-BD}
    v_N^{\mathrm{BLP}}-\frac{\kappa(\theta)}{\theta}
    \sim -\theta^{\alpha-1}C^*
    \frac{\mathscr{L}_\theta(\log N)}{(\log N)^\alpha},
    \qquad N\to\infty,
\end{equation}
where $\mathscr{L}_\theta$ and~$C^*$ denote the slowly varying function
and the small-deviation constant associated with~$\left(\xi_t-\frac{\kappa(\theta)}{\theta}t\right)_{t\ge0}$
as in~\eqref{eqn:def_L}--\eqref{eqn:def_C_star}. In the case when $\xi$ has finite variance, we have $\alpha=2$ and
$\mathscr{L}_{\theta}(x)\to\operatorname{Var}(\xi_1)$ as $x\to\infty$, thus recovering the $(\log N)^{-2}$ slowdown known as
\emph{Brunet--Derrida behaviour}~\cite{BD97,BG10}.

\subsection{Strategy of the proof}

\textbf{Construction:} As explained in Section~\ref{sec:intro_construct}, we construct $N$-BLPs as the local limit of a family of truncated systems: under \eqref{eq:intro-construction}, retaining the parent's motion and keeping only offspring displacements above $-b$ gives branching Markov processes with finite branching rate, thus allowing us to define its selected system called $(N,b)$-BLPs in the usual way. 
 The truncation idea was also used in \cite{Ber16, BeM18}.
To construct $N$-BLPs as the local limit of these systems, our observation is that selection immediately removes
offspring born sufficiently far to the left (Lemma~\ref{lem_consistency}).

\textbf{Existence of speed:} 
For sufficiency, 
we first consider the $N$-BLP on a uniform
time grid with spacing~$k\in\NN$.
By coupling, we can sandwich the particle positions
on this grid between two random walks with increments distributed
as~$L_k^N$ and~$M_k^N$, respectively.
The strong law of large numbers then yields lower and upper
bounds on the speed along this grid, which we extend  to continuous time by
controlling the oscillations between grid points (Lemma~\ref{lem:exact-block-couplings}).
Since branching and selection keep the expected diameter
uniformly bounded at integer times (Lemma~\ref{lem:cloud}), the gap
$\EE[M_k^N-L_k^N]/k$ between these bounds vanishes as~$k\to\infty$.

For necessity, the intuition comes from the classical first-moment criterion for a L\'evy process to have finite speed.
At each branching event, recall that we assign the rightmost atom of the
offspring point process to the parent, ensuring that it survives selection at that event. The resulting motion is what we call
a \emph{selected L\'evy process}.
Consequently, the common speed of the system forces all jumps of active particles to be sublinear in time. Exploiting their Poissonian structure, we then recover the
first-moment condition~\eqref{eq:intro-speed-assumptions} via the compensation formula.

\textbf{Upper bound:} The upper bound in \eqref{eq:intro-BD} follows from a discrete-time
comparison. Let a BLP evolve between successive integer
times and retain its $N$ rightmost particles only at those times.
The integer-time skeleton of this delayed-selection system is an
$N$-BRW, and it dominates the continuously selected $N$-BLP. Consequently, upper bounds for the speed of $N$-BRWs are also valid for $N$-BLPs. Combined with results on $N$-BRW in \cite{Ma2018a}, we derive the upper bound.

\textbf{Lower bound:} 
A natural first idea is to use the results on $N$-BRW. However, as shown in upper bound, $N$-BRW  decreases selection compared to $N$-BLP, thus making it move faster. Therefore, to apply $N$-BRW results on lower bound, we need to  approximate $N$-BLPs by $N$-BRW on lattices with small enough gaps $\Delta$ such that typically the number of particles in (unselected) BLPs will not exceed $N$ during lattices to break the monotone coupling (like \cite[Section 7.4]{MaRa2021}).

 However, this technique does not work when dealing with $N$-BLPs with \textbf{infinite} birth rate:
   \begin{itemize}
       \item The number of particles in BLPs will {explode immediately}, so the  previous coupling fails for any fixed $\Delta$.
       \item If we truncate the BLP to prevent explosion, then to capture the Brunet--Derrida correction, we would need
a truncation level $b=b_N\to\infty$ since any fixed truncation lowers $\kappa(\theta)$, thus changing the speed. 

However, with the truncation level $b=b_N\to\infty$, the birth rate would diverge
and the comparison from below would require a vanishing  $\Delta_N \to 0$.
The resulting BRW would have a reproduction law that varies with~$N$,
so the  estimates in~\cite[Section~3]{Ma2018a} would no longer
apply directly.
       
       \item Alternatively, if we approximate $N$-BLPs from above with a sequence of $N$-BRW with {varying} lattice gaps $\Delta_N\to 0$ such that $v_{N,\Delta_N}^{\mathrm{BRW}}-v_N^{\mathrm{BLP}}\le \varepsilon\frac{\mathscr L(\log N)}{(\log N)^{\alpha}}$, then we will face the same question:
       \par The asymptotics of   $v_{N,\Delta_N}^{\mathrm{BRW}}$ as $N\to \infty$ is unknown, making it difficult to choose suitable $\Delta_N$.

   \end{itemize}
Therefore, we work directly in continuous time.
A natural approach is to follow the proof ideas from $N$-BRWs \cite{BG10,Ma2018a}. 
For $\varepsilon_1>0$, we compare $N$-BLPs with a  BLP (without selection) killed below the  linear barrier
\begin{equation}\label{eqn:linear_barrier}
t\mapsto -(1+\varepsilon_1)C^*
 \frac{\mathscr{L}(\log N)}{(\log N)^\alpha}t. 
\end{equation}
 If there are more than $N$ particles in the killed BLP at the prescribed time window, this will force the leftmost particle of $N$-BLPs to hit above this line~\eqref{eqn:linear_barrier}.

 However, this approach does NOT naturally apply to the continuous-time setting. If we started this comparison at time~$0$, oscillations
could make the leftmost particle of $N$-BLPs to hit above the line arbitrarily soon, while the BLP 
is killed by the barrier immediately.

To overcome this and bound $N$-BLPs from below, we first delay {branching} by letting
the $N$ particles move independently without branching
until time~$1$, 
 then we start an $N$-BLP from their positions and begin the above comparison at time~$1$,  giving
each family a chance to start strictly above the barrier.
Thus we can 
apply the survival estimate for a BLP with a linear barrier~\cite{DS26} to bound the probability that $N$-BLPs achieve the target speed and further derive lower bound.

    \section{Construction of $N$-branching L\'evy processes}\label{sec:construction_N_BLP}

    Fix $N\in \mathbb{N}$. In this section we construct the so called \emph{$N$-branching L\'evy process ($N$-BLP)}, which is a particle system with a fixed number of $N$ particles at every time .

The main difficulty in defining selection arises from the infinite
birth rate. With a finite birth rate, the system can be constructed
recursively by applying selection at successive branching times.
When the birth rate is infinite, however, branching events are dense
in time and cannot be enumerated in chronological order, thus one cannot  perform the recursive update. We overcome this difficulty by constructing a consistent family of truncated systems with finite birth rates and defining the $N$-BLP through their limit.

 In Section~\ref{sec:construct_N,b_BLP}, we construct
the~$(N,b)$-BLPs simultaneously for all~$b>0$.
In Sections~\ref{subsec:construct_N_BLP}
and~\ref{subsec:truncation-estimates}, we show that,
on each bounded time interval, their paths almost surely
agree for all sufficiently large~$b$
(Proposition~\ref{Prop_def_NBLP}).
We use this agreement to define the~$N$-BLP and prove
its strong Markov property (Proposition~\ref{NBLP_SMP}).

In Section~\ref{sec:couple_N,b_BLPs}, we establish
monotone couplings for~$(N,b)$-BLPs and~$N$-BLPs
(Propositions~\ref{prop:finite-rate-monotonicity}
and~\ref{prop:NBLP-semigroup-order}, respectively).
Finally, in Section~\ref{sec:SMP}, we allow the~$N$-BLP
to start from any configuration with at most~$N$ particles.
On this enlarged state space, we establish the~$C_0$-Feller
property (Proposition~\ref{prop:NBLP-Feller-extension}).

\subsection{Construction of $(N,b)$-BLPs}\label{sec:construct_N,b_BLP}

Recall that, in the framework of branching L\'evy processes developed in~\cite{BeM18}, a sigma-finite measure $\Lambda$ satisfying \eqref{eq:assumption-LevyMeasure} encodes the spatial jumps and offspring displacements, and the condition~\eqref{eq:intro-exponential} is imposed to ensure that finiteness of 
the total exponential weight of the population.
For the construction with selection, we still assume \eqref{eq:assumption-LevyMeasure}, but do not require such exponential control of the entire unselected population.
 Instead, we assume the following weaker assumption:    \begin{equation}\label{eqn:trun_ssMT}
        \Lambda\left(\left\{\xs:x_2\ge -b\right\}\right)<\infty
        \qquad\text{for every }b>0.
    \end{equation} 
    For simplicity, we also exclude killing and ineffective events by imposing,
with $\varnothing=(-\infty,-\infty,\ldots)$,
\begin{equation}\label{eq:assumption-kill}
    \Lambda(\{\varnothing\})=0
    \qquad\text{and}\qquad
    \Lambda(\{(0,\varnothing)\})=0.
\end{equation}
    
  The assumption \eqref{eqn:trun_ssMT}  is tailored to construct truncated systems that we explain now.    
    For any $b>0$ and $\xs\in\Pc$, set
    \[
        \xs^{(b)}
        =\left(x_1,x_2^{(b)},x_3^{(b)},\ldots\right),
        \qquad \text{where }
        x_i^{(b)}
        =
        \begin{cases}
            x_i,&x_i\ge-b,\\
            -\infty,&x_i<-b,
        \end{cases}
        \quad i\ge2. 
    \]
This truncation at level $b$ retains the first coordinate and removes other coordinates that are below $-b$. 
   Denote the pushforward measure of $\Lambda$ via the truncation by $\Lambda^{(b)}$, i.e.\ 
    \[
        \Lambda^{(b)}(A)
        :=\Lambda\left(\left\{
        \xs\in\Pc:\xs^{(b)}\in A,\ \xs^{(b)}\ne(0,\varnothing)
        \right\}\right),
        \qquad A\subseteq\Pc\text{ measurable}, 
    \]
    and for $\xs\in\Pc$,  write $\#\xs=\#\{i\ge 1:x_i>-\infty\}$ for the
number of finite coordinates.
   Then the assumption \eqref{eqn:trun_ssMT} is equivalent to
    \begin{equation}
        \label{eqn:trun_FiniteRate}
        \lambda_b
        :=\Lambda^{(b)}\left(\left\{\xs:\#\xs\ge2\right\}\right)
        <\infty
        \qquad\text{for every }b>0.
    \end{equation}
    The finiteness of $\lambda_b$ thus allows us to construct the selected
system recursively at successive branching times, with particles following independent L\'evy motions between these times. Let us give the precise construction in three steps.

\paragraph{Step 1: a decorated L\'evy process.}
We first specify the motion of one particle together with its reproduction events, following notations in \cite{BCR24}. 
Specifically, let $B$ be a standard Brownian motion and
$\Delta=\sum_{k\ge 1} \delta_{(t_k,\xs_k)}$
an independent Poisson random measure on $(0,\infty)\times\Pc$ with
intensity $\dd t\,\Lambda(\dd\xs)$. Then we define a L\'evy
process, starting from $y\in \mathbb{R}$, by its L\'evy-It\^o decomposition: 
\begin{equation}\label{eqn:def_zeta}
\begin{aligned}
    \zeta_t
    =y+{}&\sigma B_t+at
    +\int_{(0,t]\times\Pc}
        x_1\ind{0<|x_1|<1}\,\Delta^c(\dd s,\dd\xs)\\
    &+\int_{(0,t]\times\Pc}
        x_1\ind{|x_1|\ge1}\,\Delta(\dd s,\dd\xs), \qquad t\ge 0,
\end{aligned}
\end{equation}
where $\Delta^c:=\Delta(\dd s,\dd\xs)-\dd s\,\Lambda(\dd\xs)$ denotes the compensated Poisson measure, whose integral is well-defined under condition \eqref{eq:assumption-LevyMeasure}.  
Then the characteristic triplet of $\zeta$ is $(\sigma^2,a, \Lambda_1)$, where  the L\'evy measure $\Lambda_1$ is the first coordinate marginal of $\Lambda$, that is the push-forward of $\Lambda$ under the first-coordinate projection $\xs\mapsto x_1$.

At each atom $(t_k,\xs_k)$ of $\Delta$, the particle jumps by
$(\xs_k)_1$ and gives birth to a cloud of children with displacements
$(\xs_k)_2, (\xs_k)_3, \ldots$ from its pre-jump position $\zeta_{t_k-}$.
This includes reproduction events with $(\xs_k)_1=0$.
The children are therefore recorded by
\[
    \eta
    :=\sum_{k\ge1, m\ge 2} \ind{(\xs_k)_m>-\infty}
    \delta_{\left(t_k,\zeta_{t_k-}+(\xs_k)_m\right)}.
\]
Thus an atom $(s,z)$ of $\eta$ records a child born at local age $s$
and at spatial position $z$.
We refer to the pair $(\zeta,\eta)$ as a \emph{decorated L\'evy process starting from $y$ associated with $(B,\Delta)$},  and let $P_y$ denote its law. 
We also refer to $\zeta$ as a \emph{selected L\'evy process}. 

   For later use, we now fix a way to enumerate the atoms of $\eta$, such that each atom $\left(t_k,\zeta_{t_k-}+(\xs_k)_m\right)$ of $\eta$ is assigned a distinct integer label which is determined by
$\left.\Delta\right|_{(0,t_k]\times\Pc}$.
Specifically, we use a modification of the labelling in \cite[Section~2.2]{ShW19}. 
Let 
\[
    \mathcal I_1= [-1, \infty), \quad 
    \mathcal I_j = [-j, -j+1),
    \quad j\ge2.
\]
We group the pairs $\left(t_k,(\xs_k)_m\right)_{k,m}$ according to the interval containing $(\xs_k)_m$. 
By \eqref{eqn:trun_FiniteRate}, almost surely,
$ \#\{(k,m): k\ge1,\ m\ge2,\ t_k\le T,\
        (\xs_k)_m\in\mathcal I_j\}<\infty$  for every $j\ge1$  and $T<\infty$. 
Hence, within each $\mathcal I_j$, we can order the pairs $\left(t_k,(\xs_k)_m\right)$ by increasing $t_k$; 
among pairs with the same $t_k$, place the pair with the smaller $m$ first. If $\left(t_k,(\xs_k)_m\right)$ is ordered as the $r$-th pair in the group corresponding to $\mathcal I_j$, assign the corresponding atom of $\eta$ the label
\[
    l=2^{j-1}(2r-1),
    \qquad
    (s_l,z_l)
    :=\bigl(t_k,\zeta_{t_k-}+(\xs_k)_m\bigr).
\]
Each label is therefore determined at the corresponding birth time and remains unchanged thereafter. 
Thus we can rewrite  $\eta=\sum_l\delta_{(s_l,z_l)}$.

\paragraph{Step 2: a forest-indexed family.}  Let us define a particle system indexed by  the marked Ulam--Harris set 
    \[
        \Uc
        =\{1,\ldots,N\}\times\bigcup_{j\ge0}\NN^j.
    \]
    The first coordinate records the initial ancestor, while the second
records the genealogy within its family. 
 Initially, there are $N$ particles labelled by $(i,\emptyset)$ with birth time $b_{(i,\emptyset)}=0$, $1\le i\le N$.     Then we denote the initial positions by a sequence $\xs=(x_1,\ldots,x_N,-\infty,\ldots)$, viewed as an element in   
 the subspace $\Pc_N\subset \Pc$ of  sequences with exactly $N$ finite coordinates, namely,
    \[
        \Pc_N
        :=
        \left\{
        (x_1,\ldots,x_N,-\infty,\ldots)\in\Pc:
        x_N\in\RR
        \right\}.
    \]
   Equip $\Pc_N$ with the topology induced from $\Pc$.
By taking independent pairs $(B,\Delta)$, we assign an independent decorated L\'evy process to each initial particle: 
    \[
        (\zeta^{(i,\emptyset)},\eta^{(i,\emptyset)})
        \sim P_{x_i},
        \qquad 1\le i\le N.
    \]

  We construct the particle system recursively by generation as follows. For a particle $u=(i,\mathtt{u})\in \Uc$, we label its $l$-th child by $ul:=(i,\mathtt{u}l)$, where $\mathtt{u}l$
denotes the sequence obtained by appending $l$ to $\mathtt{u}$. 
  Given $\eta^u=\sum_{l\ge 1} \delta_{(s_l^u,z_l^u)}$ and $b_u$, 
    assign to every child $u l$ an independent pair $ (\zeta^{u l},\eta^{u l})$ with law $P_{z_l^u}$ and set
    \[
        b_{u l}=b_u+s_l^u.
    \] 
    We call $(\zeta^u, \eta^u)_{u\in \Uc}$ a \emph{common decorated family with characteristics $(\sigma^2, a, \Lambda)$}.
    Write $\PP_{\xs}$ and $\EE_{\xs}$ for probability and expectation under the construction started from $\xs\in\Pc_N$.

 For later use, we introduce the associated filtration. For each $u\in\Uc$, let $(B^u,\Delta^u)$ denote the
Brownian motion and Poisson random measure used to
construct $(\zeta^u,\eta^u)$ as in Step~1.
The pairs $(B^u,\Delta^u)$ are independent over $u\in\Uc$. 
Define
\begin{equation}\label{eq:F^U}
    \Fc_t^{\Uc}
    :=\sigma\!\left(
      \ind{b_u\le s},\
      B^u_{(s-b_u)^+},\
      \left.\Delta^u\right|_{(0,(s-b_u)^+]\times\Pc}
      : u\in\Uc,\ 0\le s\le t
    \right),
    \qquad t\ge0.
\end{equation}
Here we set $b_u=\infty$ for labels never assigned and use the convention $(s-\infty)^+=0$. 
We henceforth work with the usual augmentation of this filtration
under $\PP_{\xs}$, retaining the notation $(\Fc_t^\Uc)_{t\ge0}$.

\paragraph{Step 3: Introduce selection and construct the $(N,b)$-BLP.}  We now construct the $(N,b)$-BLP for every $b>0$ from a common decorated family $(\zeta^u, \eta^u)_{u \in \Uc}$.

This system is obtained by keeping exactly $N$ particles from the particle system in Step~2
at each time $t\ge 0$. We call these particles \emph{active} in the $(N,b)$-BLP at time $t$.
Whenever an active particle produces at least one child with
displacement at least $-b$, we retain the $N$ rightmost particles
among the currently active particles and all such children born
at that time.
Denote these reproduction times by $(S_n)_{n\ge1}$
and the set of active particles' labels at time $t$ by $\Uc_t^{N,(b)}$.
We define these times and sets recursively as follows.
Set
    \[
        S_0=0,
        \qquad
        \Uc_0^{N,(b)}
        =\{(1,\emptyset),\ldots,(N,\emptyset)\}.
    \]
   Suppose the active set has been defined for all time $[0,S_n]$. 
    The next reproduction time is
\[
    S_{n+1}
    :=
    \inf\left\{
    b_u+s_l^u>S_n:
        u\in\Uc_{S_n}^{N,(b)},\;
        z_l^u-\zeta^u_{s_l^u-}\ge-b
    \right\},
\]
    with the convention $\inf\varnothing=\infty$. 
    By assumption \eqref{eqn:trun_FiniteRate}, if $\lambda_b=0$, then no branching-selection event would ever occur. If $\lambda_b>0$, then $S_{n+1}-S_n$
is independent of  $\Fc_{S_n}^{\Uc}$
and has distribution $\operatorname{Exp}(N\lambda_b)$.

    For $S_n\le t<S_{n+1}$, define
    \[
        \Uc_t^{N,(b)}=\Uc_{S_n}^{N,(b)},
        \qquad
        \Xs_t^{N,(b)}
        =\sum_{u\in\Uc_{t}^{N,(b)}}
        \delta_{\zeta^u_{t-b_u}}.
    \]

At time $S_{n+1}$, the active labels and their positions are given by 
\[
    \left\{
        \left(u,\zeta^u_{S_{n+1}-b_u}\right):
        u\in\Uc_{S_{n+1}-}^{N,(b)}
    \right\}
    \cup
    \left\{
        \left(u l,z_l^u\right):
        u\in\Uc_{S_{n+1}-}^{N,(b)},\,
        b_u+s_l^u=S_{n+1},\,
        z_l^u-\zeta_{(s_l^u)^-}^u\ge-b
    \right\},
\]
where the first set gives particles active immediately before $S_{n+1}$,
and the second gives their children born at $S_{n+1}$ with displacement at least $-b$.
Order these particles by decreasing position and retain the first $N$ particles; for two particles at
the same position, we use the  lexicographical order on $\Uc$ to rank them.
Let $\Uc_{S_{n+1}}^{N,(b)}$ be the set of the retained labels and set
\[
    \Xs_{S_{n+1}}^{N,(b)}
    :=\sum_{u\in\Uc_{S_{n+1}}^{N,(b)}}
    \delta_{\zeta^u_{S_{n+1}-b_u}}.
\]
    Iterating this construction, we obtain a process $\Xs^{N,(b)}$ on the whole time interval $[0,\infty)$.
We identify the state space of $\Xs^{N,(b)}$ with $\Pc_{ N}$, such that 
\[
\xs=(x_1,\ldots,x_N,-\infty,\ldots)\in \Pc_{ N} \quad \iff \quad \sum_{i=1}^N \delta_{x_i}. 
\]
Note that
since each $\zeta^u$ is c\`adl\`ag, $\Xs^{N,(b)}$ is also c\`adl\`ag in $\Pc_{ N}$. Summarizing the discussion above, we give the formal definition of $(N,b)$-BLPs as follows.

    \begin{definition}
        For every $N\in\mathbb{N}$, $\xs=(x_1,\ldots,x_N,-\infty,\ldots)\in \Pc_{ N}$ and every characteristic triplet $(\sigma^2, a, \Lambda)$ satisfying \eqref{eq:assumption-LevyMeasure}, \eqref{eqn:trun_ssMT} and \eqref{eq:assumption-kill}, on a probability space $(\Omega, \Gc,\PP_{\xs})$ where the family $(\zeta^u, \eta^u)_{u \in \Uc}$ is defined, we can simultaneously define a family of measure-valued (or equivalently identified as $\Pc_{ N}$-valued) 
        processes $(\Xs^{N,(b)})_{b\ge 0}$ starting from $\xs$ as above. 
        
        For each $b>0$, we call the c\`adl\`ag $\Pc_{ N}$-valued process $\Xs^{N,(b)}$ an $(N,b)$-BLP with characteristics $(\sigma^2, a, \Lambda^{(b)})$.
    \end{definition}

The recursive construction above, together with the strong Markov
property of the underlying Brownian motions and Poisson random
measures, yields the strong Markov property for an $(N,b)$-BLP.
   Recall $(\Fc_t^\Uc)_{t\ge0}$ is the filtration of the decorated family given by \eqref{eq:F^U}.
\begin{lemma}\label{cor_N,b_SMP_large}
    For each $N\in \NN$ and $b>0$,  $\Xs^{N,(b)}$ starting from $\xs\in \Pc_N$ is a strong Markov process with respect to $(\Fc_t^\Uc)_{t\ge0}$.
\end{lemma}
\begin{proof}
    Fix an almost surely finite $(\Fc_t^{\Uc})_{t\ge 0}$-stopping time $T$.
    Write $\Uc_T^{N,(b)}=\{u_1,\ldots,u_N\}$, in the fixed order
on $\Uc$. For $s\ge0$ and Borel $A\subseteq\Pc$, set
\[
\begin{aligned}
    B_T^i(s)
    &:=B^{u_i}_{T-b_{u_i}+s}-B^{u_i}_{T-b_{u_i}},\\
    \Delta_T^i((0,s]\times A)
    &:=\Delta^{u_i}\bigl(
        (T-b_{u_i},T-b_{u_i}+s]\times A
      \bigr).
\end{aligned}
\]
By the definition of $(\Fc_t^{\Uc})$ and the strong Markov
property of the independent pairs $(B^u,\Delta^u)$, we have
\[
 \mathcal{L}_{\xs}\!\left(
   (B_T^i,\Delta_T^i)_{i=1}^N
   \,\middle|\,\Fc_T^{\Uc}
 \right)
 =
 \mathcal{L}(B,\Delta)^{\otimes N}.
\]
Each child born after $T$ receives an independent copy of
$(B,\Delta)$, as in Step~2. Hence, iterating Steps~1--3 from
$\Xs_T^{N,(b)}$, we obtain,  for every $t\ge0$ and bounded Borel
$f:\Pc_N\to\RR$,
\[
    \EE_{\xs}\!\left[
        f(\Xs_{T+t}^{N,(b)})\,\middle|\,\Fc_T^{\Uc}
    \right]
    =
    \left.
    \EE_{\ys}\!\left[f(\Xs_t^{N,(b)})\right]
    \right|_{\ys=\Xs_T^{N,(b)}}.
\]
\end{proof}

\subsection{Construction of $N$-BLPs}\label{subsec:construct_N_BLP}
	 Let $N\in\mathbb{N}, \xs=(x_1,\ldots,x_N,-\infty,\ldots)\in \Pc_N$ and $(\sigma^2, a, \Lambda)$ satisfy \eqref{eq:assumption-LevyMeasure} and \eqref{eqn:trun_FiniteRate}. 
      In Section~\ref{sec:construct_N,b_BLP}, on the  probability space where the particle system  $(\zeta^u, \eta^u)_{u \in \Uc}$ is defined, we  simultaneously construct a family of measure-valued (or equivalently identified as $\Pc_N$-valued) processes $(\Xs^{N,(b)})_{b\ge 0}$ starting from $\xs$.
We now construct the \emph{$N$-BLP}  by letting
$b\to\infty$.

 Set for $\xs\in\Pc_N$
    \begin{equation}\label{nota: M,L,diam}
        M(\xs):=x_1,
        \qquad
        L(\xs):=x_N,
        \qquad
        \operatorname{diam}(\xs)=M(\xs)-L(\xs).
    \end{equation}
    For any $b>0$, define
    \[
            R_b
            :=\inf\left\{
            t\ge0:
            \operatorname{diam}\left(\Xs_t^{N,(b)}\right)\ge b
            \right\}.  
        \]   
        If $b>\operatorname{diam}(\Xs_0^{N,(b)})$, then we have $R_b>0$ by the right-continuity of
$t\mapsto\operatorname{diam}(\Xs_t^{N,(b)})$.
   
    \begin{lemma}[consistency]\label{lem_consistency}
          Almost surely for every $b'>b>0$, we have $R_{b'}\ge R_b$ and 
        \begin{equation}\label{eq:R-consist}
                      \Xs_t^{N,(b')}=\Xs_t^{N,(b)}
            \qquad\text{for all }0\le t\le R_b.   
        \end{equation}
    \end{lemma}
    \begin{proof}  
If \eqref{eq:R-consist} holds, then for $t<R_b$, we have
$\operatorname{diam}\bigl(\Xs_t^{N,(b')}\bigr)
    =\operatorname{diam}\bigl(\Xs_t^{N,(b)}\bigr)
    <b<b'$, 
which implies $R_{b'}\ge R_b$. 
     
   It remains to prove \eqref{eq:R-consist}. We work on the probability-one event on which, for every integer
$k\ge1$, $\Xs^{N,(k)}$ has locally finitely many reproduction
times and no two active particles reproduce or jump simultaneously.
       Fix $b'>b>0$ and an integer $k>b'$. Following the notations in Section~\ref{sec:construct_N,b_BLP}, we let $(S_n)_{n\ge 1}$ be the increasing sequence of reproduction times of $\Xs^{N,(k)}$. 

       We prove by induction that for every $n$,
\[
    \Xs_t^{N,(b)}
    =\Xs_t^{N,(b')}
    =\Xs_t^{N,(k)},
    \qquad 0\le t\le S_n\wedge R_b,
\]
and that the three systems have the same active labels throughout
this interval.

      The assertion holds for $n=0$. Suppose that it holds for $n$.
We may assume $S_n<R_b$,
since otherwise the induction step is immediate.
By the definition of $S_{n+1}$ and $b<b'<k$, the three systems
follow the same paths on $[S_n,S_{n+1})$, with unchanged active
labels. To finish the induction, it remains to prove that they are still the same at time $S_{n+1}$.

If $S_{n+1}>R_b$, then $R_b\in[S_n,S_{n+1})$, so the induction
step is complete.

If $S_{n+1}\le R_b$, then by the definition of $R_b$,
\begin{equation}\label{eqn:N,b_BLP_diam}
\operatorname{diam}\bigl(\Xs_{S_{n+1}-}^{N,(b)}\bigr)\le b.
\end{equation}
Let $u$ be the particle that reproduces at $S_{n+1}$
in $\Xs^{N,(k)}$. For every child $ul$
satisfying
\[
    b_u+s_l^u=S_{n+1},
    \qquad
    z_l^u-\zeta^u_{s_l^u-}<-b,
\] 
by \eqref{eqn:N,b_BLP_diam}, we have
\[
    z_l^u
    <\zeta^u_{s_l^u-}-b
    \le M(\Xs_{ S_{n+1}-}^{N,(b)})-b
    \le L(\Xs_{ S_{n+1}-}^{N,(b)}).
\]
The other $N-1$ active particles do not jump at $S_{n+1}$,
so their positions remain  greater than $L(\Xs_{ S_{n+1}-}^{N,(b)}) >z_l^u$.
Moreover, the parent $u$ satisfies $\zeta^u_{s_l^u}\ge z_l^u$ by Step~1.
If equality holds, the rule in Step~3 places $u$ before $ul$ so $ul$ is still not retained. 
Consequently, the three systems retain the same
particles at $S_{n+1}$,  completing
the induction.
Since $\lim_{n \to \infty} S_n=\infty$, the induction gives \eqref{eq:R-consist}. 
    \end{proof}

\begin{proposition}\label{Prop_def_NBLP}
     There exists a c\`adl\`ag  $\Pc_N$-valued process $(\Xs^{N}(t) ,t\ge 0)$ satisfying the following property: for every fixed $T>0$,
    $\PP_{\xs}$-a.s., there exists $b(\omega)>0$, such that for all $b>b(\omega)$,
    $$  \quad \left(\Xs^{N}(t,\omega) ,t\in [0,T]\right)=\left(\Xs^{N,(b)}(t,\omega) ,t\in [0,T]\right).$$
 \end{proposition}

\begin{proof}

   Work throughout on the probability-one event of
    Lemma~\ref{lem_consistency}.  By Lemma~\ref{lem_consistency}, almost surely, $R_b$ is
non-decreasing in $b$ and
\[
    \Xs_t^{N,(b')}=\Xs_t^{N,(b)}
    \qquad
    \text{for all }b'>b>0\text{ and }0\le t\le R_b.
\]
For any $T>0$, if $R_b>T$, we may therefore define
$\Xs_t^N:=\Xs_t^{N,(b)}$ for $0\le t\le T$;
this definition does not depend on which such $b$ is chosen.
To do this for every $T>0$, it suffices to prove that
\begin{equation}\label{eq:-defn-NBLP}
        R_b\longrightarrow\infty
    \qquad\text{almost surely as }b\to\infty.
\end{equation}

    Fix $T>0$. If $R_b< T$, then $b\le  \sup_{0\le t\le T} \operatorname{diam}(\Xs_t^{N,(b)})$ by the definition of $R_b$. We bound the probability of this event by the following lemma, whose proof is postponed to next subsection.
    \begin{lemma}[Tightness]
\label{lem:truncation-compact-containment}
For every $T>0$ and $\xs\in\Pc_N$,
\[
    \lim_{K\to\infty}
    \sup_{b>0}
    \PP_{\xs}\left(
        \sup_{0\le t\le T} \operatorname{diam}(\Xs_t^{N,(b)})>K
    \right)=0.
\]
\end{lemma}

    Therefore,
    Lemma~\ref{lem:truncation-compact-containment} gives
    $\PP_{\xs}(R_b< T)\to0$ as $b\to\infty$. Since $R_b$ is non-decreasing in $b$, \eqref{eq:-defn-NBLP} follows. 
 On the probability one event in \eqref{eq:-defn-NBLP}, for every $t\ge0$, we define by the limit
\[
    \Xs_t^N(\omega)
    =\lim_{n\to\infty}\Xs_t^{N,(n)}(\omega),
\]
since the sequence on the right is constant for all sufficiently
large $n$.
Finally, on each bounded time interval $[0,T]$, we notice that $\Xs^N$ coincides with
$\Xs^{N,(b)}$ for all sufficiently large $b$ with $R_{b}>T$. Hence $\Xs^N$ also has
c\`adl\`ag paths.
\end{proof}

\begin{definition}[$N$-BLP]\label{defn:NBLP}
        We call the c\`adl\`ag  $\Pc_N$-valued process $(\Xs^{N}(t) ,t\ge 0)$ obtained by Proposition~\ref{Prop_def_NBLP} an $N$-BLP with characteristics $(\sigma^2, a, \Lambda)$.
 \end{definition}

{ As shown in the proof of Lemma~\ref{lem_consistency},
the $(N,b)$-BLP and the $(N,b')$-BLP have the same active
labels up to time $R_b$ whenever $b'>b>0$.
Since $R_b\to\infty$ almost surely by~\eqref{eq:-defn-NBLP},
we may define the set of active labels in the $N$-BLP
at time $t$ by
\[
    \Uc_t^N:=\Uc_t^{N,(b)}
    \qquad\text{for any }b>0\text{ such that }R_b>t.
\]
In particular,
\[
    \Xs_t^N
    =\sum_{u\in\Uc_t^N}
    \delta_{\zeta^u_{t-b_u}},
    \qquad t\ge0.
\]}

For every integer $n\ge1$, write $P_t^{(n)}$ for the transition kernel of $\Xs^{N,(n)}$, and set
\[
    P_t(\xs,A):=\PP_{\xs}(\Xs_t^N\in A),
    \qquad \xs\in\Pc_N,\quad A\subseteq\Pc_N\ \text{Borel}.
\]
By Proposition~\ref{Prop_def_NBLP} and dominated convergence theorem,
\begin{equation}\label{eq:NBLP-kernel-convergence}   P_t^{(n)}f(\xs)\longrightarrow P_tf(\xs),
    \qquad \xs\in\Pc_N,
\end{equation}
for every $t\ge0$ and every bounded Borel function $f$ on $\Pc_N$.
In particular, $P_t$ is a Borel probability kernel, since each
$P_t^{(n)}$ is Borel.

\begin{proposition}\label{NBLP_SMP}
The $N$-BLP $\Xs^N$ is strong Markovian with respect to $(\Fc_t^\Uc)_{t\ge0}$. 
\end{proposition}

\begin{proof}
Fix the initial state $\xs\in \Pc_N$, a finite $(\Fc_t^{\Uc})$-stopping time $T$, a bounded Borel
function $f$ on $\Pc_N$, and $t\ge0$. 
It suffices to show that
\begin{equation}\label{eq:NBLP-SMP-tested}
    \EE_{\xs}\left[
       f(\Xs_{T+t}^N) \mid\Fc_T^\Uc
    \right]
    =  P_tf(\Xs_T^N).  
\end{equation}    
For every integer $n\ge1$, Lemma~\ref{cor_N,b_SMP_large} gives
\begin{equation}\label{eqn:N,b_SMP_kernel}
    \EE_{\xs}\!\left[
        f(\Xs_{T+t}^{N,(n)})\mid\Fc_T^\Uc
    \right]
    =P_t^{(n)}f(\Xs_T^{N,(n)}).
\end{equation}
Applying Proposition~\ref{Prop_def_NBLP}, we deduce that almost surely, 
\begin{equation}\label{eqn:ptwise_equa}
    \Xs_T^{N,(n)}=\Xs_T^N,
    \qquad
    \Xs_{T+t}^{N,(n)}=\Xs_{T+t}^N \quad \text{for all sufficiently large } n.
\end{equation}
We now let $n\to\infty$ in~\eqref{eqn:N,b_SMP_kernel}. For the right-hand side, Proposition~\ref{Prop_def_NBLP} and \eqref{eqn:ptwise_equa} yield that 
\[
    \lim_{n\to \infty}P_t^{(n)}f(\Xs_T^{N,(n)})
    =\lim_{n \to \infty}P_t^{(n)}f(\Xs_T^N)
    = P_tf(\Xs_T^N)
    \qquad\text{almost surely}.
\]
Dominated convergence and \eqref{eqn:ptwise_equa} give the convergence of the left-hand side. This proves \eqref{eq:NBLP-SMP-tested}.
\end{proof}
For later use, we also prove the following moment bound:
\begin{corollary}\label{cor:rightmost-first-moment}
Suppose that $\int_{\{x_1>1\}} x_1\Lambda(\dd \xs)<\infty$. Then for every $N\in\NN$, $0\le T<\infty$ and $\xs\in \Pc_N$, 
    \begin{equation}
         \EE_\xs\left[\sup_{0\le s \le T} M(\Xs_s^N)\right]<\infty.
    \end{equation}
\end{corollary}

\subsection{Proof of Lemma \ref{lem:truncation-compact-containment} and Corollary~\ref{cor:rightmost-first-moment}}\label{subsec:truncation-estimates}
\begin{proof}[Proof of Lemma \ref{lem:truncation-compact-containment}]
Since $\operatorname{diam}(\Xs_{R_b}^{N,(b)})=M(\Xs_{R_b}^{N,(b)})-L(\Xs_{R_b}^{N,(b)})$, it suffices to bound $M$ from above and $L$ from below.
Step~1 establishes uniform L\'evy process estimates.
Step~2 controls the number of branching-selection events with small parent--child displacements; together with Step~1, this yields the upper bound for $M$.
Step~3 compares the $(N,b)$-BLP from below with $N$ selected L\'evy processes, yielding the lower bound for $L$.

\smallskip
\noindent\emph{Step 1: uniform estimates for active L\'evy segments.}
For each $u\in\Uc$, write
$\Delta^u=\sum_{n\ge1}\delta_{(t_n^u,\xs_n^u)}$.
Fix $A>1$. Set $\tau_A^{(b)}$ to be the first time an active particle jumps with size larger than $A$: with notations in Section~\ref{sec:construct_N,b_BLP}
\[
    \tau_A^{(b)}
    :=
    \inf\Bigl\{
        b_u+t_k^u:
        u\in\Uc,\ k\ge1,\
        u\in\Uc_{(b_u+t_k^u)-}^{N,(b)},\
        |(\xs_k^u)_1|>A
    \Bigr\},
\]
with the convention $\inf\varnothing=\infty$.
Applying the compensation formula for each Poisson point process $\Delta$ gives
\begin{align}
    \PP_{\xs}\bigl(\tau_A^{(b)}\le T\bigr)
    &\le
    \EE_{\xs}\bigg[
        \sum_{u\in\Uc}\sum_{k\ge1}
        \ind{b_u+t_k^u\le T}\,        \ind{u\in\Uc_{(b_u+t_k^u)-}^{N,(b)}}\,
        \ind{|(\xs_k^u)_1|>A}
    \bigg]                                                    \\
    &=
    \Lambda\{|x_1|>A\}\,
    \EE_{\xs} \bigg[\int_0^T\#\Uc_{s-}^{N,(b)}\,\dd s \bigg]                 \\
    &=
    NT\,\Lambda\{|x_1|>A\}. \label{eq:lem-tight-1}
\end{align}

We focus on the event $\{\tau_A^{(b)}> T\}$. 
For $u\in\Uc$, let $\zeta^{u,A}$ be its movement by suppressing the jumps of $\zeta^u$ with $|x_1|>A$. 
Set 
\[
    \mu_A
    :=a+\int_{\{1\le |x_1|\le A\}}x_1\,\Lambda(\dd\mathbf x),
    \qquad
    v_A
    :=\sigma^2+
    \int_{\{0<|x_1|\le A\}}x_1^2\,\Lambda(\dd\mathbf x).
\]
Both quantities are finite by \eqref{eq:assumption-LevyMeasure}.
Then the L\'evy--It\^o decomposition gives that 
$\zeta^{u,A}_s-\zeta_0^u =\mu_As+\mathfrak m_s^{u,A}$, where $\mathfrak m^{u,A}$ is square-integrable martingale with quadratic variation $\langle\mathfrak m^{u,A}\rangle_s=v_As$. 
Write the active time of $u$ by 
\[
    \ell_u^{(b)}
    :=\int_{b_u}^{b_u\vee T}\ind{u\in\Uc_{s-}^{N,(b)}}\,\dd s.
\]
Then $\ell_u^{(b)}$ is a bounded stopping time for the shifted filtration
$(\mathcal F_{b_u+s})_{s\ge0}$.
Consequently, using the inequality $x-1\le \frac{1}{4}x^2$ and then Doob's inequality, we have 
\[
    \EE_{\xs}\bigg[ (\sup_{s\le\ell_u^{(b)}}\mathfrak m_s^{u,A}-1)_+ \bigg]
    \le
    \frac14\EE_{\xs}\!\left[
        \sup_{s\le\ell_u^{(b)}}|\mathfrak m_s^{u,A}|^2
    \right] \
    \le
    \EE_{\xs}\!\left[
        |\mathfrak m_{\ell_u^{(b)}}^{u,A}|^2
    \right]
    =
    v_A\EE_{\xs}[\ell_u^{(b)}].
\]
For labels not retained by time $T$, both sides are zero.  Therefore,   write $Q_u^{A,b}
    :=\sup_{0\le s\le\ell_u^{(b)}}\mathfrak m_s^{u,A}$, we have 
\begin{equation}\label{eq:lem-tight-2}
       \EE_{\xs} \bigg[ \sum_{u\in\Uc}(Q_u^{A,b}-1)_+\bigg]
    \le
    v_A\EE_{\xs}\bigg[\sum_{u\in\Uc}\ell_u^{(b)}\bigg]
    =Nv_AT,
\end{equation}
where the last equality is since exactly $N$ labels are active at every time.

\smallskip
\noindent\emph{Step 2: the upper bound.}
Fix $t\le T$ and a label $u=u_m$ active at $t$, and write $X_u(t)$ for
its position.  Write its ancestral line as
\[
    u_0=(i,\emptyset),u_1,\ldots,u_m=u.
\] 
Let $r_k:=b_{u_{k+1}}-b_{u_k}$ for $0\le k<m$
and $r_m:=t-b_{u_m}$, so that $r_k$ is the time
spent by the ancestral line on~$u_k$ and
$\sum_{k=0}^m r_k=t$.
Let $d_k$ be the distance between $u_k$ at birth and its parent; if $u_k$ is born at a mark $\mathbf x^k$ by following the coordinate
$x_{j_k}^k$, $j_k\ge2$, then we have 
\[
    d_k:=\zeta^{u_{k-1}}_{r_{k-1}} - \zeta^{u_k}_{0} =  x_1^k-x_{j_k}^k\ge0,
    \qquad 1\le k\le m.
\]
Thus, on $\{\tau_A^{(b)}>T\}$, we have the identity
\[
    X_u(t)
    =X_{u_0}(0)+\mu_At
     +\sum_{k=0}^m\mathfrak m_{r_k}^{u_k,A}
     -\sum_{k=1}^m d_k.
\]
A parent may remain active after producing children, so
$r_k\le\ell_{u_k}^{(b)}$ and thus 
$\mathfrak m_{r_k}^{u_k,A} \le Q_{u_k}^{A,b}:=\sup_{0\le s\le\ell_{u_k}^{(b)}}\mathfrak m_s^{u_k,A}$.

The core of the proof is the deterministic inequality
\[
    \sum_{k=0}^m Q_{u_k}^{A,b}-\sum_{k=1}^m d_k
    \le
    1+\sum_{k=1}^m\ind{d_k\le1}
      +\sum_{k=0}^m(Q_{u_k}^{A,b}-1)_+.
\]
To bound $\sum_{k=1}^m\ind{d_k\le1}$, set
\[
    \mathcal B_1
    :=\{\mathbf x\in\Pc:x_2>-\infty,\ x_1-x_2\le1\}.
\]
Since 
$\mathcal B_1
    \subset\{|x_1|>1\}\cup\{x_2\ge-2\}, 
$
 \eqref{eq:assumption-LevyMeasure} and \eqref{eqn:trun_ssMT} imply that
$\Lambda(\mathcal B_1)<\infty$.
Define $J_T^{(b)}$ as the number of  underlying $\mathcal B_1$-marks encountered
before $T$ by active labels:
\[
    J_T^{(b)}
    :=
    \sum_{u\in\Uc}\sum_{n\ge1}
    \ind{b_u+t_n^u\le T}\,
    \ind{u\in\Uc_{(b_u+t_n^u)-}^{N,(b)}}\,
    \ind{\xs_n^u\in\mathcal B_1}.
\]
By Poisson compensation for $\Delta$, 
\begin{align}
    \EE_{\xs}[J_T^{(b)}]
    &=
    \Lambda(\mathcal B_1)\,
    \EE_{\xs}\bigg[ \int_0^T
        \#\Uc_{s-}^{N,(b)}\,\dd s\bigg]=
    N\Lambda(\mathcal B_1) T.\label{eq:lem-tight-3}
\end{align}
Moreover, if $d_k\le1$, then the corresponding mark $\mathbf{x}^k \in \mathcal B_1$, since 
$x_1^k-x_2^k\le x_1^k-x_{j_k}^k=d_k\le1$.  
Thus   $$\sum_{k=1}^m\ind{d_k\le1}\le J_T^{(b)}.$$

Combining the inequalities above, and then taking
the supremum over all active labels and all $t\le T$, we deduce that, on event 
$\{\tau_A^{(b)}>T\}$, 
\begin{equation}\label{eqn:N,b_BLP_rightmost_bound}
    \sup_{0\le t\le T}M(\Xs_t^{N,(b)})
    \le M(\xs)+(\mu_A)_+ T+1+J_T^{(b)}
       +\sum_{u\in\Uc}(Q_u^{A,b}-1)_+.
\end{equation}
Combining the estimates \eqref{eq:lem-tight-1}, \eqref{eq:lem-tight-2}, \eqref{eq:lem-tight-3}  with this pathwise bound,  by Markov's
inequality we obtain, for $K>M(\xs)$, 
\[
\begin{aligned}
    \sup_{b>0}\PP_{\xs}\bigg(
        \sup_{0\le t\le T}M(\Xs_t^{N,(b)})>K
    \bigg)
    &\le NT\,\Lambda\{|x_1|>A\} \\
    &\quad+
    \frac{(\mu_A)_+ T+1+N\Lambda(\mathcal B_1)T+Nv_AT}{K-M(\xs)}.
\end{aligned}
\]
First let $K\to\infty$ with $A$ fixed, and then let $A\to\infty$.
The first term on the right vanishes by \eqref{eq:assumption-LevyMeasure} and \eqref{eq:assumption-kill}.  This proves the upper bound.

\smallskip
\noindent\emph{Step 3: the lower bound.}
For each $b>0$, Proposition~\ref{prop:finite-rate-monotonicity}(ii) allows us to couple $\Xs^{N,(b)}$ started from $\xs$ with $N$ independent selected L\'evy processes $\zeta^1,\ldots,\zeta^N$ started from $L(\xs)$ so that, almost surely,
\[
    L(\Xs_t^{N,(b)})\ge\min_{1\le i\le N}\zeta_t^i,
    \qquad t\ge0.
\]
Therefore, we have 
\[
 \sup_{b>0}\PP_{\xs}\left(
        \sup_{0\le t\le T}[-L(\Xs_t^{N,(b)})]>K
    \right)
    \le
    N\PP\left(
        \inf_{0\le t\le T}(\zeta_t-\zeta_0)<-K-L(\xs)
    \right).
\]
Since $\zeta$ has c\`adl\`ag paths, $\inf_{0\le t\le T}(\zeta_t-\zeta_0)$ is finite almost surely. 
Thus the probability in the right-hand side tends to $0$ as $K\to \infty$.
\end{proof}

\begin{proof}[Proof of Corollary~\ref{cor:rightmost-first-moment}]
    Fix $b>0$ and take $A=2$ in Step~2 of the proof of
Lemma~\ref{lem:truncation-compact-containment}.
Following the notations of Lemma~\ref{lem:truncation-compact-containment}, for a label $u=u_m$ active at time $t\le T$,
its ancestral line up to time $t$ visits distinct labels
$u_0,\ldots,u_m$ and spends time $r_k\le\ell_{u_k}^{(b)}$ on $u_k$. Hence
\[
    \sum_{k=0}^m\sum_{0<s\le r_k} \ind{|\Delta \zeta_s^{u_k}|>2}
        \Delta \zeta_s^{u_k}
    \;\le\;  \sum_{u\in\Uc}\sum_{0<s\le\ell_u^{(b)}} \ind{\Delta \zeta_s^u>2}
        \Delta \zeta_s^u
    =: S_T^{2,b}.
\]
Combining this with \eqref{eqn:N,b_BLP_rightmost_bound} we deduce that 
\[
\begin{aligned}
    \sup_{0\le s\le T} M(\Xs_s^{N,(b)})
    \le M(\xs)+1+(\mu_2)_+T+J_T^{(b)}
         +\sum_{w\in\Uc}(Q_w^{2,b}-1)_+ +S_T^{2,b}.
\end{aligned}
\]
Taking expectations and using \eqref{eq:lem-tight-2}
and~\eqref{eq:lem-tight-3} gives
\[
    \EE_{\xs}\!\left[\sup_{0\le s\le T} M(\Xs_s^{N,(b)})\right]
    \le M(\xs)+1+(\mu_2)_+T
       +NT\bigl(v_2+\Lambda(\mathcal{B}_1)\bigr)
       +\EE_{\xs}[S_T^{2,b}].
\]
Since exactly $N$ particles are active, Poisson compensation as
in~\eqref{eq:lem-tight-1} gives, for every $b>0$,
\[
    \EE_{\xs}[S_T^{2,b}]
    =NT\int_{y_1>2}y_1\,\Lambda(\dd\ys)<\infty.
\]
By Proposition~\ref{Prop_def_NBLP}, the truncated paths eventually
agree with $\Xs^N$ on $[0,T]$ almost surely. Each running maximum is
at least $M(\xs)$, so Fatou's lemma gives
\begin{equation*}
    \EE_{\xs}\!\left[\sup_{0\le s\le T} M(\Xs_s^N)\right]
    \le \liminf_{n\to\infty}
    \EE_{\xs}\!\left[
        \sup_{0\le s\le T} M(\Xs_s^{N,(n)})\right]<\infty. \qedhere
\end{equation*}
\end{proof}

\subsection{Monotone couplings for $N$-BLPs}\label{sec:couple_N,b_BLPs}

We first establish the monotone couplings for $(N,b)$-BLPs.
For $\xs,\ys\in \Pc$, write $\xs\prec\ys$ if $x_i\le y_i$ for every $i\ge1$.

\begin{proposition}[Finite-rate monotone couplings]
\label{prop:finite-rate-monotonicity}
The following couplings hold.
\begin{enumerate}
\item Let $\xs,\ys\in\Pc_{ N}$ with $\xs\prec\ys$ and    $0<b\le b'<\infty$.
The $(N,b)$-BLPs $\Xs^{N,(b)}$ started from $\xs$ and the $(N,b')$-BLPs $\widetilde{\Xs}^{N,(b')}$
started from $\ys$ can be coupled
so that almost surely,
\[
    \Xs_t^{N,(b)}\prec\widetilde{\Xs}_t^{N,(b')}
    \qquad\text{for every }t\ge0.
\]

 \item Let $b>0$ and $\xs\in\Pc_N$.
An $(N,b)$-BLP $\Xs^{N,(b)}$ started from $\xs$
and $N$ independent copies $\zeta^{(1)},\ldots,\zeta^{(N)}$
of the selected L\'evy process started from $0$
can be coupled so that almost surely,
\[   \sum_{i=1}^N\delta_{x_i+\zeta_t^{(i)}}
    \prec \Xs_t^{N,(b)}
    \qquad\text{for every }t\ge0.
\]
\end{enumerate}

\end{proposition}
The proof of Proposition~\ref{prop:finite-rate-monotonicity} is in Appendix~\ref{sec:appendix}.
We then take limit to extend the monotone couplings to the $N$-BLPs.
Recall that for $c\in\RR$ and $\xs=(x_i)_{i\ge1}\in\Pc$, we have
$\tau_c\xs=(x_i+c)_{i\ge1}$.

\begin{proposition}[Monotone  couplings for $N$-BLPs]
\label{prop:NBLP-semigroup-order}
The following couplings hold.
\begin{enumerate}
\item
Let $\xs,\ys\in\Pc_N$ with $\xs\prec\ys$. Two $N$-BLPs
$\Xs^N$ and $\tilde{\Xs}^N$ started from $\xs$ and $\ys$
respectively  can be coupled
so that almost surely, for every $t\ge 0$,
$\Xs_t^N\prec\tilde{\Xs}_t^N$. 

\item
Let $0<b<\infty$, and $\xs\in\Pc_{ N}, \ys\in\Pc_N$ with $\xs\prec\ys$.
An $(N,b)$-BLP $\Xs^{N,(b)}$ started from $\xs$ and an $N$-BLP $\tilde{\Xs}^N$,
started from $\ys$  can be coupled
so that almost surely, for every $t\ge 0$,
$\Xs_t^{N,(b)}\prec\tilde{\Xs}_t^N$.

\item
Let $\xs\in\Pc_N$ and $c\in\RR$.
Two $N$-BLPs $\Xs^N$ and $\tilde{\Xs}^N$,
started from $\xs$ and $\tau_c\xs$ respectively, can be coupled
so that almost surely, for every $t\ge 0$,
$\tilde{\Xs}_t^N=\tau_c\Xs_t^N$. 
\item Let $\xs=\sum_{i=1}^N\delta_{x_i}\in\Pc_N$.
An $N$-BLP $\Xs^N$ started from $\xs$ and $N$ independent
 selected L\'evy process $\zeta^{(1)},\ldots,\zeta^{(N)}$
started from $0$ can be coupled so that almost surely, for every $t\ge 0$, 
$  \sum_{i=1}^N\delta_{x_i+\zeta_t^{(i)}}\prec\Xs_t^N $.
\end{enumerate}
\end{proposition}

\begin{proof}
For (i) and (ii), 
We first establish the monotonicity
at a fixed time $t\ge0$:
\[
    P_tf(\xs)\le P_tf(\ys),
    \qquad
    P_t^{(b)}f(\xs)\le P_tf(\ys),
\]
for every bounded increasing Borel function $f$ on $\Pc_{ N}$.

For the first inequality, Proposition~\ref{prop:finite-rate-monotonicity}(i) and \eqref{eq:NBLP-kernel-convergence} give
\begin{equation}\label{eqn:NBLP_cou_fix_i}
    P_tf(\xs)
    =\lim_{n\to\infty}P_t^{(n)}f(\xs)
    \le\lim_{n\to\infty}P_t^{(n)}f(\ys)
    =P_tf(\ys).
\end{equation}
For the second inequality, Proposition~\ref{prop:finite-rate-monotonicity}(i) gives
\[
    P_t^{(b)}f(\xs)\le P_t^{(n)}f(\ys)
    \qquad\text{for every integer }n>b.
\]
Letting $n\to\infty$ and applying \eqref{eq:NBLP-kernel-convergence} yields 
\begin{equation}\label{eqn:NBLP_cou_fix_ii}
    P_t^{(b)}f(\xs)\le P_tf(\ys).
\end{equation}

We then prove for every
$0=t_0<t_1<\cdots<t_k$, there exists a coupling in each case such that,
almost surely, for all $j=0,\ldots,k$,
\[
\begin{aligned}
    \Xs_{t_j}^N       &\prec \widetilde{\Xs}_{t_j}^N
        &&\text{in \textup{(i)}},\\
    \Xs_{t_j}^{N,(b)} &\prec \widetilde{\Xs}_{t_j}^N
        &&\text{in \textup{(ii)}}.
\end{aligned}
\]
Indeed, by the Markov property (Lemma~\ref{cor_N,b_SMP_large} and 
Proposition~\ref{NBLP_SMP}), each process sampled at $t_0,\ldots,t_k$
is a Markov chain. If the two chains are in ordered states at
$t_{j-1}$, then the semigroup inequalities \eqref{eqn:NBLP_cou_fix_i} and \eqref{eqn:NBLP_cou_fix_ii} with $t=t_j-t_{j-1}$ show
that the distributions of their states at $t_j$ are also stochastically ordered. Hence starting from $(\xs,\ys)$ and iterating these couplings gives the
required coupling on $(t_0, t_1, \cdots, t_k)$.

Now we are ready to apply the following Proposition to prove (i) and(ii):
\begin{proposition}[{\cite[Theorem~4.6]{Le10}}]\label{prop:cite_coup_path} 
Let $E$ and $F$ be Polish spaces, and let $\prec$ be a relation such
that $\{(x,y)\in E\times F : x\prec y\}$ is closed in $E\times F$. Let $Y=(Y_t)_{t\ge0}$ and $Z=(Z_t)_{t\ge0}$ be c\`adl\`ag processes
taking values in $E$ and $F$, respectively. The following two statements are equivalent.
\begin{enumerate}
    \item[\textup{(a)}] There exists a coupling $(\widehat Y,\widehat Z)$ of the
    path laws of $Y$ and $Z$ such that
    \[
        \mathbb{P}\!\left(
            \widehat Y_t\prec\widehat Z_t
            \text{ for all }t\ge0
        \right)=1.
    \]

    \item[\textup{(b)}] For every integer $k\ge1$ and every choice of times
    $0\le t_1<\cdots<t_k<\infty$, there exists a coupling
    $\bigl((U_1,\ldots,U_k),(V_1,\ldots,V_k)\bigr)$ of
    $(Y_{t_1},\ldots,Y_{t_k})$ and $(Z_{t_1},\ldots,Z_{t_k})$
    such that
    \[
        \mathbb{P}\!\left(
            U_j\prec V_j \text{ for all }j=1,\ldots,k
        \right)=1.
    \]
\end{enumerate}
\end{proposition}
We  apply Proposition~\ref{prop:cite_coup_path} with $E=F=\Pc_{ N}$, taking $(Y,Z)=(\Xs^N,\widetilde{\Xs}^N)$
in \textup{(i)} and $(Y,Z)=(\Xs^{N,(b)},\widetilde{\Xs}^N)$
in \textup{(ii)}. To justify both applications, we verify the hypotheses of Proposition~\ref{prop:cite_coup_path}:
\begin{itemize}
\item  The set $\{(\xs,\ys)\in\Pc_N^2:\xs\prec\ys\}$
is closed, since $\xs\prec\ys$ if and only if
$x_i\le y_i$ for every $1\le i\le N$, and each
coordinate map $\xs\mapsto x_i$ is continuous on~$\Pc_N$.

\item For each pair $(Y,Z)$, the finite-dimensional couplings constructed
above verify condition~\textup{(b)} of Proposition~\ref{prop:cite_coup_path}.
\end{itemize}
It follows
from \textup{(b)}$\Rightarrow$\textup{(a)} that $Y$ and $Z$ can be
coupled so that, almost surely, $Y_t\prec Z_t$ for all $t\ge0$.
This proves \textup{(i)} and \textup{(ii)}.

\medskip 
For \textup{(iii)}, construct $\Xs^N$ and $\tilde{\Xs}^N$ from $\xs$ and $\tau_c\xs$ using the same family $(B^u,\Delta^u)_{u\in\Uc}$ as in Section~\ref{subsec:construct_N_BLP}. Then we have 
$ \tilde{\Xs}_s^{N,(n)}=\tau_c\Xs_s^{N,(n)}$ for every $n\ge1\text{ and }s\ge0$.
Applying Proposition~\ref{Prop_def_NBLP} on $[0,m]$ for each
$m\in\mathbb N$, we obtain that  almost surely,
    $\widetilde{\Xs}_t^N=\tau_c\Xs_t^N$ 
for all $t\ge0$.

\medskip 
For \textup{(iv)}, fix~$b>0$. The couplings in Proposition~\ref{prop:finite-rate-monotonicity}\textup{(ii)} and in Proposition~\ref{prop:NBLP-semigroup-order}\textup{(ii)} above (with~$\ys=\xs$) can be realized with the same process~$\Xs^{N,(b)}$. Thus, almost surely,
\begin{equation*}  \sum_{i=1}^N\delta_{x_i+\zeta_t^{(i)}}
    \prec\Xs_t^{N,(b)}\prec\Xs_t^N
    \qquad\text{for every }t\ge0\,.\qedhere
\end{equation*}
\end{proof}

\subsection{General initial states and the $C_0$-Feller property}\label{sec:SMP}

So far, we have restricted our construction to the case where
the~$N$-BLP starts with exactly~$N$ particles. However, the resulting
$\Pc_N$-valued process need not have the~$C_0$-Feller property.

Indeed, take~$N=2$, $\sigma^2=a=0$ and
$\Lambda=\delta_{(0,0,-\infty,\ldots)}$. Each particle stays at its
position and gives birth there at rate~$1$. Starting from~$(0,-n)$,
the system remains there until the first birth at~$0$, after which
both particles stay at~$0$. Hence, for
$f(x_1,x_2)=\exp\{-x_1^2-x_2^2\}\in C_0(\Pc_2)$ and every~$t>0$,
\begin{equation*}
    P_t f(0,-n)
    = e^{-t}f(0,-n)+(1-e^{-t})f(0,0)
    \longrightarrow 1-e^{-t}>0
    \qquad\text{as }n\to\infty\,.
\end{equation*}
Since~$(0,-n)$ leaves every compact subset of~$\Pc_2$,
we have~$P_t f\notin C_0(\Pc_2)$.

We next extend the~$N$-BLP to a~$C_0$-Feller process on the closure
of~$\Pc_N$ in~$\Pc$, namely
\begin{equation*}
    \Pc_{\le N}:=\{\xs\in\Pc:\#\xs\le N\}\,.
\end{equation*}
With the topology inherited from~$\Pc$, this space is Polish,
since the map~$\xs\mapsto(e^{x_1},\ldots,e^{x_N})$ is a homeomorphism
onto the closed set~$\{u\in\RR^N:u_1\ge\cdots\ge u_N\ge0\}$.

 \begin{proposition}\label{prop:NBLP-Feller-extension}
     For every $t\ge0$ and every sequence $(\xs_n)$ in $\Pc_N\subseteq \Pc_{\le N}$ converging
to $\xs\in\Pc_{\le N}$,  the measures $P_t(\xs_n,\cdot)$ converge
weakly  to a probability measure  on $\Pc_{\le N}$, which only depends on $t$ and $\xs$.
Writing $Q_t(\xs,\cdot)$ for this common limit,
we can express the convergence as
\begin{equation}\label{eqn:Feller_converg}
\Pc_{\le N}\supseteq \Pc_N\ni\xs_n\to\xs\in\Pc_{\le N}
    \quad\Longrightarrow\quad
    P_t(\xs_n,\cdot)\to Q_t(\xs,\cdot)
    \quad\text{weakly on }\Pc_{\le N}
    \qquad(t\ge0).
\end{equation}

Moreover, $(Q_t)_{t\ge 0}$ is a \textbf{Feller} semigroup on $\Pc_{\le N}$ and satisfies
\[
  Q_t(\xs,\cdot)=P_t(\xs,\cdot) \quad \text{ for every } t\ge 0, \quad \xs\in \Pc_N.
\]
 \end{proposition}

Proposition~\ref{prop:NBLP-Feller-extension} allows us to extend the definition of $N$-BLPs to more general state space $\Pc_{\le N}$.
\begin{definition}\label{def:NBLP-general-initial-state}
For $\xs\in\Pc_{\le N}$, the $N$-BLP with characteristics
$(\sigma^2,a,\Lambda)$ started from $\xs$ is the c\`adl\`ag Markov
process $\Xs^N$ with initial state $\xs$ and
transition semigroup $(Q_t)_{t\ge0}$ in
Proposition~\ref{prop:NBLP-Feller-extension}.
\end{definition}

Now we prove Proposition~\ref{prop:NBLP-Feller-extension}. For $c\in\RR$ and $\xs=(x_i)_{i\ge1}\in\Pc$, write
$\tau_c\xs:=(x_i+c)_{i\ge1}$, with the convention $-\infty+c=-\infty$. For notation simplicity, We write $\mu_n\Longrightarrow\mu$ for weak convergence of probability
measures on $\Pc_{\le N}$.
\begin{proof}[Proof of Proposition~\ref{prop:NBLP-Feller-extension}]
Let $\Pc_N\ni\xs_n\to\xs\in\Pc_{\le N}$. We prove that 
the probability measures $P_t(\xs_n,\cdot)$ converge weakly
to a probability measure depending only on $t$ and $\xs$, which we
denote by $Q_t(\xs,\cdot)$.

Fix $r\ge0$ and $\varepsilon>0$. Then
\begin{equation}\label{eqn:Q_approx_bound}
    \tau_{-\varepsilon}\xs\prec\xs_n
    \prec\tau_\varepsilon\xs^{[r]}
    \qquad\text{for all sufficiently large }n, 
\end{equation}
where \[
    \xs^{[r]}:=(x_1\vee(-r),\ldots,x_N\vee(-r),-\infty,\ldots)
    \in\Pc_N.
\]

We first prove tightness. For $R\ge0$, set
\[
    K_R:=\{\ys\in\Pc_{\le N}:y_1\le R\}.
\]
Then $K_R$ is compact and $K_R\uparrow\Pc_{\le N}$ as
$R\to\infty$. Taking $r=0$ and $\varepsilon=1$ in
\eqref{eqn:Q_approx_bound}, we deduce from
Proposition~\ref{prop:NBLP-semigroup-order} that, for some
$n_0\ge1$,
\[
    \sup_{n\ge n_0}P_t(\xs_n,K_R^c)
    \le P_t(\tau_1\xs^{[0]},K_R^c)
    \longrightarrow0
    \qquad(R\to\infty).
\]
Thus $\{P_t(\xs_n,\cdot):n\ge1\}$ is tight on $\Pc_{\le N}$.

Since $\xs^{[r]}\to\xs$ as $r\to\infty$, the tightness
argument above allows us to choose a sequence $r_k\to\infty$
and a probability measure $\nu$ such that
$P_t(\xs^{[r_k]},\cdot)\Longrightarrow\nu$. 
Let $\mu$ be any weak subsequential limit of
$P_t(\xs_n,\cdot)$. We claim that $\mu=\nu$.

For $\theta\in(0,\infty)^N$, define a function on $\Pc_{\le N}$ by 
$\ys\mapsto h_\theta(\ys)
    =\exp\!\Big(-\sum_{i=1}^N\theta_i e^{y_i}\Big)$.  
This function is bounded, continuous and decreasing with
respect to $\prec$. Moreover,
$h_\theta\circ\tau_c=h_{e^c\theta}$.

Fix $\varepsilon>0$ and $k\ge1$. By \eqref{eqn:Q_approx_bound}, for all sufficiently large $n$,   we have $\xs_n\prec\tau_\varepsilon\xs^{[r_k]}$. Since $\xs_n\in\Pc_N$ with $x_{n,N}>-\infty$, we also have $\tau_{-\varepsilon}\xs^{[r_\ell]}\prec\xs_n$
     for all $-r_\ell-\varepsilon\le x_{n,N}$. 
By Proposition~\ref{prop:NBLP-semigroup-order}, we obtain
\[
    P_t h_{e^\varepsilon\theta}(\xs^{[r_k]})
    \le P_t h_\theta(\xs_n)
    \le P_t h_{e^{-\varepsilon}\theta}(\xs^{[r_\ell]}).
\]
Letting first $\ell\to\infty$ and then $n\to\infty$ along
the subsequence for which $P_t(\xs_n,\cdot)\Longrightarrow\mu$,
we deduce that
\[
    P_t h_{e^\varepsilon\theta}(\xs^{[r_k]})
    \le \int_{\Pc_{\le N}}h_\theta\,d\mu
    \le \int_{\Pc_{\le N}}h_{e^{-\varepsilon}\theta}\,d\nu.
\]
Letting $k\to\infty$ gives
\[
    \int_{\Pc_{\le N}}h_{e^\varepsilon\theta}\,d\nu
    \le \int_{\Pc_{\le N}}h_\theta\,d\mu
    \le \int_{\Pc_{\le N}}h_{e^{-\varepsilon}\theta}\,d\nu.
\]
As $\varepsilon\downarrow0$, both bounds converge to
$\int_{\Pc_{\le N}}h_\theta\,d\nu$ by dominated convergence theorem.
Hence
\[
    \int_{\Pc_{\le N}}h_\theta\,d\mu
    =\int_{\Pc_{\le N}}h_\theta\,d\nu,
    \qquad \theta\in(0,\infty)^N.
\]
Thus the images of $\mu$ and $\nu$ under the map
$\ys\longmapsto\Phi(\ys):=(e^{y_1},\ldots,e^{y_N})$
have the same Laplace transform, thus they are the same probability measure. Since $\Phi$ is a homeomorphism onto its image, we conclude that $\mu=\nu$.

The uniqueness of the subsequential limit yields
a probability measure $Q_t(\xs,\cdot)$ such that
\begin{equation}\label{eq:Feller-padding-limit}    P_t(\xs_n,\cdot)\Longrightarrow Q_t(\xs,\cdot)
    \qquad\text{whenever }\Pc_N\ni\xs_n\to\xs\in\Pc_{\le N}.
\end{equation}
In particular, taking the constant sequence $\xs_n=\xs$
for $\xs\in\Pc_N$ gives
\begin{equation}\label{eqn:PQ_PN}
    Q_t(\xs,\cdot)=P_t(\xs,\cdot)
    \qquad\text{for all }\xs\in\Pc_N.
\end{equation}
By~\eqref{eq:Feller-padding-limit}, $Q_t$ maps
$C_b(\Pc_{\le N})$ into itself.
Hence the semigroup property extends from $\Pc_N$
to $\Pc_{\le N}$ by continuity.
To show $(Q_t)_{t\ge 0}$ is a Feller semigroup on $\Pc_{\le N}$,
by \cite[Theorem~19.6]{Kal02}  it remains to show that~$Q_t f$ vanishes at infinity
and that~$Q_t f\to f$ pointwise as~$t\downarrow0$.

Indeed,
by Stone--Weierstrass and contractivity, it suffices to
verify both properties for~$h_\theta$.
By~\eqref{eq:Feller-padding-limit} and
Proposition~\ref{prop:NBLP-semigroup-order}\textup{(i), (iv)},
for $s\ge r\ge0$,
\begin{equation*}
     P_t h_\theta(\xs^{[r]})
    \le P_t h_\theta(\xs^{[s]})
    \le \EE[h_\theta(\tau_{D_t}\xs^{[s]})],
    \qquad D_t:=\min_{1\le i\le N}\zeta_t^{(i)}\,.
\end{equation*}
Letting $s\to\infty$ and applying~\eqref{eq:Feller-padding-limit}
and dominated convergence theorem, we obtain
\begin{equation*}
    P_t h_\theta(\xs^{[r]})
    \le Q_t h_\theta(\xs)
    \le \EE[h_\theta(\tau_{D_t}\xs)].
\end{equation*}
For fixed~$t$, by dominated convergence theorem the upper bound $\EE[h_\theta(\tau_{D_t}\xs)]\to 0$ as~$x_1\to\infty$.
As~$t\downarrow0$, the two bounds tend to
$h_\theta(\xs^{[r]})$ and~$h_\theta(\xs)$, respectively,
by right-continuity and dominated convergence theorem.
Letting~$r\to\infty$ gives~$Q_t h_\theta(\xs)\to h_\theta(\xs)$.
\end{proof}

\section{The existence of the asymptotic velocity of $N$-BLPs } \label{sec:velocity}
Having constructed the $N$-BLP, we now ask whether its particles
have a common finite asymptotic velocity.
We give a necessary and sufficient condition in terms of~$\Lambda$
in this section.

\begin{assumption}\label{Assum:levy}  \begin{equation}\label{eqn:Levy_1st_moment}
    \int_{\{|x_1|>1\}} |x_1|\,\Lambda(\dd\xs)<\infty.
    \end{equation}
    \end{assumption}
    \begin{remark}
    Recall that the selected L\'evy process $\zeta$ defined in \eqref{eqn:def_zeta} has characteristic triplet $(\sigma^2, a , \Lambda_1)$. Here we take $\zeta_0=0$. 
By~\cite[Theorems~25.3 and~25.18]{Sat99},
for each~$t>0$,
\[   \text{Assumption~\ref{Assum:levy} holds}
    \quad\Longleftrightarrow\quad
    \EE[|\zeta_t|]<\infty
    \quad\Longleftrightarrow\quad
    \EE\!\left[\sup_{0\le s\le t}|\zeta_s|\right]<\infty.
\]
\end{remark}
If~$\Lambda\left(\left\{\xs:\#\xs\ge2\right\}\right)=0$, the $N$-BLP reduces to $N$
independent L\'evy processes. By the strong law of large numbers
and its converse, the particles then have a common finite asymptotic
velocity almost surely if and only if Assumption~\ref{Assum:levy} holds.
We therefore restrict attention to the following case.
\begin{assumption}\label{Assum:supercritical}
\begin{equation}   \label{non-extin}
        \Lambda\left(\left\{\xs:\#\xs\ge2\right\}\right)
        >0.
\end{equation}
\end{assumption}

\begin{proposition}\label{thm:exist}
Suppose that \eqref{eq:intro-construction}, \eqref{eq:assumption-kill} and Assumption~\ref{Assum:supercritical} hold. Fix $N\in\NN$ and a deterministic initial
state $\xs\in\Pc_N$. The following statements are equivalent.
\begin{enumerate}
    \item   Assumption~\ref{Assum:levy} holds.
\item There exists a deterministic $v_N^{\mathrm{BLP}}\in\RR$  such that
\begin{equation}\label{eqn:velocity}
      \lim_{t\to \infty}\frac{M(\Xs_t^N)}{t}
		=\lim_{t\to \infty}\frac{L(\Xs_t^N)}{t}
		=v_N^{\mathrm{BLP}}
      \qquad \PP_\xs\text{-a.s. }
    \end{equation}
\end{enumerate}
In this case, the convergence in \eqref{eqn:velocity} also holds in $L^1(\PP_\xs)$.
Moreover,  the speed $v_N^{\mathrm{BLP}}$  does not depend on $\xs$. Writing $\mathbf{0}=N\delta_0$, we have  \begin{equation}\label{eqn:vN_var_repre}
 v_N^{\mathrm{BLP}}=\inf_{k\in \NN}\frac{\EE_{\mathbf{0}}[M(\Xs_k^N)]}{k}=\sup_{k\in \NN}\frac{\EE_{\mathbf{0}}[L(\Xs_k^N)]}{k}.
\end{equation}
\end{proposition}

To prove (i) $\Rightarrow$ (ii) in Proposition~\ref{thm:exist}, we first consider the system
on a uniform time grid. A coupling argument and the strong law of
large numbers yield upper and lower bounds on the speed along this
grid. We then extend these bounds to all times by controlling the
oscillations between successive grid points (Lemma~\ref{lem:exact-block-couplings}). Finally, a diameter
estimate (Lemma~\ref{lem:cloud}) ensures that the gap between the two bounds vanishes as
the grid spacing tends to infinity.

Let us now establish the required estimates on the oscillations and the diameter of $\Xs^N$. We start with introducing some notations. 
To bound the upward displacement of the rightmost particle, let
\[
    U_t:=\sup_{0\le s\le t}M(\Xs_s^N), \qquad t\ge 0
\]
be the running maximum of the $N$-BLPs under $\PP_{\mathbf{0}}$.
Under \eqref{eqn:Levy_1st_moment}, Corollary~\ref{cor:rightmost-first-moment} implies that 
\begin{equation}\label{eq:U_T-exp}
\EE_{\mathbf{0}}[U_t]<\infty, \qquad \forall t\ge 0. 
\end{equation}
For downward displacements, let $\zeta^{(1)},\ldots,\zeta^{(N)}$
be independent copies of the selected L\'evy process $\zeta$ started
from $0$. Write $a^+:=\max\{a,0\}$ and $a^-:=\max\{-a,0\}$. Set
\[
    \zeta_T^\downarrow
    :=\sup_{0\le s\le T}(\zeta_s)^-,
    \qquad
    \zeta_{T,N}^\downarrow
    :=\max_{1\le i\le N}\sup_{0\le s\le T}
      \bigl(\zeta_s^{(i)}\bigr)^-.
\]
Recall from \eqref{nota: M,L,diam} that, for $\xs\in\Pc_N$,
$M(\xs)=x_1$ and $L(\xs)=x_N$ are the positions of its rightmost
and leftmost particles, respectively. For real-valued random variables $X$ and $Y$, we write
$X\preceq_{\mathrm{st}}Y$ if they can be coupled so that
$X\le Y$ almost surely.

\begin{lemma}[]
\label{lem:exact-block-couplings}
Let $T\ge0$ and $\xs\in\Pc_N$. 
Under $\PP_{\xs}$ we have 
\begin{align}
    \sup_{0\le s\le T}\bigl(M(\Xs_s^N)-M(\xs)\bigr)
        &\preceq_{\mathrm{st}} U_T,\label{eq:M+}\\
    \sup_{0\le s\le T}\bigl(M(\Xs_s^N)-M(\xs)\bigr)^-
        &\preceq_{\mathrm{st}} \zeta_T^\downarrow,\label{eq:M-}\\
    \sup_{0\le s\le T}\bigl(L(\Xs_s^N)-L(\xs)\bigr)^-
        &\preceq_{\mathrm{st}} \zeta_{T,N}^\downarrow\label{eq:L-}.
\end{align}
Moreover, under Assumption~\ref{Assum:levy}, all three bounds are integrable,
thus $M(\Xs_T^N),L(\Xs_T^N)\in\mathcal{L}^1(\PP_{\xs})$.
\end{lemma}

\begin{proof}

Since~$\tau_{-M(\xs)}\xs\prec\mathbf{0}$,
Proposition~\ref{prop:NBLP-semigroup-order}\textup{(i), (iii)}
allows us to couple~$\Xs^N$ with an $N$-BLP~$\widetilde{\Xs}^N$
started from~$\mathbf{0}$ so that, almost surely,
\begin{equation*}
    M(\Xs_s^N)-M(\xs)\le M(\widetilde{\Xs}_s^N)
    \qquad\text{for all }0\le s\le T\,.
\end{equation*}
Taking suprema over~$[0,T]$ gives~\eqref{eq:M+}.

For the lower bounds, we use the coupling between $\Xs^N$ and the $N$ independent
selected L\'evy processes    $(\zeta^{(i)})_{1\le i\le N}$ in
Proposition~\ref{prop:NBLP-semigroup-order}\textup{(iv)}.
In that coupling, almost surely for every $s\in[0,T]$,
\[
\begin{aligned}
    M(\Xs_s^{N})-M(\xs)
    &\ge \zeta_s^{(1)},\\
    L(\Xs_s^{N})-L(\xs)
    &\ge \min_{1\le i\le N}\bigl(x_i-L(\xs)+\zeta_s^{(i)}\bigr)
     \ge \min_{1\le i\le N}\zeta_s^{(i)}.
\end{aligned}
\]
Taking negative parts and then suprema over $[0,T]$ yields
\begin{align}
    \sup_{0\le s\le T}\bigl(M(\Xs_s^{N})-M(\xs)\bigr)^-
    &\le \sup_{0\le s\le T}\bigl(\zeta_s^{(1)}\bigr)^-,\label{eqn:M-_zeta-}\\
    \sup_{0\le s\le T}\bigl(L(\Xs_s^{N})-L(\xs)\bigr)^-
    &\le \max_{1\le i\le N}\sup_{0\le s\le T}
           \bigl(\zeta_s^{(i)}\bigr)^-
     = \zeta_{T,N}^\downarrow.
\end{align}
Since $\zeta^{(1)}$ has the law of $\zeta$, the upper bound in \eqref{eqn:M-_zeta-} has the law of $\zeta_T^\downarrow$, thus we prove \eqref{eq:M-} and \eqref{eq:L-}.

Finally, under Assumption~\ref{Assum:levy},
$\EE[\sup_{0\le s\le T}|\zeta_s|]<\infty$, so
$\zeta_T^\downarrow$ and $\zeta_{T,N}^\downarrow$ are integrable.
\eqref{eq:U_T-exp} gives the integrability of $U_T$. As
$L(\Xs_T^N)\le M(\Xs_T^N)$, both $M(\Xs_T^N)$ and $L(\Xs_T^N)$
belong to $\mathcal{L}^1(\PP_{\xs})$.
\end{proof}

\begin{lemma}\label{lem:cloud}
Under Assumptions~\ref{Assum:levy} and~\ref{Assum:supercritical}, the $N$-BLP started from $\mathbf{0}=N\delta_0$ satisfies
\begin{equation}\label{eqn: diam_fin}
    \sup_{n\in\NN_0}
    \EE_{\mathbf{0}}\!\left[\operatorname{diam}(\Xs_n^N)\right]<\infty\,.
\end{equation}
\end{lemma}

\begin{proof}
Fix $\xs\in\Pc_N$. Under $\PP_{\xs}$, for $r>0$, on the event 
$$A_r:=\{L(\Xs_1^N)\ge M(\xs)-r\},$$
we have 
\[
    \operatorname{diam}(\Xs_1^N)
    \le r+\bigl(M(\Xs_1^N)-M(\xs)\bigr)^+ \quad \text{ on } A_r.
\]
While on the event $A_r^c$, we have
\[
\operatorname{diam}(\Xs_1^N)
    \le \operatorname{diam}(\xs)+\bigl(M(\Xs_1^N)-M(\xs)\bigr)^+ +\bigl(L(\Xs_1^N)-L(\xs)\bigr)^-\quad \text{ on } A_r^c.
\]
Combining two inequalities above we deduce that 
\begin{align*}
    \operatorname{diam}(\Xs_1^N)
    &\le \operatorname{diam}(\xs)\mathbbm{1}_{A_r^c}+r+\bigl(M(\Xs_1^N)-M(\xs)\bigr)^+ +\bigl(L(\Xs_1^N)-L(\xs)\bigr)^-.
\end{align*}
Taking expectations, then applying \eqref{eq:M+} and \eqref{eq:L-} yields
\begin{equation}\label{eqn:diam_itera}
    \EE_{\xs}[\operatorname{diam}(\Xs_1^N)]
    \le \operatorname{diam}(\xs)(1- \PP_{\xs}(A_r))
       +r+\EE_{\mathbf{0}}[U_1]+\EE[\zeta_{1,N}^{\downarrow}].
\end{equation}
To further  derive a uniform bound on all integer times $n$, we need the following fact:
\begin{lemma}\label{lem: time 1_prob_low}
Under Assumption~\ref{Assum:supercritical}, there exists $r>0$ and $\delta>0$, such that 
    \begin{equation}\label{time 1_prob_low}
    \inf_{\xs\in \Pc_N}\PP_{\xs}\left(L(\Xs_1^N)\ge M(\xs)-r\right)\ge \delta.
\end{equation}
\end{lemma}

We now show how \eqref{eqn:diam_itera} and \eqref{time 1_prob_low} imply \eqref{eqn: diam_fin}.
Indeed, by Proposition~\ref{NBLP_SMP}, the conditional law of $\Xs_{n+1}^N$
given $\Xs_n^N$ is $P_1(\Xs_n^N,\cdot)$. Applying \eqref{eqn:diam_itera} with initial state $\Xs_n^N$ and taking expectations, we derive that for every $n\ge0$,
\[    \EE_{\mathbf{0}}\!\left[\operatorname{diam}(\Xs_{n+1}^N)\right]
    \le (1-\delta)\,
        \EE_{\mathbf{0}}\!\left[\operatorname{diam}(\Xs_n^N)\right]
        +r+\EE_{\mathbf{0}}[U_1]+\EE[\zeta_{1,N}^{\downarrow}].
\]
Since $\Xs_0^N=\mathbf{0}$ has diameter zero, iterating this inequality
yields, for every $n\ge1$,
\begin{equation*}    \EE_{\mathbf{0}}\!\left[\operatorname{diam}(\Xs_n^N)\right]
    \le \bigl(r+\EE_{\mathbf{0}}[U_1]
                 +\EE[\zeta_{1,N}^{\downarrow}]\bigr)
          \sum_{j=0}^{n-1}(1-\delta)^j\le \frac{r+\EE_{\mathbf{0}}[U_1]                +\EE[\zeta_{1,N}^{\downarrow}]}{\delta}.
\end{equation*}
Under Assumption~\ref{Assum:levy}, this bound is finite and independent of $n$.
\end{proof}    

\begin{proof}[Proof of Lemma~\ref{lem: time 1_prob_low}]
     By  Proposition~\ref{prop:NBLP-semigroup-order}\textup{(iii)},
\begin{equation}\label{eqn:PxAr}
    \PP_{\xs}\left(L(\Xs_1^N)\ge M(\xs)-r\right)
    =\PP_{\tau_{-M(\xs)}\xs}\!\left(L(\Xs_1^N)\ge-r\right).
\end{equation}
Therefore, we can assume that $M(\xs)=0$. 

We then bound \eqref{eqn:PxAr} by coupling $\Xs_1^N$ with another $N$-BLP started from one particle at $0$. 
More precisely, for $\xs\in\Pc_N$ with $M(\xs)=0$, we have $\delta_0\prec\xs$. We claim that  we can
couple the $N$-BLP $\hat{\Xs}^{N}$ started from $\delta_0$ and $\Xs^N$ started from $\xs$ so that
$\hat{\Xs}_1^{N}\prec\Xs_1^N$ almost surely. 

Let us first prove this claim.
Since  Proposition~\ref{prop:NBLP-semigroup-order} is stated for $N$-BLPs on $\Pc_N$ instead of $\Pc_{\le N}$, we can not directly apply it to $N$-BLPs started from $\delta_0 \in \Pc_{\le N}$. Nonetheless, for all sufficiently large~$s$, we have
$(\delta_0)^{[s]}\prec\xs$ in~$\Pc_N$, so
Proposition~\ref{prop:NBLP-semigroup-order}\textup{(i)}
gives the claim with~$\delta_0$ replaced by~$(\delta_0)^{[s]}$.
Letting~$s\to\infty$, the claim follows from
Proposition~\ref{prop:NBLP-Feller-extension}
and the closedness of~$\prec$ on~$\Pc_{\le N}$.

By Assumption~\ref{Assum:supercritical}, with positive probability  $\hat{\Xs}^{N}$ has $N$ particles at time one.
As $[-r,\infty)\uparrow\mathbb{R}$,
\[   \PP_{\delta_0}\!\left(\#\hat{\Xs}_1^{N}=N,  L(\hat{\Xs}_1^{N})\ge -r\right)
    \;\uparrow\;    \PP_{\delta_0}\!\left(\#\hat{\Xs}_1^{N}=N\right)>0
    \qquad (r\to\infty).
\]
Therefore, we can choose $r>0$ and $\delta>0$ such that 
\begin{equation}\label{eqn:low_delta}
\PP_{\delta_0}\!\left(\#\hat{\Xs}_1^{N}=N,  L(\hat{\Xs}_1^{N})\ge -r\right)= \delta.
\end{equation}
Combining \eqref{eqn:low_delta} and the fact that $\hat{\Xs}_1^{N}\prec\Xs_1^N$ almost surely, 
\[
    \PP_{\xs}(A_r)
    =\PP_{\xs}\!\left(L(\Xs_1^N)\ge-r\right)
\ge\PP_{\delta_0}\!\left(\#\hat{\Xs}_1^{N}=N,  L(\hat{\Xs}_1^{N})\ge -r\right)
    =\delta,
\]
thus proving
$\inf_{\xs\in\Pc_N}\PP_{\xs}\left(L(\Xs_1^N)\ge M(\xs)-r\right)\ge\delta$.
\end{proof}

We next prove the existence of the speed by a block argument
inspired by~\cite[Section~7]{MaRa2021}.

\begin{proof}[Proof of (i) $\Rightarrow$ (ii) in Proposition~\ref{thm:exist}.]
Since $N\delta_{L(\xs)}\prec\xs\prec N\delta_{M(\xs)}$
for every $\xs\in\Pc_N$, by Proposition~\ref{prop:NBLP-semigroup-order}
\textup{(i), (iii)}, it suffices to prove the result
for $\xs=\mathbf{0}=N\delta_0$.

\begingroup
\emergencystretch=2em
The proof consists of three steps: Step 1 establishes a coupling to bound $\limsup_{j\to\infty}\frac{M(\Xs_{jk}^N)}{jk}$ and  $ \liminf_{j\to\infty}\frac{L(\Xs_{jk}^N)}{jk}$ for each integer $k\ge 1$; Step 2 utilizes these bounds and Lemma~\ref{lem:exact-block-couplings}, Lemma~\ref{lem:cloud} to derive a.s. convergence; Step 3 proves the $\mathcal{L}^1$ convergence by showing uniform integrability.\par
\endgroup

\textbf{\emph{Step 1: Coupling.}} Fix an integer $k\ge1$. We build a process
$\Xs^{N,\uparrow}$, coupled with $\Xs^N$, that evolves as an $N$-BLP between successive times $\{jk\}_{j\ge 1}$, and at each time $jk$ it moves all its particles
to the position of its rightmost particle. Initially,
$\Xs_0^N=\Xs_0^{N,\uparrow}=\mathbf{0}=N\delta_0$. Then we realize the coupling inductively as follows.

Suppose by induction we have built $\Xs_{jk}^{N,\uparrow}$ in the time interval $[0,jk]$ with $\Xs_{jk}^N\prec\Xs_{jk}^{N,\uparrow}$. 
Conditionally on the history, we apply Proposition~\ref{prop:NBLP-semigroup-order}\textup{(i)} to couple $(\Xs_{jk+s}^N)_{0\le s\le k}$ with an $N$-BLP $\Ys^{(j)}$
started from $\Xs_{jk}^{N,\uparrow}$ so that, almost surely,
$
\Xs_{jk+s}^N\prec\Ys_s^{(j)}$ for all $0\le s\le k$.
Then we set
\[
 \Xs_{jk+s}^{N,\uparrow}=
 \begin{cases}
    \Ys_s^{(j)}, & 0\le s<k,\\
    N\delta_{M(\Ys_k^{(j)})}, & s=k.
 \end{cases}
\]
Thus at time $(j+1)k$ we still have 
\[
\Xs_{(j+1)k}^N\prec\Ys_k^{(j)}\prec N\delta_{M(\Ys_k^{(j)})}
 =\Xs_{(j+1)k}^{N,\uparrow}.
\]
Iterating this we have almost surely $\Xs_t^N\prec\Xs_t^{N,\uparrow}$ for all $t\ge0$.

\textbf{\emph{Step 2: a.s. convergence.}} By construction, for each $j$, 

\[
\mathcal{L}\!\left(M(\Xs_{(j+1)k}^{N,\uparrow})-M(\Xs_{jk}^{N,\uparrow}) \,\middle|\,(\Xs_s^N,\Xs_s^{N,\uparrow}):0\le s\le jk\right)
 =\mathcal{L}_{\mathbf{0}}\!\left(M(\Xs_k^N)\right).
\]
Here~$\mathcal{L}_{\mathbf{0}}(Y)$ denotes the law of a random variable~$Y$ under~$\PP_{\mathbf{0}}$.
Thus $(M(\Xs_{jk}^{N,\uparrow}))_{j\ge0}$ is a random walk with
integrable increments by \eqref{eq:M+}.

Invoking the strong law of large numbers, we deduce that
\begin{equation}\label{eqn:block_upp}
 \limsup_{j\to\infty}\frac{M(\Xs_{jk}^N)}{jk}
 \le \lim_{j\to\infty}\frac{M(\Xs_{jk}^{N,\uparrow})}{jk}
 = \frac{\EE_{\mathbf{0}}[M(\Xs_k^N)]}{k}\qquad\text{almost surely}.
\end{equation}
 With the same reasoning, 
\begin{equation}\label{eqn:block_low}
 \liminf_{j\to\infty}\frac{L(\Xs_{jk}^N)}{jk}
 \ge \frac{\EE_{\mathbf{0}}[L(\Xs_k^N)]}{k}
 \qquad\text{almost surely}.
\end{equation}
To extend the above bounds from skeletons $\{jk\}_{j\ge 0}$ to all $t\ge 0$, we control the oscillations. By the Markov property at $jk$ (Proposition~\ref{NBLP_SMP}) and
\eqref{eq:M+}, \eqref{eq:L-}, for $y>0$,
\begin{align*}
 \PP_{\mathbf{0}}\!\left(\sup_{0\le s\le k} M(\Xs_{jk+s}^N)
        >M(\Xs_{jk}^N)+y\right)&\le \PP(U_k>y),\\
 \PP_{\mathbf{0}}\!\left(\inf_{0\le s\le k} L(\Xs_{jk+s}^N)
        <L(\Xs_{jk}^N)-y\right)&\le \PP(\zeta_{k,N}^{\downarrow}>y).
\end{align*}
For any $\varepsilon>0$, we have $\sum_j \PP(U_k>\varepsilon jk)<\infty$ and $\sum_j \PP(\zeta_{k,N}^{\downarrow}>\varepsilon jk)<\infty$ since
$U_k$ and $\zeta_{k,N}^{\downarrow}$ are integrable.
By the Borel--Cantelli Lemma, almost surely, for each rational $\varepsilon>0$
and all sufficiently large $j$,
\begin{equation}\label{eqn:block_osc_bound}
 L(\Xs_{jk}^N)-\varepsilon jk
 \le L(\Xs_t^N)\le M(\Xs_t^N)
 \le M(\Xs_{jk}^N)+\varepsilon jk
 \qquad (jk\le t\le(j+1)k).
\end{equation}
Combining \eqref{eqn:block_upp}, \eqref{eqn:block_low} and \eqref{eqn:block_osc_bound}, it yields that
\begin{equation}\label{eqn:k_two_bounds}
     \frac{\EE_{\mathbf{0}}[L(\Xs_k^N)]}{k}\le \liminf_{t\to\infty}\frac{L(\Xs_t^N)}{t}
 \le\limsup_{t\to\infty}\frac{M(\Xs_t^N)}{t}\le \frac{\EE_{\mathbf{0}}[M(\Xs_k^N)]}{k} \qquad\text{almost surely}.
\end{equation}
Since \eqref{eqn:k_two_bounds} holds for every $k\in \NN$, we can obtain
\begin{equation}\label{eqn:k_exact_bound}
    \sup_{k\ge 1}\frac{\EE_{\mathbf{0}}[L(\Xs_k^N)]}{k}\le \liminf_{t\to\infty}\frac{L(\Xs_t^N)}{t}
 \le\limsup_{t\to\infty}\frac{M(\Xs_t^N)}{t}\le \inf_{k\ge 1}\frac{\EE_{\mathbf{0}}[M(\Xs_k^N)]}{k} \qquad\text{almost surely}.
\end{equation}

Observe $\operatorname{diam} (\Xs_k^N)=M(\Xs_k^N)-L(\Xs_k^N)$ and Lemma~\ref{lem:cloud} imply 
\[
\frac{\EE_{\mathbf{0}}[M(\Xs_k^N)]}{k}- \frac{\EE_{\mathbf{0}}[L(\Xs_k^N)]}{k}=\frac{\EE_{\mathbf{0}} [\operatorname{diam} (\Xs_k^N)]}{k}\to 0 \qquad \text{ as } k \to \infty.
\]
We thus have 
\begin{equation}
   0\le \inf_{k\ge 1}\frac{\EE_{\mathbf{0}}[M(\Xs_k^N)]}{k}-\sup_{k\ge 1}\frac{\EE_{\mathbf{0}}[L(\Xs_k^N)]}{k} \le \frac{\EE_{\mathbf{0}}[M(\Xs_k^N)]}{k}- \frac{\EE_{\mathbf{0}}[L(\Xs_k^N)]}{k} \to 0 \qquad \text{ as } k \to \infty,
\end{equation}
which implies we can define
\begin{equation}\label{eqn:vN_def}
 v_N^{\mathrm{BLP}}:=\inf_{k\ge 1}\frac{\EE_{\mathbf{0}}[M(\Xs_k^N)]}{k}=\sup_{k\ge 1}\frac{\EE_{\mathbf{0}}[L(\Xs_k^N)]}{k}.
\end{equation}
Combining \eqref{eqn:k_exact_bound} and \eqref{eqn:vN_def} we have the a.s. convergence
\begin{equation}
    \liminf_{t\to\infty}\frac{L(\Xs_t^N)}{t}
 =\limsup_{t\to\infty}\frac{M(\Xs_t^N)}{t}= v_N^{\mathrm{BLP}} \qquad \text{ almost surely}.
\end{equation}

\textbf{\emph{Step 3: $\mathcal{L}^1$ convergence.}}
Since $L(\Xs_t^N)/t$ and $M(\Xs_t^N)/t$ both converge almost surely to
$v_N^{\mathrm{BLP}}$, it remains to prove that they are uniformly integrable
for $t\ge1$.
Since $|L(\xs)|\vee|M(\xs)|=M(\xs)\vee[-L(\xs)]$ and
$z\mathbf{1}_{\{z>2K\}}\le2(z-K)^+$ for $z\ge0$, it suffices to show that
\begin{equation}\label{eqn:uni_int}
  \lim_{K\to\infty}\sup_{t\ge1}
  \EE_{\mathbf{0}}\!\left[
    \left(\frac{M(\Xs_t^N)}{t}-2K\right)^+
   +\left(\frac{L(\Xs_t^N)}{t}+2K\right)^-
  \right]=0.
\end{equation}
For the first term in \eqref{eqn:uni_int}, take $k=1$ in Step~1. Since $M(\Xs_t^N)\le M(\Xs_t^{N,\uparrow})$, for $K>0$ and $t\ge 1$,
\[
 \left(\frac{M(\Xs_t^N)}{t}-2K\right)^+
 \le \bigg(\frac{M(\Xs_{\lfloor t\rfloor}^{N,\uparrow})}{{\lfloor t\rfloor}}-K\bigg)^+
   +\bigl(M(\Xs_t^{N,\uparrow})-M(\Xs_{\lfloor t\rfloor}^{N,\uparrow})-K\bigr)^+.
\]
By construction,
$ M(\Xs_t^{N,\uparrow})-M(\Xs_{\lfloor t\rfloor}^{N,\uparrow})$ has the same law as 
$M(\Xs_{t-\lfloor t\rfloor}^N)$ under $\mathbb{P}_{\mathbf{0}}$. 
Taking expectations and then the supremum over $t\ge1$ gives
\begin{equation}\label{eqn:M_uni}
\sup_{t\ge1}\EE_{\mathbf{0}}\!\left[
     \Big(\frac{M(\Xs_t^N)}{t}-2K\Big)^+\right]
 \le \sup_{n\ge1}\EE\!\left[
     \Big(\frac{M(\Xs_n^{N,\uparrow})}{n}-K\Big)^+\right]
 +\EE_{\mathbf{0}}\!\left[
     \Big(\sup_{0\le s\le1}M(\Xs_s^N)-K\Big)^+\right].
\end{equation}
By Step~2, $(M(\Xs_n^{N,\uparrow}))_{n\ge0}$ has integrable i.i.d.\
increments,
so $\{M(\Xs_n^{N,\uparrow})/n:n\ge1\}$ is uniformly integrable.
In particular,
\[
 \lim_{K\to\infty}\sup_{n\ge1}
 \EE\!\left[
   \left(\frac{M(\Xs_n^{N,\uparrow})}{n}-K\right)^+
 \right]=0.
\]
By \eqref{eq:U_T-exp}, $ \EE_{\mathbf{0}}\!\left[
   \sup_{0\le s\le1}M(\Xs_s^N)
 \right]<\infty.$
the dominated convergence theorem yields
\[
 \lim_{K\to\infty}
 \EE_{\mathbf{0}}\!\left[
   \left(\sup_{0\le s\le1}M(\Xs_s^N)-K\right)^+
 \right]=0.
\]

For the second term in \eqref{eqn:uni_int}, we can adopt the same approach with the following estimate replacing \eqref{eq:U_T-exp}:
\[
\EE_{\mathbf{0}}\!\left[\sup_{0\le s\le1}\bigl(-L(\Xs_s^N)\bigr)\right]
 \le \EE[\zeta_{1,N}^{\downarrow}]
 \le N\EE\!\left[\sup_{0\le s\le1}|\zeta_s|\right]<\infty.
\]
Combining the estimates above, we thus prove \eqref{eqn:uni_int}.
\end{proof}
\begin{proof}[Proof of (ii) $\Rightarrow$ (i) in Proposition~\ref{thm:exist}]
    By~\eqref{eq:intro-construction}, $\Lambda\{|y_1|>1\}<\infty$. For $r\ge1$, Tonelli's theorem gives
\[
 \int_{\{|y_1|>1\}} |y_1|\,\Lambda(\dd\ys)
 \le r\,\Lambda\{|y_1|>1\}
    +\int_r^\infty\Lambda\{|y_1|>s\}\,\dd s.
\]
To prove~\eqref{eqn:Levy_1st_moment}, it suffices to bound the last integral for some $r\ge1$. 

Multiplying this integral by~$N$ gives the expected number
of jumps at times~$s>r$ with absolute size greater than~$s$.
In Step~1, we show that under~\eqref{eqn:velocity} such jumps
eventually cease almost surely.
In Step~2, we use the compensation formula to turn this almost
sure statement into a bound on their expected number and hence
on the tail integral.

\noindent
\emph{\textbf{Step 1: Jumps of active particles are $o(t)$.}}
Suppose that $u\in\Uc_{t-}^N$ jumps at time $t$. As in the proof of Lemma~\ref{lem_consistency}, almost surely
no other active particle jumps or reproduces at $t$.
Every child $ul$ of $u$ born at $t$ satisfies
$   \zeta^{ul}_0\le\zeta^u_{t-b_u}$. 
Among the particles in
\[
    \Uc_{t-}^N
    \cup\{ul:l\in\NN,\ b_{ul}=t\},
\]
only the $N-1$ particles in $\Uc_{t-}^N\setminus\{u\}$
can rank ahead of $u$ at time $t$.
Hence $u\in\Uc_t^N$.

Since $u$ is active immediately before and after the jump,
\begin{equation*}
    L(\Xs_t^N)-M(\Xs_{t-}^N)
    \le \Delta\zeta^u_{t-b_u}
    =\zeta^u_{t-b_u}-\zeta^u_{(t-b_u)-}
    \le M(\Xs_t^N)-L(\Xs_{t-}^N).
\end{equation*}
By~\eqref{eqn:velocity}, both $L(\Xs_s^N)/s$ and $M(\Xs_s^N)/s$
converge almost surely to $v_N^{\mathrm{BLP}}$, and so do their
left limits.  Consequently, 
\[
    \lim_{t\to\infty}\frac1t
    \max_{u\in\Uc_{t-}^N}|\Delta\zeta^u_{t-b_u}|
    =0
    \qquad \PP_\xs\text{-a.s.}
\]

\noindent \emph{\textbf{Step 2: Bound the tail integral by compensation formula.}} For $r\ge1$, set
\[
    \tau_r:=\inf\left\{
        t>r:
        \max_{u\in\Uc_{t-}^N}
        |\Delta\zeta^u_{t-b_u}|>t
    \right\}.
\]
By Step~1, almost surely, $\tau_r=\infty$ for all sufficiently
large $r$. Hence
\[
    \PP_\xs(\tau_r=\infty)
    \longrightarrow1
    \qquad\text{as }r\to\infty.
\]
Fix $r\ge1$ such that $\PP_\xs(\tau_r=\infty)>0$.
Then  we have
\begin{equation}\label{eqn:int_rate_ineq}
\begin{aligned}
    \PP_\xs(\tau_r=\infty)
    \int_r^\infty\Lambda\{|y_1|>t\}\,\dd t
    &=\EE_\xs\!\left[
        \int_r^{\tau_r}\Lambda\{|y_1|>t\}
        \mathbbm{1}_{\{\tau_r=\infty\}}\,\dd t
    \right]\\
    &\le\EE_\xs\!\left[
        \int_r^{\tau_r}\Lambda\{|y_1|>t\}\,\dd t
    \right].
\end{aligned}
\end{equation}
To bound the tail integral, it suffices to bound the expectation on the right.

By~\eqref{eqn:def_zeta}, $\Lambda\{|y_1|>t\}$ is the rate at which
a single active particle makes jumps of absolute size greater than $t$.
Multiplying by $N$ gives the total rate of such jumps.

We then relate the expected number of such jumps in $(r,\tau_r]$ to $\EE_\xs\!\left[\int_r^{\tau_r}\Lambda\{|y_1|>t\}\,\dd t\right]$ via compensation formula. More precisely, 
we claim that 
\begin{equation}\label{eqn:rate_compen}
N\EE_\xs\!\left[\int_r^{\tau_r}\Lambda\{|y_1|>t\}\,\dd t\right]
    =
    \EE_\xs\!\bigg[
        \sum_{r<t\le\tau_r}\ \sum_{u\in\Uc_{t-}^N}
        \ind{|\Delta\zeta^u_{t-b_u}|>t}
    \bigg].
\end{equation}
 Indeed, fix~$u\in\Uc$ and work on~$\{b_u<\infty\}$,
since~$u$ contributes nothing to \eqref{eqn:rate_compen} otherwise.
By~\eqref{eqn:def_zeta}, $\Delta\zeta_s^u=y_1$
at each atom~$(s,\ys)$ of~$\Delta^u$.
Writing~$t=b_u+s$, we have
\begin{equation}\label{eqn:count_Pois_int}
    \thinmuskip=1mu
    \sum_{r<t\le\tau_r}
        \ind{u\in\Uc_{t-}^N} \ind{|\Delta\zeta^u_{t-b_u}|>t}
    =
    \int_{(0,\infty)\times\Pc}
        \ind{r<b_u+s\le\tau_r}
        \ind{u\in\Uc_{(b_u+s)-}^N}
        \ind{|y_1|>b_u+s}\,\Delta^u(\dd s,\dd\ys).
\end{equation}
 To apply the compensation formula to the Poisson integral on the
right, we use the completion of the filtration
\begin{equation*}
    \Gc_s^u:=\sigma\!\left(
        (B^v)_{v\in\Uc},\,(\Delta^v)_{v\ne u},\,
        \left.\Delta^u\right|_{(0,s]\times\Pc}
    \right),\qquad s\ge0\,.
\end{equation*}
Here we use a larger filtration because the first two indicators on the right of \eqref{eqn:count_Pois_int} depend on the whole system (not only the history of $\Delta^u$).

To check predictability, note that
the first two indicators on the right of \eqref{eqn:count_Pois_int} are left-continuous
and adapted to this filtration.
The third is predictable since~$b_u$ is
$\Gc_0^u$-measurable.

By the compensation formula, the expectation of Poisson integral in \eqref{eqn:count_Pois_int} equals 
\begin{equation*}
\begin{multlined}
    \EE_\xs\!\left[\int_0^\infty\!\!\int_{\Pc}
        \ind{r<b_u+s\le\tau_r}
        \ind{u\in\Uc_{(b_u+s)-}^N}
        \ind{|y_1|>b_u+s}\,\Lambda(\dd\ys)\,\dd s\right]\\
    {}= \EE_\xs\!\left[\int_r^{\tau_r}
        \ind{u\in\Uc_{t-}^N}\Lambda\{|y_1|>t\}\,\dd t\right],
\end{multlined}
\end{equation*}
where we integrated over~$\ys$ and used~$t=b_u+s$,
noting that~$u\in\Uc_{t-}^N$ implies~$t>b_u$.
Summing over~$u$ gives~\eqref{eqn:rate_compen} by Tonelli's theorem,
since~$\#\Uc_{t-}^N=N$.

Now  we prove~\eqref{eqn:Levy_1st_moment} by combining~\eqref{eqn:int_rate_ineq} and \eqref{eqn:rate_compen}.
    We first evaluate the inner sum in \eqref{eqn:rate_compen}. Almost surely, at each time $t>r$,
at most one particle in $\Uc_{t-}^N$ jumps. 
It follows that, almost surely,
\[
    \sum_{r<t\le\tau_r}\ \sum_{u\in\Uc_{t-}^N}
        \ind{|\Delta\zeta^u_{t-b_u}|>t}
    =\sum_{r<t\le\tau_r}\ind{\max_{u\in\Uc_{t-}^N}|\Delta\zeta^u_{t-b_u}|>t}
    \le \sum_{r<t\le\tau_r}\ind{t\ge \tau_r}
    \le 1.
\]
Taking expectations and combining~\eqref{eqn:int_rate_ineq} and \eqref{eqn:rate_compen}, we obtain
\[
    \PP_\xs(\tau_r=\infty)
    \int_r^\infty\Lambda\{|y_1|>t\}\,\dd t
    \le
    \EE_\xs\!\left[\int_r^{\tau_r}\Lambda\{|y_1|>t\}\,\dd t\right]
    \le\frac1N,
\]
thus proving~\eqref{eqn:Levy_1st_moment}.
\end{proof}

\section{Examples}\label{sec:eg_N_BLP}
\subsection{Continuous-time exponential model}\label{sec:eg_exp}
We consider a continuous-time version of the exponential model of Brunet, Derrida, Mueller and Munier~\cite[Section~III]{BDMM07}. Fix~$N\ge1$. 

Each particle carries an independent Poisson random measure on~$(0,\infty)\times\RR$ with intensity
$\dd t\,\ee^{-y}\,\dd y.$
At a mark~$(t,y)$ of a particle at~$x$, we replace it by two particles at~$x$ and~$x+y$ and retain the~$N$ rightmost particles.  Denote the resulting process by~$\Xs^N=(\Xs_t^N)_{t\ge0}$.
Thus $\Xs^N$ is an $N$-BLP with characteristic triplet \begin{equation*}
 \sigma^2=0\,,\qquad
 a=\int_0^1 y\ee^{-y}\,\dd y=1-\frac{2}{\ee}\,,\qquad
 \Lambda=\int_{\RR}\ee^{-y}\delta_{(y\vee0,\,y\wedge0,\,-\infty,\ldots)}\,\dd y\,.
\end{equation*}
 The total birth rate is infinite, but for every~$b>0$ we have
\begin{equation*}
 \int (1\wedge x_1^2)\,\Lambda(\dd\xs)\le1\,,\qquad
 \Lambda\{\xs:x_2\ge-b\}=\ee^b\,.
\end{equation*}
Exponential integrability in~\eqref{eq:intro-exponential} fails for every~$\theta\in \RR$. Indeed, finiteness of~$\int_{-\infty}^0\ee^{(\theta-1)y}\,\dd y$ requires~$\theta>1$, whereas finiteness of~$\int_1^\infty\ee^{(\theta-1)y}\,\dd y$ requires~$\theta<1$.

\begin{proposition} \label{prop:ct-exponential-speed}
    Fix~$N\ge 2$ and $\xs\in\Pc_N$. There exists a deterministic~$v_N^{\mathrm{BLP}}\in(0,\infty)$, such that
    \begin{equation*}
 \lim_{t\to\infty}\frac{L(\Xs_t^N)}{t}
 =\lim_{t\to\infty}\frac{M(\Xs_t^N)}{t}
 =v_N^{\mathrm{BLP}}\qquad \PP_{\xs}\text{-almost surely and in } {L}^1(\PP_{\xs})\,.
\end{equation*}
For independent standard exponential random variables~$E_1,E_2,\ldots$,
\begin{equation}\label{eq:ct-exponential-speed}
 v_N^{\mathrm{BLP}}=\frac{1}{N\EE[R_N^{-1}]}\,,\qquad
 R_N=1+\sum_{i=1}^{N-1}\ee^{E_i}\,.
\end{equation}
As~$N\to\infty$,
\begin{equation*}
 v_N^{\mathrm{BLP}}
 =\log N+\log\log N
 +o(1) \to \infty.
\end{equation*}
\end{proposition}

\begin{proof}
    Assumption~\ref{Assum:levy} holds since
\begin{equation*}
 \int_{\{|x_1|>1\}}|x_1|\,\Lambda(\dd\xs)=\int_1^\infty y\ee^{-y}\,\dd y=\frac{2}{\ee}<\infty\,.
\end{equation*}
Proposition~\ref{thm:exist} thus ensures the existence of speed.
It remains to derive \eqref{eq:ct-exponential-speed} and its asymptotics.

\noindent \emph{Step 1. Description of dynamics.}
Starting from~$\xs$, the system remains unchanged until
the first birth to the right of~$L(\xs)$, when the
newborn replaces a leftmost particle. To determine both when
and where this birth occurs, consider the rate of births to
the right of~$L(\xs)+u$ for~$u\ge0$. Since the marks~$(t,y)$ of a particle at~$x_i$ have intensity
$\dd t\,\ee^{-y}\,\dd y$ and add points at~$x_i+y$, this rate is
\begin{equation*}
    \sum_{i=1}^N\int_{L(\xs)+u-x_i}^\infty \ee^{-y}\,\dd y
    =q(\xs)\ee^{-u}\,,\qquad
    q(\xs):=\sum_{i=1}^N\ee^{x_i-L(\xs)}.
\end{equation*}

The dynamics can therefore be described as follows.
Starting from~$\xs$,
\begin{enumerate}
    \item Wait an exponential time of mean~$1/q(\xs)$;
    \item Independently of this waiting time, replace a
    leftmost particle by a particle at~$L(\xs)+E$, where~$E\sim Exp(1)$.
\end{enumerate}

\noindent \emph{Step 2: Derive \eqref{eq:ct-exponential-speed} under a chosen initial distribution.} By Proposition~\ref{thm:exist}, the almost sure limit of
$\lim_{t\to \infty}L(\Xs_t^N)/t=v_N^{\mathrm{BLP}}$ is independent of the initial state. Thus under any initial distribution on $\Pc_N$ we still have $L(\Xs_t^N)/t$ converges to $v_N^{\mathrm{BLP}}$ almost surely.

With $E_1,\ldots,E_N$ as in~\eqref{eq:ct-exponential-speed}, we choose the initial law by 
$\Xs_0^N=\delta_0+\sum_{i=1}^{N-1}\delta_{E_i}$. Set~$T_0=0$ and let~$T_1,T_2,\ldots$ be the successive jump times of~$\Xs^N$.  Then by the description above, at  the first jump time $T_1$, we can use $E_N$ for the height of the newborn such that $\Xs_{T_1}^N=\sum_{i=1}^N\delta_{E_i}$. 
By memorylessness, given that~$E_i=\min_{1\le j\le N}E_j$,
the differences~$E_j-E_i$, $j\ne i$, are i.i.d. standard
exponentials independent of~$E_i$. Hence
\begin{equation*}
    \tau_{-L(\Xs_{T_1}^N)}\Xs_{T_1}^N \eqdis \Xs_0^N\,,
\end{equation*}
and the shifted configuration is independent of~$L(\Xs_{T_1}^N)$.
By the strong Markov property and spatial homogeneity
(Propositions~\ref{NBLP_SMP} and~\ref{prop:NBLP-semigroup-order}\textup{(iii)}), we deduce that 
\begin{equation*}
 L(\Xs_{T_k}^N)-L(\Xs_{T_{k-1}}^N)
 \overset{\mathrm{i.i.d.}}{\sim}\mathrm{Exp}(N)\,,
 \qquad  (T_{k+1}-T_k)_{k\ge1}
    \eqdis (T_k-T_{k-1})_{k\ge1}\,.
\end{equation*}
For $\{L(\Xs_{T_k}^N)\}_{k \ge 1}$, by strong law of large numbers we have 
\begin{equation}\label{eqn:SLLN_L}
\frac{L(\Xs_{T_n}^N)}{n}
 \longrightarrow \EE[L(\Xs_{T_1}^N)]
 =\frac1N\qquad\text{almost surely}.
\end{equation}
For $\{T_{k} -T_{k-1}\}_{k \ge 1}$, note that they are not independent. Indeed, a particle far ahead of the minimum can keep the
jump rate high over several successive jumps, making
consecutive short waiting times more likely to appear. 
Nevertheless, stationarity and the bound~$\EE[T_1]\le 1/N$
allow us to apply Birkhoff's ergodic theorem.
Thus there exists an integrable random variable~$W$ such that
\begin{equation}\label{eqn:ergodic_T}
 \frac{T_n}{n}\longrightarrow W
 \quad\text{almost surely}\,,\qquad
 \EE[W]=\EE[T_1]=\EE\left[\frac{1}{q(\Xs_0^N)}\right]=\EE[R_N^{-1}].
\end{equation}
Combining \eqref{eqn:SLLN_L}, \eqref{eqn:ergodic_T} and applying Proposition~\ref{thm:exist} along these times gives
\begin{equation*}
 \frac{1}{N}
=\lim_{n\to\infty}\frac{L(\Xs_{T_n}^N)}{T_n}\frac{T_n}{n}
=v_N^{\mathrm{BLP}}W\qquad\text{almost surely}\,.
\end{equation*}
Taking expectations gives
\begin{equation*}
 v_N^{\mathrm{BLP}}
 =\frac{\EE[L(\Xs_{T_1}^N)]}{\EE[T_1]}
 =\frac{1}{N\EE[R_N^{-1}]}\in(0,\infty).
\end{equation*}
\noindent \emph{Step 3: Derive the asymptotics as $N \to \infty$.}

\noindent\emph{(i) The first order: $\log N$.}
To derive the first order, we first analyze the typical scale of $R_N$. Recall that
$R_N=1+\sum_{i=1}^{N-1}\ee^{E_i}$,
where $E_1,E_2,\ldots  \overset{\mathrm{i.i.d.}}{\sim}\mathrm{Exp}(1)$. Since~$\PP(\ee^{E_1}>y)=1/y$ for~$y\ge1$, $R_N$ is not integrable for $N \ge 2$. For~$b\ge1$, put~$R_N(b)=1+\sum_{i=1}^{N-1}(\ee^{E_i}\wedge b)$.
Integrating the tail gives
\begin{align*}
 \EE[R_N(b)]
 &=1+(N-1)\left(1+\int_1^b\frac{\dd y}{y}\right)=N+(N-1)\log b\,,\\
 \operatorname{Var}(R_N(b))
 &\le (N-1)\left(1+2\int_1^b\dd y\right)\le 2Nb\,.
\end{align*}
Take~$b=N\log N$. Then
\begin{equation*}
 \EE[R_N(N\log N)]\sim N\log N
 \qquad\text{and}\qquad
 \operatorname{Var}(R_N(N\log N))=o((N\log N)^2)\,,
\end{equation*}
so Chebyshev's inequality gives
$R_N(N\log N)/(N\log N)\xrightarrow{\PP}1$.

Since $\PP(R_N\ne R_N(N\log N))
 \le \sum_{i=1}^{N-1}\PP(\ee^{E_i}>N\log N)
 =\frac{N-1}{N\log N}=o(1)$, we obtain
\begin{equation}\label{eqn:RN_scale}
 \frac{R_N}{N\log N}\xrightarrow{\PP}1
 \qquad\text{and hence}\qquad
 \log R_N-(\log N+\log\log N)\xrightarrow{\PP}0.
\end{equation}
Put~$Z_N=(N\log N)/R_N$, then 
$v_N^{\mathrm{BLP}}=\frac{\log N}{\EE[Z_N]}$. 
Since~$Z_N\to1$ in probability, to prove that~$\EE[Z_N]\to 1$,
it suffices to show that
\begin{equation}\EE[Z_N\,;\,Z_N>2]\longrightarrow0.
\end{equation}
Taking~$b=N$ gives~$\EE[R_N(N)]\ge N\log N$ and $\operatorname{Var}(R_N(N))\le2N^2$.
Hence
\begin{equation*}
 \PP(Z_N>2)\le\PP\left(R_N(N)<\tfrac12 N\log N\right)
 \le\frac{8}{(\log N)^2}.
\end{equation*}
Thus~$\EE[Z_N\,;\,Z_N>2]\le8/\log N$ since~$Z_N\le\log N$.
As~$Z_N\to1$ in probability, we obtain
\begin{equation*}
 \EE[Z_N]\longrightarrow1\,,
 \qquad
 v_N^{\mathrm{BLP}}=\frac{\log N}{\EE[Z_N]}\sim\log N\,.
\end{equation*}

\noindent\emph{(ii) The second order: $\log \log N$.}
By~\eqref{eqn:RN_scale}, $\log R_N-(\log N+\log\log N)\to0$ in probability.
To relate $\log R_N$ to the speed in~\eqref{eq:ct-exponential-speed}, we first prove the following identity:
\begin{equation}\label{eqn:vN_RN}
 v_N^{\mathrm{BLP}}
 =\frac{1/N}{\EE[R_N^{-1}]}
 =\frac{\EE[(R_N-1)^{-1}\log R_N]}{\EE[R_N^{-1}]}\,,
 \qquad N\ge2\,.
\end{equation}
Recall that~$E_N$ is standard exponential and independent of~$E_1,\ldots,E_{N-1}$.
By symmetry we have
\begin{equation*}
 \frac1N
 =\EE\left[\frac{\ee^{E_N}}{\sum_{i=1}^N\ee^{E_i}}\right]
 =\EE\left[\frac{1}{1+(R_N-1)\ee^{-E_N}}\right]\,.
\end{equation*}
Since~$\ee^{-E_N}$ is uniform on~$(0,1)$ and independent of~$R_N$,
conditioning on~$R_N$ gives
\begin{equation*}
 \frac1N
 =\EE\left[\int_0^1\frac{\dd u}{1+(R_N-1)u}\right]
 =\EE\left[\frac{\log R_N}{R_N-1}\right]\,,
\end{equation*}
thus yielding \eqref{eqn:vN_RN}.

Since~$1-1/N\le (R_N-1)/R_N\le1$, by \eqref{eqn:vN_RN} we have
\begin{equation*}
 \left(1-\frac1N\right)v_N^{\mathrm{BLP}}
 \le\frac{\EE[R_N^{-1}\log R_N]}{\EE[R_N^{-1}]}
 \le v_N^{\mathrm{BLP}}\,.
\end{equation*}
Recalling that~$R_N Z_N=N\log N$, we obtain
\begin{equation*}
 v_N^{\mathrm{BLP}}
 =\frac{\EE[Z_N\log R_N]}{\EE[Z_N]}+o(1)
 =\log N+\log\log N-\frac{\EE[Z_N\log Z_N]}{\EE[Z_N]}+o(1)\,.
\end{equation*}
Since~$\EE[Z_N]\to1$, it remains to show that~$\EE[Z_N\log Z_N]\to 0$.
The function~$z\mapsto z\log z$ is bounded on~$(0,2]$ and vanishes at~$1$. Thus~$Z_N\to1$ in probability gives
\begin{equation*}
 \EE[Z_N\log Z_N\,;\,Z_N\le2]\longrightarrow 0.
\end{equation*}
For the contribution from~$\{Z_N>2\}$, we use~$Z_N\le\log N$ and $\EE[Z_N\,;\,Z_N>2]\le8/\log N$ to obtain
\begin{equation*}
 0\le\EE[Z_N\log Z_N\,;\,Z_N>2]
 \le(\log\log N)\EE[Z_N\,;\,Z_N>2]
 \le\frac{8\log\log N}{\log N}=o(1)\,.
\end{equation*}
Thus~$v_N^{\mathrm{BLP}}=\log N+\log\log N+o(1)$.
\end{proof}

\subsection{$N$-branching Brownian motion with non-local branchings to the left}\label{sec:eg_BBM}
Fix $p>1$. Consider a variant of $N$-branching Brownian motion in which, for each integer $k\ge1$, a particle at $x$ gives birth at rate $e^{k^p}$ to a single offspring at $x-k$, while the parent survives.
The characteristic triplet is 
\begin{equation*}
 \sigma^2=1,\qquad a=0,\qquad
\Lambda_p=\sum_{k\ge1}e^{k^p}\delta_{(0,-k)}\,.
\end{equation*}
The total birth rate is infinite, but for every~$b>0$ we have
\begin{equation*}
 \int_{\Pc}(1\wedge x_1^2)\,\Lambda_p(\dd\xs)=0\,,\qquad
 \Lambda_p\{\xs:x_2\ge-b\}=\sum_{1\le k\le b}\ee^{k^p}<\infty\,.
\end{equation*}
\begin{proposition}\label{prop:eg_NBBM}
 Fix~$N\ge2 $ and $\xs\in\Pc_N$. There exists a deterministic~$v_N^{\mathrm{BLP}}\in(0,\infty)$, such that
    \begin{equation*}
 \lim_{t\to\infty}\frac{L(\Xs_t^N)}{t}
 =\lim_{t\to\infty}\frac{M(\Xs_t^N)}{t}
 =v_N^{\mathrm{BLP}}\qquad\PP_{\xs}\text{-almost surely and in } {L}^1(\PP_{\xs}).
\end{equation*}
Moreover, 
    \[
    \lim_{N \to \infty} v_N^{\mathrm{BLP}}=\infty.
    \]
\end{proposition}
\begin{proof}
Assumptions~\ref{Assum:levy} and~\ref{Assum:supercritical}
 follow immediately from the definition of~$\Lambda_p$.
Hence Proposition~\ref{thm:exist} gives the  almost sure and~$\mathcal{L}^1$ convergence to a finite deterministic speed. 
It remains to prove $v_N^{\mathrm{BLP}}>0$ and $v_N^{\mathrm{BLP}}\to+\infty$.

\emph{Step 1. Bound the increment of maximum from below. }
 We first bound the $N$-BLP from below by an auxiliary system started
from a single particle at~$M(\xs)$.

Fix an integer~$k\ge1$. Start~$\Ys$ from~$\delta_0$ and allow only the first~$N-1$ births of the ancestor at displacement~$-k$ during~$[0,1]$. Suppress all other births. More precisely,  
 let~$B_0,\ldots,B_{N-1}$ be independent standard Brownian motions started at~$0$ and $T_1<T_2<\cdots$  the arrival times of an independent Poisson process of rate~$\ee^{k^p}$.
  We define
\begin{equation*}
    \Ys_t
    :=\delta_{B_0(t)}
    +\sum_{1\le i<N}\ind{T_i\le t\wedge1}
    \delta_{B_0(T_i)-k+B_i(t)-B_i(T_i)}\,,
    \qquad t\ge0.
\end{equation*}
Fix $u>0$.
We claim that,
 for every~$\xs\in\Pc_N$, the process~$\Ys$ and the~$(N,k)$-BLP started from~$\xs$ can be coupled so that, almost surely,
\begin{equation}\label{eqn:NBBM_low}
\tau_{M(\xs)}\Ys_{1+u}\prec\Xs_{1+u}^{N,(k)}.
\end{equation}

Let us first prove this claim.
We follow the coupling argument in the proof of
Proposition~\ref{prop:finite-rate-monotonicity}\textup{(i)},
with both systems at truncation level~$k$ and initial
configurations~$\delta_{M(\xs)}\prec\xs$.
To obtain~$\tau_{M(\xs)}\Ys$, in the lower system we only retain 
 the births prescribed above.
This merely removes candidates from the lower system
at each update, so the same  argument applies.

Now we derive a lower bound on $M(\Ys_{1+u})$.
Set
\begin{equation*}
    A=\{\#\Ys_1=N\}=\{T_{N-1}\le1\}\,,
    \qquad\text{so that}\qquad
    \PP(A)=\PP\bigl(\operatorname{Pois}(\ee^{k^p})\ge N-1\bigr)>0.
\end{equation*}

On~$A$, we follow the particle with the largest displacement
over~$[1,1+u]$, whose index is denoted by $I$. More precisely, write~$Y^{(0)}(1),\ldots,Y^{(N-1)}(1)$ for the positions at
time~$1$. Then
\begin{equation}\label{eqn:MY_low}
\begin{aligned}
    M(\Ys_{1+u})
    &=\max_{0\le i<N}\bigl\{Y^{(i)}(1)+B_i(1+u)-B_i(1)\bigr\}\\
    &\ge Y^{(I)}(1)+\max_{0\le i<N}\bigl\{B_i(1+u)-B_i(1)\bigr\}\, \quad \text{ on } A.
\end{aligned}
\end{equation}

We bound $Y^{(I)}(1)$ and $\max_{0\le i<N}\bigl\{B_i(1+u)-B_i(1)\bigr\}$ respectively, thus obtaining a lower bound.

For $Y^{(I)}(1)$:
Since the birth times are independent of the Brownian motions,
\begin{equation*}
    \EE[B_0(1)\mid A]=0\,,\quad 
    \EE[B_0(T_i)-k+B_i(1)-B_i(T_i)\mid A]=-k\qquad(1\le i<N).
\end{equation*}
The Brownian increments over~$[1,1+u]$ determine~$I$ and are independent
of the birth times and of the Brownian paths up to time~$1$.
Thus, conditional on~$A$, the index~$I$ is independent of the positions at time~$1$. Hence
\begin{equation}\label{eqn:posi_1}
    \EE[Y^{(I)}(1)\mid A]
    =\sum_{i=0}^{N-1}\PP(I=i\mid A)\,\EE[Y^{(i)}(1)\mid A]
    \ge -k.
\end{equation}

For $\max_{0\le i<N}\bigl\{B_i(1+u)-B_i(1)\bigr\}$:
Put~$\eta_N=\EE[\max_{0\le i<N}B_i(1)]>0$.
The increments are independent of~$A$, so Brownian scaling gives
\begin{equation}\label{eqn:incre_1,1+u}
    \EE\left[\max_{0\le i<N}\bigl\{B_i(1+u)-B_i(1)\bigr\}\,\middle|\, A\right]
    =\sqrt{u}\,\eta_N.
\end{equation}
Combining \eqref{eqn:MY_low}, \eqref{eqn:posi_1} and \eqref{eqn:incre_1,1+u}, we have
\[
    \EE[M(\Ys_{1+u})\mid A]
    \ge -k+\sqrt{u}\,\eta_N.
\]

On~$A^c$, we follow the ancestor. Since~$A^c=\{T_{N-1}>1\}$ is independent of~$B_0$,
\begin{equation*}
    \EE[M(\Ys_{1+u})\mid A^c]\ge\EE[B_0(1+u)\mid A^c]=0.
\end{equation*}
Combining the two bounds with \eqref{eqn:NBBM_low} and Proposition~\ref{prop:NBLP-semigroup-order}\textup{(ii)} gives, for every~$\xs\in\Pc_N$,
\begin{equation}\label{eqn: M_1+u_low}
    \EE_{\xs}[M(\Xs_{1+u}^N)]-M(\xs)
    \ge \EE[M(\Ys_{1+u})]
    \ge \PP(A)\bigl(\sqrt{u}\,\eta_N-k\bigr).
\end{equation}
\noindent\emph{Step 2. Prove $v_N^{\mathrm{BLP}}\to+\infty$.}
Take~$u=4k^2/\eta_N^2$, so that~$\sqrt{u}\,\eta_N-k=k$. Since~\eqref{eqn: M_1+u_low} holds for every initial state, the Markov property (Proposition~\ref{NBLP_SMP}) gives, for every integer~$j\ge0$,
\begin{equation*}
 \EE_\xs\bigl[M(\Xs_{(j+1)(1+u)}^N)-M(\Xs_{j(1+u)}^N)
 \,\big|\,\Xs_{j(1+u)}^N\bigr]\ge k\PP(A).
\end{equation*}
Taking expectations and summing over~$0\le j<n$, we obtain
\begin{equation*}
 \EE_{\xs}[M(\Xs_{n(1+u)}^N)]-M(\xs)\ge nk\PP(A).
\end{equation*}
Divide by~$n(1+u)$ and let~$n\to\infty$. By the~$\mathcal{L}^1$ convergence in Proposition~\ref{thm:exist},
\begin{equation*} v_N^{\mathrm{BLP}}\ge\frac{k\PP(A)}{1+u}
 =\frac{\PP(A)}{1/k+4k/\eta_N^2}>0.
\end{equation*}
Now take $k=\lceil(\log(2N))^{1/p}\rceil.$
Since~$\ee^{k^p}\ge2N$,  Chebyshev's inequality gives
\begin{equation*}
\PP(A^c)\le\PP\bigl(\operatorname{Pois}(2N)<N\bigr)\le\frac2N.
\end{equation*} By the standard Gaussian maximum estimate,~$\eta_N\sim\sqrt{2\log N}$. Since~$p>1$, we have~$k\sim(\log N)^{1/p}=o(\log N)$ and hence
 $\frac1k+\frac{4k}{\eta_N^2}\longrightarrow0$.
This proves~$v_N^{\mathrm{BLP}}\to+\infty$.
\end{proof}
\subsection{$N$-branching subordinator}\label{sec:eg_sub}
We introduce selection mechanism to branching subordinator introduced by Kagan and V\'echambre~\cite{KV26}, which is a branching particle system with non-exponential moments and infinite birth rate.
In their model, all motions and birth processes are independent.
Each particle moves as $-S$, where $S$ is an $\alpha$-stable subordinator with
\[
 \EE[e^{-qS_t}]=e^{-Ctq^\alpha},\qquad 0<\alpha<1,\quad C>0,\quad q,t\ge0 .
\]
Each particle carries a Poisson random measure of intensity
$\dd t\,\mu(\dd\xs)$, where $\mu$ is supported on $\{x_1=0,\ x_2>-\infty\}$ and satisfies
\begin{equation*}
    \mu\{\xs:x_2\ge-b\}<\infty
    \qquad\text{for every }b>0.
\end{equation*}
At a mark $(t,\xs)$ of a particle at $z$, we replace it by a cloud of particles at $ \big(\,z,
 z+x_2,\ z+x_3,\ \ldots\big)$ and retain the $N$ rightmost particles.
 Write $\nu(\dd y)=C\alpha y^{-1-\alpha}\,\dd y/\Gamma(1-\alpha)$,
$y>0$, for the L\'evy measure of $S$.
Then the corresponding $N$-BLP has characteristic triplet 
\begin{equation}\label{eq:ext-triplet}
 \sigma^2=0,\qquad a=-\int_0^1y\,\nu(\dd y)=-\frac{C\alpha}{\Gamma(2-\alpha)},
 \qquad \Lambda=\mu+\int_0^\infty\delta_{(-y,-\infty,\ldots)}\,\nu(\dd y).
\end{equation}

\begin{proposition}\label{prop:eg-subordinator}
Assume that~$\mu(\Pc)>0$.
For every $N\ge 1$, under $\PP_{\mathbf{0}}$, there exists a deterministic $v_N \in [-\infty,0)$, such that 
    \begin{equation} \label{eq:ext-pair}\frac{M(\Xs_t^N)}t\xrightarrow{\ \mathrm{a.s.}\ }v_N,\qquad \frac{L(\Xs_t^N)}t\xrightarrow{\ \PP_{\mathbf{0}} \ }v_N .
    \end{equation}
    Moreover,
\begin{equation}\label{eq:subordinator-variational}
    v_N=\inf_{k\ge1}
    \frac{\EE_{\mathbf{0}}[M(\Xs_k^N)]}{k}\,.
\end{equation}
    If  $N\alpha>1$, then $v_N$ is finite and the second convergence in~\eqref{eq:ext-pair}
does not hold almost surely.

\end{proposition}
\begin{remark}\label{rem:subordinator-selection}
Consider the binary example in~\cite[Section~1.1.3]{KV26}
with~$C=1$ and
\begin{equation*}
    \mu=\int_0^\infty
    \ee^{y^p}\delta_{(0,-y,-\infty,\ldots)}\,\dd y,
    \qquad p>1\,.
\end{equation*}
The birth rate is infinite and~\eqref{eq:intro-exponential}
fails for every~$\theta\ge0$.
Let~$\Xs$ denote the unselected system started from~$N \delta_0$.
By~\cite[Section~2.2]{KV26} (after reflection)
and Proposition~\ref{prop:eg-subordinator},
for every fixed~$N$ with~$N\alpha>1$,
\begin{equation*}
    -M(\Xs_t)\asymp t^\gamma,
    \qquad
    -M(\Xs_t^N)\sim(-v_N)t
    \qquad\text{almost surely as }t\to\infty\,,
\end{equation*}
where~$\gamma=1/(\alpha+(1-\alpha)p)\in(0,1)$.
Thus selection changes the order of the displacement of the rightmost
particle from~$t^\gamma$ to~$t$.
\end{remark}

\begin{proof}
     \noindent\emph{Step 1. The a.s. upper bound for the rightmost particle.}
For each integer~$k\ge1$, use the coupling of~$\Xs^N$
and~$\Xs^{N,\uparrow}$ from Step~1 of the proof of
Proposition~\ref{thm:exist}.
Since the random walk~$(M(\Xs_{jk}^{N,\uparrow}))_{j\ge0}$
has nonpositive increments, \eqref{eqn:block_upp} remains
valid even when~$\EE_{\mathbf{0}}[M(\Xs_k^N)]=-\infty$, i.e.
\begin{equation}
\limsup_{j\to\infty}\frac{M(\Xs_{jk}^N)}{jk}
 \le \lim_{j\to\infty}\frac{M(\Xs_{jk}^{N,\uparrow})}{jk}
 = \frac{\EE_{\mathbf{0}}[M(\Xs_k^N)]}{k}\qquad\text{almost surely}.
\end{equation}
Since $M(\Xs_t^N)$ has non-increasing path, the bound extends from
$jk$ ($j=1,2, \cdots$) to all times. Taking the infimum over~$k$
gives, almost surely,
\begin{equation}\label{eqn:v_subordinator}
\limsup_{t\to\infty}\frac{M(\Xs_t^N)}{t}
    \le \inf_{k\ge1}
    \frac{\EE_{\mathbf{0}}[M(\Xs_k^N)]}{k}
    =:v_N\in[-\infty,0)\,.
\end{equation}

\noindent\emph{Step 2. The a.s. lower bound for the rightmost particle.}
Unlike the upper bound in Step~1, the lower bound in~\eqref{eqn:block_low}
may be trivial even when~$v_N$ is finite, since
$\EE_{\mathbf{0}}[L(\Xs_k^N)]$ may equal~$-\infty$
for every~$k\ge1$.
We therefore choose an integrable stopping time~$T_k\ge k$
at which the leftmost particle is within a fixed distance
of the rightmost one.

Since~$\Lambda\{\xs:\#\xs\ge2\}=\mu(\Pc)>0$,
Assumption~\ref{Assum:supercritical} holds.
By Lemma~\ref{lem: time 1_prob_low} and the monotonicity of $t\mapsto M(\Xs_t^N)$, there exist~$R,\delta>0$ such that
\begin{equation*}
\inf_{\xs\in\Pc_N}\PP_{\xs}\bigl(\operatorname{diam}(\Xs_1^N)\le R\bigr)
 \ge \inf_{\xs\in\Pc_N}\PP_{\xs}\bigl(L(\Xs_1^N)\ge M(\xs)-R\bigr)\ge\delta\,.
\end{equation*}
Fix this~$R$ and set
\begin{equation*}
 T_k:=\inf\{n\in\NN:n\ge k,\ \operatorname{diam}(\Xs_n^N)\le R\},
 \qquad k\in\NN\,.
\end{equation*}
By the Markov property (Proposition~\ref{NBLP_SMP}) at~$k-1,k,\ldots$,
\begin{equation}\label{eqn:T_k_tail}
 \PP_{\xs}(T_k>k+j)\le(1-\delta)^{j+1}\quad(j\ge0),
 \qquad k\le\EE_{\xs}[T_k]\le k-1+\delta^{-1}
 \quad(\xs\in\Pc_N)\,.
\end{equation}

We  use the integrable stopping time $T_k$ instead of $k$ to repeat the block argument leading to~\eqref{eqn:block_upp}
and~\eqref{eqn:block_low} in the proof of Proposition~\ref{thm:exist}. 
More precisely, a block starting at time~$s$ ends at the first
integer time~$n\ge s+k$ at which the comparison process has
diameter at most~$R$.
By construction,
the block lengths and the corresponding increments of~$M$
(resp.~$L$) in the comparison process form i.i.d.\ pairs
distributed as $(T_k,M(\Xs_{T_k}^N))$
(resp.~$(T_k,L(\Xs_{T_k}^N))$) under~$\PP_{\mathbf{0}}$.
The strong law of large numbers and the monotonicity of $t\mapsto M(\Xs_t^N)$
then give, $\PP_{\mathbf{0}}$-almost surely,
\begin{equation}\label{eqn:M_diam_low}
 \frac{\EE_{\mathbf{0}}[L(\Xs_{T_k}^N)]}{\EE_{\mathbf{0}}[T_k]}
 \le\liminf_{t\to\infty}\frac{M(\Xs_t^N)}t
 \le\limsup_{t\to\infty}\frac{M(\Xs_t^N)}t
 \le\frac{\EE_{\mathbf{0}}[M(\Xs_{T_k}^N)]}{\EE_{\mathbf{0}}[T_k]}.
\end{equation}
Moreover, by the definition of~$v_N$ in~\eqref{eqn:v_subordinator} and Fatou's lemma applied to~$-M(\Xs_n^N)/n$,
\begin{equation}\label{eqn:M_vN_Fatou}
v_N\le\limsup_{n\to\infty}\frac{\EE_{\mathbf{0}}[M(\Xs_n^N)]}{n}
\le\EE_{\mathbf{0}}\!\left[\limsup_{n\to\infty}\frac{M(\Xs_n^N)}n\right]
 \le\frac{\EE_{\mathbf{0}}[M(\Xs_{T_k}^N)]}{\EE_{\mathbf{0}}[T_k]}\,.
\end{equation}
Since~$M(\Xs_{T_k}^N)-L(\Xs_{T_k}^N)=\operatorname{diam}(\Xs_{T_k}^N)\le R$ and~$T_k\ge k$, combining \eqref{eqn:M_diam_low} and \eqref{eqn:M_vN_Fatou} we obtain
\begin{equation}\label{eq:subordinator-stopped-lower} 
\liminf_{t\to\infty}\frac{M(\Xs_t^N)}t
 \ge\frac{\EE_{\mathbf{0}}[L(\Xs_{T_k}^N)]}{\EE_{\mathbf{0}}[T_k]}
 \ge \frac{\EE_{\mathbf{0}}[M(\Xs_{T_k}^N)]}{\EE_{\mathbf{0}}[T_k]}-\frac{R}{k}\ge v_N-\frac{R}{k} \quad \text{ almost surely}.
\end{equation}
Letting~$k\to\infty$ yields the desired lower bound.
   
\noindent\emph{Step 3. The convergence in probability of the leftmost particle.}
It suffices to show that
$\operatorname{diam}(\Xs_t^N)/t\to0$ in probability. 
Fix~$h\in \NN$ and~$\varepsilon>0$.
For~$t\ge h$, set~$k=\lfloor t\rfloor-h+1$.
By \eqref{eqn:T_k_tail},
\begin{equation*}
    \PP_{\mathbf{0}}(T_k>t)
    =\PP_{\mathbf{0}}(T_k>k+h-1)
    \le (1-\delta)^h\,.
\end{equation*}
On~$\{T_k\le t\}$, we have~$0\le t-T_k<h$ and,
by monotonicity of $t\mapsto M(\Xs_t^N)$,
\begin{equation*}
\begin{aligned}
    \operatorname{diam}(\Xs_t^N)
    \le M(\Xs_{T_k}^N)-L(\Xs_t^N)
    \le R+L(\Xs_{T_k}^N)-L(\Xs_t^N).
\end{aligned}
\end{equation*}
For any~$\xs\in\Pc_N$, Proposition~\ref{prop:NBLP-semigroup-order}\textup{(iv)} gives a coupling of $\Xs^N$ started from~$\xs$ with~$N$ independent copies~$S^{(1)},\ldots,S^{(N)}$ of~$S$ such that
\begin{equation*}
 L(\Xs_s^N)\ge L(\xs)-\max_{1\le i\le N}S_h^{(i)}\qquad(0\le s\le h)\,.
\end{equation*}
Applying this bound at~$T_k$ by the strong Markov property (Proposition~\ref{NBLP_SMP}), we obtain
\begin{equation*}
 \PP_{\mathbf{0}}\bigl(\operatorname{diam}(\Xs_t^N)>\varepsilon t\bigr)
 \le(1-\delta)^h+N\PP(S_h>\varepsilon t-R)\,.
\end{equation*}
Letting first~$t\to \infty$ and then~$h\to \infty$ gives
$\operatorname{diam}(\Xs_t^N)/t\to0$ in probability.

  \noindent\emph{Step 4. Finiteness of $v_N$.}
  Suppose that~$N\alpha>1$. Since~$L(\Xs_{T_1}^N)\ge M(\Xs_{T_1}^N)-R$,
by \eqref{eqn:v_subordinator} and \eqref{eqn:M_diam_low}
it suffices to show that
$\EE_{\mathbf{0}}[-M(\Xs_{T_1}^N)]<\infty$.

Fix~$t>0$ and~$y>1$. On~$\{T_1\le t\}$, monotonicity gives
$M(\Xs_{T_1}^N)\ge M(\Xs_t^N)$. Hence
\begin{equation*}
 \PP_{\mathbf{0}}\bigl(-M(\Xs_{T_1}^N)>y\bigr)
 \le \PP_{\mathbf{0}}(T_1>t)+\PP_{\mathbf{0}}\bigl(M(\Xs_t^N)<-y\bigr).
\end{equation*}
For the first term, \eqref{eqn:T_k_tail} gives an upper bound. To estimate the second, we use
Proposition~\ref{prop:NBLP-semigroup-order}\textup{(iv)} to couple~$\Xs^N$
with~$N$ independent copies~$S^{(1)},\ldots,S^{(N)}$ of~$S$ so that
\begin{equation*}
 M(\Xs_t^N)\ge\max_{1\le i\le N}(-S_t^{(i)})\,.
\end{equation*}
Hence~$M(\Xs_t^N)<-y$ requires all~$N$ copies of~$S$ to exceed~$y$
at time~$t$. 
Thus the second term is at most~$\PP(S_t>y)^N$.
By Markov's inequality and the Laplace transform,
\begin{equation*}
 (1-\ee^{-1})\PP(S_t>y)
 \le\EE[1-\ee^{-S_t/y}]=1-\ee^{-Cty^{-\alpha}}\le Cty^{-\alpha}.
\end{equation*}
Take~$t=\lceil 2\delta^{-1}\log y\rceil$. By~\eqref{eqn:T_k_tail}, we have~$\PP_{\mathbf{0}}(T_1>t)\le(1-\delta)^t\le\ee^{-\delta t}\le y^{-2}$. Hence

\begin{equation*}
 \PP_{\mathbf{0}}\bigl(-M(\Xs_{T_1}^N)>y\bigr)
 =O\!\left(y^{-2}+\frac{(\log y)^N}{y^{N\alpha}}\right)
 \qquad(y\to\infty).
\end{equation*}
This tail is integrable since~$N\alpha>1$, so~$v_N>-\infty$.

Finally, if~$v_N$ is finite, almost sure convergence of~$L(\Xs_t^N)/t$
to~$v_N$ would contradict Proposition~\ref{thm:exist},
since by~\eqref{eq:ext-triplet} we have
$
    \int_{\{|x_1|>1\}}|x_1|\,\Lambda(\dd\xs)
    =\int_1^\infty y\,\nu(\dd y)=\infty.
$
\end{proof}

\section{The upper bound}\label{sec:N-BLP_upper_bound}
 From this section, we aim to establish the Brunet--Derrida behaviour under stronger assumptions. We restrict our attention to BLPs in the framework of Bertoin and Mallein~\cite{BeM18}, recall some basic notions  and introduce the required assumptions in Section~\ref{subsec:pre}. Combined with results on $N$-BRW in \cite{Ma2018a}, we derive the upper bound in Section~\ref{sec:NBLP_upp}.

\subsection{Assumptions for upper bound} \label{subsec:pre}

\paragraph{Branching L\'evy processes}
For a triplet $(\sigma^2,a, \Lambda)$ that satisfies \eqref{eq:assumption-LevyMeasure} and \eqref{eq:intro-exponential}, our construction in Section~\ref{sec:construct_N,b_BLP} can induce a realization of the \emph{branching L\'evy processes (BLPs)} (without selection) in the framework of \cite{BeM18}. More precisely, for each $N\in \NN$ and any initial state $\xs=\sum_{i=1}^N\delta_{x_i}\in\Pc_N$, consider the common decorated family constructed in Step~2 of
Section~\ref{sec:construct_N,b_BLP} and denote by $\PP_{\xs}$ the underlying probability measure.
Write
$$\Uc_t:=\{u\in\Uc:b_u\le t\}.$$
For $u\in\Uc_t$ and $0\le s\le t$,
let $X_u(s)$ be the position of $u$ at time $s$ (or the ancestor of $u$ at time $s$ if $s\le b_u$). In notation of Section~\ref{sec:construct_N,b_BLP}, $X_u(s)=\zeta^u_{s-b_u}$ for $b_u\le s\le t$. Then under $\PP_{\xs}$, the process defined as follows
\[   \Xs_t:=\sum_{u\in\Uc_t}\delta_{X_u(t)},\qquad t\ge0,
\]
form the  branching L\'evy processes with characteristics $(\sigma^2,a,\Lambda)$
started from $\xs$. Indeed, Step~2 realizes the Poissonian construction of the branching
L\'evy process in \cite[Sections~4 and~5]{BeM18}, as described in
\cite[Section~2]{BeM18b}. In particular, taking $N=1$ and $\xs=\delta_0$ we have $\Xs$ under $\PP_{\delta_0}$ is the BLP with characteristics $(\sigma^2,a,\Lambda)$
started from $\delta_0$.

In \cite{BeM18}, it is proved that this family of branching Lévy processes coincides with the class of all càdlàg  $\mathcal{P}$-valued processes $\Zc$ that satisfy the following two properties: 
	\begin{description}
		\item[Branching property:] for all $0 \leq s \leq t$, setting $\Zc_s= (z_1, z_2 ,\ldots)$,
		\begin{equation}
			\label{eqn:branching}
			\Zc_t \text{ has the same law as }\sum_{j=1}^\infty \tau_{z_j} \Zc^{(j)}_{t-s},		\end{equation}
        where $\Zc^{(j)}_{t-s}$ are i.i.d.\ copies of $\Zc_{t-s}$,  independent of $\sigma(\Zc_r, 0\le r\le s)$.
		\item[Exponential integrability:] there exists $\theta > 0$ such that for all $t \geq 0$,
		\begin{equation}
			\label{eqn:expIntegrabilityBase}
			\EE\left( \int e^{\theta x} \Zc_t(\dd x) \right) < \infty.
		\end{equation}
	\end{description}

	Under assumption \eqref{eq:intro-exponential},  we have by \cite[Theorem 1.1(ii)]{BeM18} that
	\begin{equation}
		\label{eqn:cumulantProp}
		\EE_{\delta_0}\!\bigg[
        \sum_{u\in\Uc_t} e^{z X_u(t)}
    \bigg]
    = e^{t\kappa(z)},  \qquad t\ge 0,\quad \operatorname{Re} z=\theta,
	\end{equation}
	where
	\begin{equation}
		\label{eqn:cumulantDef}
		\kappa(z) := \frac{\sigma^2 z^2}{2} + a z + \int_{\mathcal{P}} \sum_{j \geq 1} e^{z x_j} - 1 - z x_1 \ind{|x_1| < 1} \Lambda(\dd \xs)
	\end{equation}
	is called the \emph{cumulant} of the branching Lévy process. Equation \eqref{eqn:cumulantProp} and the branching property imply that the process defined by 
	\begin{equation}\label{eqn:def_add_mart}
	W_{\theta}(t) := \sum_{u \in \Uc_t} e^{\theta X_u(t) - t \kappa(\theta)}, \quad t\ge 0 \qquad \text{is a martingale}.
	\end{equation}

By a linear transform $X'_u(t):= \theta X_u(t) - t\kappa(\theta) $, $t\ge 0$, we may assume without loss of generality that $\theta=1$ in the assumption \eqref{eq:intro-exponential}, and that 
\begin{assumption}\label{Assum:boundary}
    Condition~\eqref{eq:intro-exponential} holds with $\theta=1$
and $\kappa(1)=0$.
\end{assumption} 
\begin{remark}\label{Assum:boundary_theta}
Unlike the usual boundary case, we do not assume that the spine has a
finite first moment equal to zero (i.e. $\kappa^{\prime}(1)=0$). This allows us to work under a more general stable-domain assumption (see Assumption~\ref{Assum:stable} below)
that includes the case $\alpha\le 1$; when $\alpha>1$, this assumption
automatically implies that the spine has mean zero.
\end{remark}

\paragraph{Many-to-one formula and spine}
        Under Assumption \ref{Assum:boundary}, the function
$
\Psi : r \in \RR \mapsto \kappa(1 + ir)
$
can be rewritten as
\begin{equation}
\label{eqn:defPsi}
\Psi(r) = -\frac{\sigma^2}{2} r^2 + i \hat{a} r + \int_{\RR} e^{i r x} - 1 -i r x \ind{|x|<1} \pi(\dd x), \qquad r \in \RR, 
\end{equation}
where
\begin{equation}
\label{eqn:defhata}
\hat{a} = a + \sigma^2 + \int_{\mathcal{P}} \sum_{j \geq 1} x_j e^{x_j} \ind{|x_j|<1} - x_1 \ind{|x_1|<1} \Lambda(\dd \fx), 
\end{equation}
and $\pi$ is the sigma-finite measure on $\RR$ satisfying for all measurable non-negative functions $f$:
\[
\int_{\RR} f(x) \pi (\dd x) = \int_{\mathcal{P}} \sum_{j \geq 1} f(x_j) e^{ x_j} \Lambda(\dd \fx).
\]
In view of the Lévy-Khin\-chi\-ne formula,  there exists a Lévy process $\xi$ with characteristic exponent $\Psi$. Moreover, the characteristic triple of $\xi$ is $(\sigma^2, \hat{a}, \pi)$. 

   The following lemma is analogous to the well-known \emph{many-to-one formula} in  branching random walks.
\begin{lemma}[Many-to-one formula]\label{lem:manytoone}
Let $\Xs$ be a branching L\'evy process with  characteristics $(\sigma^2,a,\Lambda)$, started from $\delta_0$, and let $\xi$ be a L\'evy process with characteristic exponent $\Psi$. For every $t\ge 0$ and every non-negative measurable functional
$f$ on $D([0,t],\RR)$,  we have 
\[
    \EE_{\delta_0}\!\left[
        \sum_{u\in\Uc_t}
        f\bigl((X_u(s))_{0\le s\le t}\bigr)
    \right]
    =
    \EE\!\left[
        e^{-\xi_t} f\bigl((\xi_s)_{0\le s\le t}\bigr)
    \right].
\]
\end{lemma}
       
We refer to \cite[Lemma 6.4]{BeM18} for a proof in branching Lévy process settings, and to the proof of \cite[Lemma 2.2]{BeM18b} for the computation of $\Psi$.
The many-to-one formula is a first-moment consequence of the spine
decomposition, and the L\'evy process $\xi$ is precisely the associated spine process.

To control the behaviour of spine, we introduce the following assumption.
\begin{assumption}\label{Assum:stable}
Fix $\alpha\in(0,2]$. Assume that $\xi$ belongs, without centering,
to the domain of attraction at infinity of a non-degenerate
$\alpha$-stable law $Z$ satisfying
$0<\PP(Z>0)<1$.
\end{assumption}

  For $x>0$, set
  \begin{equation}\label{eqn:def_L}
      \mathscr{L}(x):=x^{\alpha-2}\bigl(\sigma^2+\int_{\{|y|\le x\}}y^2\pi(\dd y)\bigr). 
  \end{equation}
According to \cite[Chapter~XVII, \S5]{Fel}, $\mathscr{L}$ is a slowly varying function under Assumption~\ref{Assum:stable}. 
By the
asymptotic inversion theorem \cite[Theorem~1.5.12]{BGT-regular}, we can therefore choose $c\in\mathrm{RV}_{1/\alpha}$ and $b\in\mathrm{RV}_{1/(\alpha+1)}$ such that  
\begin{equation}\label{eq:stable-scale}
 \frac{c_t^\alpha}{\mathscr L(c_t)}\sim t,
 \qquad\frac{b_t^{\alpha+1}}{\mathscr L(b_t)}\sim t. 
\end{equation}
In particular, $b_t/c_t\to0$, since $b_t/c_t$ is regularly varying
with negative index $1/(\alpha+1)-1/\alpha<0$.
Moreover, since the L\'evy process convergence is equivalent to the marginal convergence, we have convergence in distribution in the Skorokhod $J_1$ topology on c\`adl\`ag functions
\begin{equation}\label{eq:xi-D}
     \left(\frac{\xi_{ts}}{c_t},s\ge0\right)
 \Longrightarrow (D_s,s\ge0), 
\end{equation}
where $D$ is an  $\alpha$-stable process. See our companion paper \cite{DS26} for more details. 
For the stable process $D$ fixed by Assumption~\ref{Assum:stable}, set
\begin{equation}\label{eqn:def_C_star}
C^*:=\lim_{T\to\infty}-\frac{1}{T}
\log\PP\left(|D_s|\le\tfrac12,\ 0\le s\le T\right).
\end{equation}
By \cite[Lemma~1]{Mog74}, this limit exists and $C^*\in(0,\infty)$. This is the constant appearing in our main theorem~\ref{v_finite}.

\subsection{Proof of upper bound}\label{sec:NBLP_upp}

 \begin{proposition}\label{thm_up}
 Under~\eqref{eq:intro-construction}, \eqref{eq:assumption-kill} and Assumptions~\ref{Assum:levy}, \ref{Assum:supercritical}, \ref{Assum:boundary} and \ref{Assum:stable}, the following
 inequality holds:
 	\begin{equation}
		\limsup_{N\to \infty}\frac{(\log N)^{\alpha}}{\mathscr L(\log N)}v_N^{\mathrm{BLP}}\le -C^*.
 	\end{equation}
 \end{proposition}

To derive an upper bound on the velocity of the $N$-BLP, we compare
it with an $N$-branching random walk ($N$-BRW),  whose offspring point process has
the law of  $\Xs_1$  under $\mathbb{P}_{\delta_0}$. Such an $N$-BRW can be viewed as an $N$-BLP in which selection takes
place only at integer times. 

\begingroup
\emergencystretch=2em
Specifically, on the probability space carrying the common decorated family
$(\zeta^u,\eta^u)_{u\in\Uc}$, from which $\Xs$ and $\Xs^N$ are
constructed in Section~\ref{sec:construction_N_BLP}, we construct
a process $\Xs^{[N]}$ inductively on successive unit intervals as follows.
Starting from $\Xs_0^N=\Xs_0^{[N]}\in\Pc_N$, suppose that
$\Xs^{[N]}$ has been constructed up to time $n\in\NN_0$ and that
\[
\Xs_n^N=\xs\prec\ys=\Xs_n^{[N]}.
\]
\endgroup%
Write $\Uc_n^N=\{v_1,\ldots,v_N\}$, with $X_{v_i}(n)=x_i$,
so that $x_i\le y_i$ for every $1\le i\le N$.
Set
\[
    \Xs_t^{[N]}
    :=\sum_{i=1}^N \sum_{\substack{
       \text{ the ancestor of }u\\ \text{ at time }n\text{ is }v_i
}}    \ind{u\in\Uc_t}\delta_{y_i+X_u(t)-x_i},
    \qquad n<t<n+1,
\]
and let $\Xs_{n+1}^{[N]}$ consist of the $N$ rightmost particles
of the same point measure evaluated at $t=n+1$.
By the branching property~\eqref{eqn:branching}, $\Xs^{[N]}$
evolves as a BLP between successive integer times, with selection
taking place only at integer times.

Since every particle in $\Xs_t^N$ descends from some $v_i$ and
$y_i-x_i\ge0$, we have $\Xs_t^N\prec\Xs_t^{[N]}$ for
$n<t<n+1$. The ordering is preserved at time $n+1$ since
$\Xs_{n+1}^N$ contains exactly $N$ particles.
Thus, by induction, almost surely,
\begin{equation}\label{eq:cou_NBRW}
    \Xs_t^N\prec\Xs_t^{[N]}
    \qquad\text{for all }t\ge0.
\end{equation}

Observe that $(\Xs_n^{[N]})_{n\in\NN_0}$ is precisely an
$N$-BRW with reproduction law given by the law of $\Xs_1$ under
$\mathbb{P}_{\delta_0}$. Indeed, at each generation, each particle
independently produces a cluster of offspring according to this
reproduction law, translated by its position, and only the $N$
rightmost offspring are retained.

In view of~\eqref{eqn:vN_var_repre} and~\eqref{eq:cou_NBRW}, it suffices to
bound the expected position of the rightmost particle in this $N$-BRW
at a suitably chosen generation.

\begin{proposition}[Adaptation of Mallein's upper bound, {\cite[ Section~4.3, pp 313-315]{Ma2018a}}]
\label{prop:mallein-NBRW-pos-upper}
Suppose that \eqref{eq:intro-construction}, \eqref{eq:assumption-kill}  and
Assumptions~\ref{Assum:levy}, \ref{Assum:supercritical}, \ref{Assum:boundary} 
and~\ref{Assum:stable} hold for the triplet $(\sigma^2, a, \Lambda)$. 
For each $N\ge1$, let $({\Xs}_n^{[N]})_{n\in\NN_0}$ be
the $N$-BRW started
from $N\delta_0$ with offspring point process $\Xs_1$, where $(\Xs_t)_{t\ge 0}$ is a BLP with triplet $(\sigma^2, a, \Lambda)$. 

In the normalization of~\eqref{eq:stable-scale}, for every $\eta\in(0,1)$, there exists $\delta_\eta>0$ such that
for every fixed $\delta\in(0,\delta_\eta)$,  the following inequality holds:
\begin{equation}\label{eq:NBRW-mean-upper-bound}
    \limsup_{N\to\infty}
    \frac{(\log N)^\alpha}{\mathscr{L}(\log N)}
    \frac{\EE_{\mathbf{0}} \left[M\left(\Xs_{\lfloor N^\delta\rfloor}^{[N]}\right)\right]}{\lfloor N^\delta\rfloor}
    \le -(1-\eta)C^*,
\end{equation}
where $C^*$ is defined in \eqref{eqn:def_C_star}.
\end{proposition}

\begin{proof}
Since our assumptions are slightly
weaker than those in~\cite[Theorem~1.1]{Ma2018a}, Mallein's result does not
apply directly. Nevertheless, we can establish the desired upper bound by adapting his argument in~\cite[Lemma 3.1 and Section~4.3]{Ma2018a}. Let us sketch the proof briefly.

The key ingredient in the proof of \eqref{eq:NBRW-mean-upper-bound} is an
upper bound on the survival probability of a BRW killed
below a linear barrier: 
for every~$\theta>0$, with~$b$ as in~\eqref{eq:stable-scale}, 
\begin{equation}\label{eqn:NBRW_sur_upp}
 \limsup_{n\to\infty}\frac{1}{b_n}
\log\rho^{\mathrm{BRW}}\!\left(n,\theta\frac{b_n}{n}\right)
 \le -\Phi^{-1}(\theta),
\end{equation}
where 
$ \Phi(\theta):=\frac{C^*}{\theta^\alpha}
                 -\frac{\theta}{\alpha+1}$ and
$\rho^{\mathrm{BRW}}(n, \theta\frac{b_n}{n})$ is the survival probability of BRW $(\Xs_n)_{n \in \NN}$ above the (discrete) barrier $j \mapsto  -\theta\frac{b_n}{n} j$ defined as follows:
\[
\rho^{\mathrm{BRW}}(n, \theta\frac{b_n}{n}):= \PP_{\delta_0}\!\left(
\exists\,w\in\Uc_{n}:
        X_w^{}(j)\ge -\theta\frac{b_n}{n} j
        \ \text{for every } j=1,\ldots,n
    \right).
\]
Mallein establishes this bound in~\cite[Lemma 3.1]{Ma2018a} 
by a first-moment argument using only the many-to-one formula~\cite[Lemma~2.1]{Ma2018a}
and a small-deviation upper bound for the spine~\cite[Corollary~2.1]{Ma2018a}.
Lemma~\ref{lem:manytoone} applied at integer times provides
the former, while the latter follows from Mogul'ski\u{i}'s
estimate (\cite[Theorem~1]{Mog74}, see also \cite[Theorem~2.1]{Ma2018a}), which holds under Assumption~\ref{Assum:stable}. 
Therefore, following the same argument as in~\cite[Lemma 3.1]{Ma2018a}, we have \eqref{eqn:NBRW_sur_upp} under the assumptions of Proposition~\ref{prop:mallein-NBRW-pos-upper}, which are weaker than the assumptions of~\cite[Lemma 3.1]{Ma2018a}.

To derive~\eqref{eq:NBRW-mean-upper-bound} from \eqref{eqn:NBRW_sur_upp}, the only additional probabilistic estimate needed is an exponential tail bound, which follows  from Assumption~\ref{Assum:boundary}:
 \begin{equation}\label{eq:NBLP-block-positive-tail}
 \PP_{\mathbf{0}}\left(M(\Xs_{n}^{[N]})\ge z\right)
 \le \ee^{-z}\EE_{\mathbf{0}}\!\left[    \sum_{u\in\Uc_{n}}\ee^{X_u(n)}
 \right]
 =N\ee^{-z},\qquad z\ge0, n\in \NN.
\end{equation}
With this estimate,  the arguments in~\cite[Lemma 4.5]{Ma2018a} and~\cite[p.~315, proof of
the upper bound in Theorem~1.1]{Ma2018a} validate, leading to~\eqref{eq:NBRW-mean-upper-bound}. 

More specifically,  
  we first prove an analogue of \cite[Lemma 4.5]{Ma2018a}: 
for every $\eta\in(0,1)$, there exists $\delta_\eta>0$ such that
for every fixed $\delta\in(0,\delta_\eta)$,  one has, for all sufficiently large
$N$,
\begin{equation}\label{eq:NBRW-finite-block}
\PP_{\mathbf{0}}\left(M({\Xs}_{\lfloor N^\delta\rfloor}^{[N]})\ge-(1-\eta)C^*\frac{\mathscr L(\log N)}{(\log N)^\alpha}\lfloor N^\delta\rfloor\right)
 \le 2 N^{-\delta}.
\end{equation}
The proof of \eqref{eq:NBRW-finite-block} only relies on \eqref{eqn:NBRW_sur_upp},  \eqref{eq:NBLP-block-positive-tail} and a deterministic path lemma (see~\cite[Lemma 4.4]{Ma2018a}). Thus we can prove \eqref{eq:NBRW-finite-block} by following the same arguments as in the proof of \cite[Lemma 4.5]{Ma2018a}.

We now turn~\eqref{eq:NBLP-block-positive-tail} and \eqref{eq:NBRW-finite-block} into an upper bound
on the expected maximum. By \eqref{eq:NBRW-finite-block},
\[
 -\EE_{\mathbf{0}}\!\left[M(\Xs_{\lfloor N^\delta\rfloor}^{[N]})^-\right]
 \le -(1-\eta)C^*
 \frac{\mathscr L(\log N)}{(\log N)^\alpha}
 \lfloor N^\delta\rfloor(1-2N^{-\delta}).
\]
Finally, we control the  contribution of the exceptional event using the exponential tail bound~\eqref{eq:NBLP-block-positive-tail}:
\[
 \EE_{\mathbf{0}}\!\left[M(\Xs_{\lfloor N^\delta\rfloor}^{[N]})^+\right]
 \le \int_0^\infty(1\wedge N\ee^{-x})\,\dd x
 =1+\log N= o(\frac{N^\delta\mathscr L(\log N)}{(\log N)^\alpha}).
\]
Adding the two inequalities yields~\eqref{eq:NBRW-mean-upper-bound}.
\end{proof}

 \begin{proof}[Proof of Proposition~\ref{thm_up}]
 By  \eqref{eqn:vN_var_repre} in Proposition~\ref{thm:exist}  and \eqref{eq:cou_NBRW}, for every $n\in\NN$,
\begin{equation}\label{eqn:vN_BLP_upp}
    v_N^{\mathrm{BLP}}
    \le \frac{\EE_{\mathbf{0}}[M(\Xs_n^N)]}{n}
    \le \frac{\EE_{\mathbf{0}}[M(\Xs_n^{[N]})]}{n}.
\end{equation}
     Combining \eqref{eqn:vN_BLP_upp} and Proposition~\ref{prop:mallein-NBRW-pos-upper}, we derive that 
\[
\limsup_{N\to \infty}\frac{(\log N)^{\alpha}}{\mathscr L(\log N)}v_N^{\mathrm{BLP}}\le -(1-\eta)C^*.
\]
Letting $\eta\to 0$ yields the desired upper bound.
 \end{proof}

\section{The lower bound}\label{sec:N-BLP_lower_bound}
The main aim of this section is to prove the lower bound, which requires in addition the following integrability assumptions to control the tail behaviour of the spine $\xi$ and the  L\'evy process $\zeta$. 
\begin{assumption}\label{ass_int}
$$\lim_{x\to \infty}\frac{x^{\alpha}}{\mathscr L(x)}\int_{\mathcal{P}} \sum_{k\ge 1}  e^{x_k} \mathbbm{1}_{\{\sum_{i\neq k}e^{x_i}> e^{x+(x_k\vee 0)}\}}\Lambda(\dd \fx)=0.$$    
\end{assumption}
\begin{remark}
Assumption~\ref{ass_int} is a weaker integrability condition than the direct analogous assumption for the $N$-BRWs \cite[Eq.~(1.9)]{Ma2018a}, which gives 
    $$\lim_{x\to \infty}\frac{x^{\alpha}}{\mathscr L(x)}\int_{\mathcal{P}} \sum_{k\ge 1}  e^{x_k} \mathbbm{1}_{\{\sum_{i}e^{x_i}> e^{x+x_k}\}}\Lambda(\dd \fx)=0.$$
\end{remark}

\begin{assumption}\label{Assum:levy_pth_mom} 
There exists $p>1$ such that   \begin{equation}\label{eqn:Levy_pth_moment}
    \int_{\{|x_1|>1\}} |x_1|^p\,\Lambda(\dd\xs)<\infty.
    \end{equation}
    \end{assumption}

\begin{proposition}\label{thm_low}
	Under~\eqref{eq:intro-construction}, \eqref{eq:assumption-kill} and Assumptions~\ref{Assum:supercritical}, \ref{Assum:boundary}, \ref{Assum:stable},   \ref{ass_int} and \ref{Assum:levy_pth_mom}, the
	following inequality holds:
	\begin{equation}
		\liminf_{N\to \infty}\frac{(\log N)^{\alpha}}{\mathscr L(\log N)} v_N^{\mathrm{BLP}}\ge -C^*.
	\end{equation}
\end{proposition}
In the rest of this section we complete the proof of Proposition~\ref{thm_low}.

\subsection{Proof strategy}\label{low_pf_strategy}

By Proposition~\ref{thm:exist}, the speed $v_N^{\mathrm{BLP}}$ exists
for each fixed $N$. To bound it from below, it therefore suffices to
estimate $L(\Xs_t^N)/t$ from below along a single sequence of times
tending to infinity. Since the convergence in~\eqref{eqn:velocity}
holds almost surely, these times may be random.

We borrow this idea from Mallein~\cite[Section~4.4]{Ma2018a}
(see also~\cite{BG10}). In the discrete-time setting, Mallein couples
the $N$-BRW with an auxiliary system that stays below it. The key observation is the discrete-time analogue of Proposition~\ref{prop_sur}, with high probability,  in BRW there exists a generation within a prescribed time window at which all $N$ particles lie above a linear barrier whose slope is
close to the desired lower bound.  This forces the entire population
of the $N$-BRW above the barrier, since selection
retains only the $N$ rightmost particles. At the first such generation,
the auxiliary system can restart with all $N$ particles at the
position of the leftmost one, while preserving the monotone
coupling. By the strong law
of large numbers we get the lower bound.

The first difficulty in adapting this argument to continuous time
arises at the origin. Fix $\varepsilon_1>0$ and set
$ a_N:=(1+\varepsilon_1)C^*
    \frac{\mathscr L(\log N)}{(\log N)^\alpha}.
$
Owing to the oscillations of the L\'evy motions, an ancestral
path started on the barrier $t\mapsto-a_Nt$ may fall below it
immediately. 

A natural way to overcome this difficulty is to
start the BLP at some position $c>0$, as in
Proposition~\ref{prop_sur}.
However, this simple modification is problematic in the renewal
argument. Although shifting the initial configuration by a fixed
distance $c>0$ does not affect the asymptotic velocity, granting
the auxiliary process $\Ys$ such a displacement at each restart
would accumulate an additional displacement of $kc$ after $k$
restarts. This would contribute a non-negligible term to the
velocity and prevent us from obtaining the desired lower bound.

We therefore start $\Ys$ from $N\delta_0$ but suppress
branching up to time $1$. So the $N$ particles move
as independent copies of the selected L\'evy process $\zeta$
up to time~$1$, after which $\Ys$ evolves as an $N$-BLP.
This gives each particle a positive probability of lying above level $c>0$ at time~$1$, while preserving the
monotone coupling $\Ys_t\prec\Xs_t^N$ for all $t\ge1$
by Proposition~\ref{prop:NBLP-semigroup-order}\textup{(iv)}
and \textup{(i)}.

To avoid the cumbersome construction of a coupling over
successive restarts in continuous time, we implement the
same renewal idea using a single stopping time
\[
    T^{\Ys}:=H_N\wedge\inf\{t\ge1:L(\Ys_t)\ge-a_Nt\},
    \qquad
    H_N\asymp\frac{(\log N)^{\alpha+1}}{\mathscr L(\log N)}.
\]
Using the strong Markov property at $T^{\Ys}$ and the $L^1$
convergence in Proposition~\ref{thm:exist}, we show in
Lemma~\ref{lem:cou_low} that
$
    v_N^{\mathrm{BLP}}\ge
    \frac{\EE[L(\Ys_{T^{\Ys}})]}{\EE[T^{\Ys}]}.
$
Finally, we show that $L(\Ys_{T^{\Ys}})\ge-a_NT^{\Ys}$ with sufficiently
high probability (Proposition~\ref{prop:est_good_event}), by relating this event to the survival of a BLP
with a linear barrier  (Lemma~\ref{lem:AB_inclu}).

\subsection{Proof step 1: Reduce speed estimate to position estimate}

Working under $\PP:=\PP_{N\delta_0}$ on the probability space carrying the common
decorated family $(\zeta^u,\eta^u)_{u\in\Uc}$ used to define $\Xs^N$, we construct an auxiliary
process $\Ys$ as follows.

\begin{enumerate}
    \item $\Ys_0=N\delta_0$;
    \item $\Ys_t=\sum_{i=1}^N \delta_{\zeta_t^{(i,\emptyset)}}$ for $0\le t \le 1$. Hence $(\Ys_t)_{0\le t\le 1}$ moves as $N$ i.i.d.\ L\'evy processes with characteristic triplet $(\sigma^2, a , \Lambda_1)$.
    \item $(\Ys_t)_{t\ge 1}$ moves as an $N$-BLP starting from $\Ys_1$ on $[1, \infty)$.
\end{enumerate}
For each $t\ge 0$, let $\Uc_t^{\Ys}\subseteq\Uc_t$ denote the set of
labels of the particles alive in $\Ys$ at time $t$.

We introduce a $(\Fc_t^{\Uc})$-stopping time which will appear in the intermediate step (Lemma~\ref{lem:cou_low}) of proof for lower bound. Let us first give some notations.
Fix $\varepsilon_1>0$ and choose $\varepsilon_5\in(0,1)$ such that
$(1-\varepsilon_5)(1+\varepsilon_1)>1$.
Let $R>0$ and $c>1$ be constants, to be determined by the Galton--Watson
argument in the proof of Proposition~\ref{thm_low}.
For $N$ sufficiently large, set
\[
\begin{aligned}
 a_N&:=(1+\varepsilon_1)C^*
       \frac{\mathscr L(\log N)}{(\log N)^\alpha},
 & n_N&:=\left\lceil\frac{\log N}{\log c}\right\rceil,\\
 m_N&:=\frac{Rn_N}{\varepsilon_5a_N},
 & H_N&:=1+m_N+n_N.
\end{aligned}
\]
Define
\begin{equation}
   T^{\Ys} := H_N \wedge \inf\{t \ge 1 : L(\Ys_t) \ge -a_N t\},
\end{equation}
with the convention $\inf\varnothing = \infty$.
Then $T^{\Ys}$ is a bounded stopping time with respect to $(\Fc_t^{\Uc})_{t\ge0}$
and takes values in $[1,H_N]$.

\begin{lemma}\label{lem:cou_low}
With $v_N^{\mathrm{BLP}}$ the velocity given by Proposition~\ref{thm:exist}, the following inequality holds:
\begin{equation}
    v_N^{\mathrm{BLP}}\ge \frac{\EE[L(\Ys_{T^{\Ys}})]}{\EE[T^{\Ys}]}.
\end{equation}
\end{lemma}
\begin{proof}

We first show that 
\begin{equation}\label{eqn:YZ_compa}
    \EE[L(\Xs_{t+T^{\Ys}}^N)]\ge \EE[L(\Ys_{T^{\Ys}})]+\EE[L(\Xs_{t}^{N})], \qquad t\ge 0.
\end{equation}

Combining Proposition~\ref{prop:NBLP-semigroup-order} \textup{(i)} and \textup{(iv)},
we may couple $\Xs^N$ and $\Ys$ such that almost surely,
\begin{equation*}
    \Ys_s\prec\Xs_s^N
    \qquad\text{for every }s\ge 0.
\end{equation*}
In particular, the following inequality holds:
\begin{equation}\label{eqn:X_ge_Y}
    \EE[L(\Xs_{t+T^{\Ys}}^N)]\ge \EE \left[L(\Ys_{t+T^{\Ys}})\right].
\end{equation}
Since $(\Ys_t)_{t\ge 1}$ is an $N$-BLP, applying the strong Markov property (Proposition~\ref{NBLP_SMP}) at $T^{\Ys}\ge 1$, we have
\begin{equation}\label{eqn:YZ_SMP}
 \EE \left[L(\Ys_{t+T^{\Ys}})\right]
 =\EE\left[(P_{t}L)(\Ys_{T^{\Ys}}^{})\right].
\end{equation}
Here $(P_t)_{t\ge 0}$ is the transition kernel of $N$-BLPs.
Proposition~\ref{prop:NBLP-semigroup-order}(i) and (iii) then give 
\begin{equation}\label{eqn:XY_compa}
 \EE\left[(P_{t}L)(\Ys_{T^{\Ys}})\right] \ge\EE [L(\Ys_{T^{\Ys}})]+\EE [L(\Xs_{t}^N)].
\end{equation}
 \eqref{eqn:X_ge_Y}, \eqref{eqn:YZ_SMP} and \eqref{eqn:XY_compa} yield \eqref{eqn:YZ_compa}.

Fix $s>H_N$. Integrating \eqref{eqn:YZ_compa} from $0$ to $s$, we obtain 
\[
\EE\left[\int_{0}^{s}L(\Xs_{t+T^{\Ys}}^N)\dd t\right]\ge s\EE\left[ L(\Ys_{T^{\Ys}}) \right]+\EE\left[\int_{0}^{s}L(\Xs_{t}^{N})\dd t\right].
\]
Then it follows that 
\begin{equation}\label{eqn:expec_low}
\EE\left[\int_{s}^{s+T^{\Ys}}L(\Xs_{t}^{N})\dd t\right]-\EE\left[\int_{0}^{T^{\Ys}}L(\Xs_{t}^{N})\dd t\right]\ge s\EE\left[ L(\Ys_{T^{\Ys}}) \right].
\end{equation}
Since $T^{\Ys}\le H_N$, the $\mathcal L^1$ convergence
in Proposition~\ref{thm:exist} gives
\[
 \begin{aligned}
 & \frac{1}{s}\EE\left[\int_{s}^{s+T^{\Ys}}L(\Xs_{t}^{N})\dd t\right]
 -v_N^{\mathrm{BLP}}\EE [T^{\Ys}]
\\
 &\quad\le \EE\left[\int_{s}^{s+T^{\Ys}}\left(\frac{L(\Xs_{t}^{N})}{s}-v_N^{\mathrm{BLP}}\right)^+\dd t\right]
 \\
 &\quad\le \int_{0}^{H_N}\EE\left[\left(\frac{L(\Xs_{s+t}^{N})}{s}-v_N^{\mathrm{BLP}}\right)^+\right]\dd t
 \longrightarrow0
 \qquad(s\to\infty).
 \end{aligned}
\]
Dividing \eqref{eqn:expec_low} by $s$
and letting $s\to\infty$ yields
\[
 \EE [L(\Ys_{T^{\Ys}})]
 \le v_N^{\mathrm{BLP}}\EE [T^{\Ys}].
\]
Since $\EE [T^{\Ys}]\ge1$, the claimed bound follows.
\end{proof}

\subsection{Proof step 2: Derive estimate on good events}
Define the good event
\[
 A^{\Ys}:= \{L(\Ys_{T^{\Ys}}) \ge -a_N T^{\Ys}\}.
\]
  We expect event $A^{\Ys}$ to occur with sufficiently high  probability, which means typically $\Ys$  reaches the target speed within the prescribed time window.
  
Following the strategy outlined in Section \ref{low_pf_strategy}, we prove the lower bound
by showing that:
\begin{proposition}\label{prop:est_good_event}
   There exists $\lambda>0$ such that for all sufficiently large $N$,
\[
\mathbb{P}\bigl((A^{\Ys})^c\bigr)\le e^{-N^\lambda}.
\]
\end{proposition}

    We bound $(A^{\Ys})^c$ from above by the intersection of $N$ independent events. 
    For~$u\in\Uc_1^{\Ys}$, set
\begin{equation*}
    B_N(u):=
    \left\{
        \#\left\{v\in\Uc_{H_N}:
        \begin{array}{@{}l@{}}
            \text{the ancestor of }v \text{ at time } 1 \text{ is }u,\\
            X_v(s)\ge-a_N(s-1)\text{ for all }s\in[1,H_N]
        \end{array}
        \right\}>N
    \right\}.
\end{equation*}

\begin{lemma}\label{lem:AB_inclu}
The following inclusion holds:
\begin{equation*}   
   (A^{\Ys})^c \subseteq
\bigcap_{\substack{u\in\Uc_1^{\Ys}}} B_N(u)^c\, \quad \text{ almost surely}.
\end{equation*}
\end{lemma}
\begin{proof}
 By the definition of~$T^{\Ys}$, $A^{\Ys}$ and the
right-continuity of~$s\mapsto L(\Ys_s)$, we have 
$$L(\Ys_s)<-a_Ns, \quad   
s\in[1,H_N],\quad \text{ on $ (A^{\Ys})^c$ }.$$
Suppose for contradiction that $B_N(u)\cap (A^{\Ys})^c\neq \emptyset$ for some $u \in \Uc_1^{\Ys}$, then we can choose $N$ particles $v_1, v_2, \cdots, v_N \in \Uc_{H_N}$ whose ancestor at time $1$ is $u$  such that 
\begin{equation}\label{eqn:BLP_contradict}
 \min_{1\le i\le N} X_{v_i}(s)
    \ge -a_N(s-1)>-a_Ns>L(\Ys_s),
    \qquad s\in[1,H_N],\quad \text{ on $B_N(u)\cap (A^{\Ys})^c$ }.
\end{equation}
Recall that $(\Ys_s)_{s\ge 1}$ is an $N$-BLP, by \eqref{eqn:BLP_contradict} these $N$ particles $v_1, v_2, \cdots, v_N $ also belong to $\Uc_{H_N}^{\Ys}$, which means $\min_{1\le i\le N} X_{v_i}(H_N)\le L(\Ys_{H_N})$, thus leading a contradiction. 

More precisely, let $\Ys^{(b)}$ be the $(N,b)$-BLP started from $\Ys_1$ at time~$1$
using the same decorated family.
By Proposition~\ref{Prop_def_NBLP} applied conditionally on~$\Fc_1^{\Uc}$,
almost surely
\[
    \Ys_s^{(b)}=\Ys_s,\qquad 1\le s\le H_N,
\]
for all sufficiently large integers~$b$.
As each $X_{v_i}$ is bounded on $[1,H_N]$, we may also require
\[
    X_{v_i}(s)-X_{v_i}(s-)\ge -b,
    \qquad 1<s\le H_N,\quad 1\le i\le N.
\]
Thus none of these $N$ particles $v_1, v_2, \cdots, v_N $ is suppressed by truncation.

By Step~3 of Section~\ref{sec:construct_N,b_BLP}, every particle~$w$
discarded by selection at time $s\in(1,H_N]$ satisfies
\[
    X_w(s)\le L(\Ys_s^{(b)})=L(\Ys_s)
    <\min_{1\le i\le N}X_{v_i}(s).
\]
Induction over the finitely many selection times shows that none of $\{v_1, v_2, \cdots, v_N  \}$ is discarded. Hence
\[
\Ys_{H_N}=\Ys_{H_N}^{(b)}=\sum_{i=1}^{N}\delta_{X_{v_i}(H_N)},\qquad\text{so}\qquad
    L(\Ys_{H_N})=\min_{1\le i\le N}X_{v_i}(H_N)\ge -a_N(H_N-1).
\]
This contradicts $L(\Ys_{H_N})<-a_N H_N$ and concludes the proof.
\end{proof}

Now we give a lower bound for the probability of $B_N(u)$ by considering the following ``good" scenario:
\begin{enumerate}
    \item 
At time $1+m_N$, let the BLP contain at least one particle~$v\in\Uc_{1+m_N}$ whose ancestor at time~$1$ is~$u$ and whose ancestral path lies above
the \textbf{slightly higher} barrier:
    \begin{equation*}
        X_v(s)\ge -(1-\varepsilon_5)a_N(s-1)\,,\qquad 1\le s\le 1+m_N\,.
    \end{equation*}
\item  Choose one such~$v$. The higher barrier places~$v$ at least~$\varepsilon_5a_Nm_N=Rn_N$ above the original barrier $s\mapsto -a_N(s-1)$ at time~$1+m_N$.

\item From this height, its descendants can grow exponentially over
the remaining~$n_N\asymp\log N$ units of time while staying above
the original barrier, with probability bounded away from zero.
\end{enumerate}
To denote the probability
of the event in~(i), we introduce the following notation. For $x>0$, recall that $\PP_{\delta_x}$ denotes the law of a BLP
started from a single particle at position $x$.
For $t\ge0$ and $\varepsilon>0$, define
$$\rho(t, \varepsilon, x):=\PP_{\delta_x}(\exists u \in\Uc_t: X_u(s)\ge -\varepsilon s ,\;  0\le s \le t).$$
This is the probability that a BLP starting from $\delta_x$  with linear barrier $s\mapsto -\varepsilon s$ survives  until time $t$.
With this notation, we claim the following lemma.

\begin{lemma}\label{lem: B_Nu_estimate}
   For every $\varepsilon_2>0$, there exist constants~$R>0$,
$c>1$ and~$r_2>0$, such that for all sufficiently large~$N$,
\begin{equation}\label{BLP_barrier}
    \PP\bigl(B_N(u)\mid\Fc_1^{\Uc}\bigr)
    \ge \rho\bigl(m_N,(1-\varepsilon_5)a_N,\varepsilon_2\bigr)\,r_2
    \qquad\text{a.s. for all }u\in\Uc_1^{\Ys}\text{ with }X_u(1)\ge\varepsilon_2\,.
\end{equation} 
\end{lemma}

\begin{proof}
    Fix~$u\in\Uc_1^{\Ys}$
with~$X_u(1)\ge\varepsilon_2$ and set
\begin{equation}\label{eqn:SN_u}
    S_N(u):=
    \left\{
        \exists\,v\in\Uc_{1+m_N}:
        \begin{array}{@{}l@{}}
            \text{the ancestor of }v \text{ at time } 1 \text{ is }u,\\
            X_v(s)\ge-(1-\varepsilon_5)a_N(s-1)
            \text{ for all }s\in[1,1+m_N]
        \end{array}
    \right\}.
\end{equation}
By the branching property and monotonicity in the starting position,
\begin{equation}\label{eqn:SN_u_low}   \PP\bigl(S_N(u)\mid\Fc_1^{\Uc}\bigr)
    =\rho\bigl(m_N,(1-\varepsilon_5)a_N,X_u(1)\bigr)
    \ge\rho\bigl(m_N,(1-\varepsilon_5)a_N,\varepsilon_2\bigr).
\end{equation}
Based on \eqref{eqn:SN_u_low}, to prove~\eqref{BLP_barrier}, it suffices to choose~$R>0$, $c>1$ and~$r_2>0$ such that, for all sufficiently large~$N$,
\begin{equation}\label{eqn:BN_after_survival}   \PP\bigl(B_N(u)\mid\Fc_{1+m_N}^{\Uc}\bigr)\ge r_2
    \qquad\text{a.s. on }S_N(u)\,.
\end{equation}
 The tower property then completes the proof. 
In the rest of the proof, we prove~\eqref{eqn:BN_after_survival} in three steps.

\emph{{Step 1: From the original linear barrier to a horizontal one.}}
On~$S_N(u)$, choose the first particle~$v$ satisfying~\eqref{eqn:SN_u} in a fixed enumeration of~$\Uc$. This choice is~$\Fc_{1+m_N}^{\Uc}$-measurable.

Up to time~$1+m_N$, the ancestral path of~$v$ already satisfies the barrier condition in~$B_N(u)$. For~$1+m_N\le s\le H_N$, the identity~$\varepsilon_5a_Nm_N=Rn_N$ gives
\begin{equation*}
    X_v(1+m_N)-Rn_N
    \ge -(1-\varepsilon_5)a_Nm_N-Rn_N
    =-a_Nm_N\ge -a_N(s-1)\,.
\end{equation*}
Thus, among the descendants of~$v$ born after $1+m_N$ and alive at time~$H_N$, it suffices to count those whose ancestral paths stay at or above the fixed level~$X_v(1+m_N)-Rn_N$ throughout the remaining~$n_N$ units of time.

Measure time from~$1+m_N$ and positions relative to~$X_v(1+m_N)$. Given~$\Fc_{1+m_N}^{\Uc}$, the family of~$v$ then evolves as a BLP started from~$\delta_0$. This follows from the branching property and spatial homogeneity
(see Step~2 of Section~\ref{sec:construct_N,b_BLP}). Hence, on~$S_N(u)$,
\begin{equation}\label{eqn:BN_fixed_barrier}
    \PP\bigl(B_N(u)\mid\Fc_{1+m_N}^{\Uc}\bigr)
    \ge \PP_{\delta_0}\!\left(
      \#\left\{w\in\Uc_{n_N}:\inf_{0\le s\le n_N} X_w(s)\ge -Rn_N\right\}>N
    \right)\,.
\end{equation}

\emph{{Step 2. A Galton--Watson lower bound.}}
Under~$\PP_{\delta_0}$, set~$Z_0^{(R)}=1$ and, for each integer~$j\ge1$, let
\begin{equation*}
    Z_j^{(R)}:=\#\left\{w\in\Uc_j:
      \inf_{0\le s\le1} X_w(k+s)\ge X_w(k)-R
      \ \text{for }k=0,\ldots,j-1\right\}\,.
\end{equation*}
Here~$X_w(k)$ is the position of the ancestor of~$w$ at time~$k$. For each~$w$ counted in~$Z_{n_N}^{(R)}$, induction gives~$X_w(k)\ge-kR$. Thus, for~$k=0,\ldots,n_N-1$ and~$0\le s\le1$,
\begin{equation*}
    X_w(k+s)\ge X_w(k)-R\ge -(k+1)R\ge -Rn_N\,.
\end{equation*}
It follows from~\eqref{eqn:BN_fixed_barrier} that, on~$S_N(u)$,
\begin{equation*}    \PP\bigl(B_N(u)\mid\Fc_{1+m_N}^{\Uc}\bigr)
    \ge \PP_{\delta_0}\bigl(Z_{n_N}^{(R)}>N\bigr)\,.
\end{equation*}
The path constraint on each unit interval involves only relative
displacements. Hence, by the branching property and spatial
homogeneity, the conditional law of~$Z_{j+1}^{(R)}$
given~$\Fc_j^{\Uc}$ is that of a sum of~$Z_j^{(R)}$
independent copies of~$Z_1^{(R)}$.
Thus~$(Z_j^{(R)})_{j\ge0}$ is a Galton--Watson process.

\emph{{Step 3. Choose the constants.}}
Every particle counted in~$Z_1^{(R)}$ ends at or above~$-R$. By~\eqref{eqn:cumulantProp} and Assumption~\ref{Assum:boundary},
\begin{equation*}
    \EE_{\delta_0}[Z_1^{(R)}]\le e^R\EE_{\delta_0}\!\bigg[\sum_{w\in\Uc_1}e^{X_w(1)}\bigg]=e^R\,.
\end{equation*}
Each ancestral path is c\`adl\`ag and hence bounded below on~$[0,1]$. Thus~$Z_1^{(R)}\uparrow\#\Uc_1$ almost surely as~$R\to\infty$. 
Since $\EE_{\delta_0}[\#\Uc_1]>1$ by \eqref{eq:assumption-kill} and Assumption~\ref{Assum:supercritical}, we can choose by monotone convergence $R>0$ large enough such that $\EE_{\delta_0}[Z_1^{(R)}]>1$. Then choose $c\in (1,\EE_{\delta_0}[Z_1^{(R)}])$.  By the Seneta--Heyde theorem~\cite[Theorem~I.10.3]{AtN04}, almost surely on survival,
\begin{equation*}
    \lim_{j\to\infty}\bigl(Z_j^{(R)}\bigr)^{1/j}
    =\EE_{\delta_0}[Z_1^{(R)}]>c\,.
\end{equation*}
Since~$n_N\to\infty$, it follows that~$Z_{n_N}^{(R)}>c^{n_N}\ge N$ eventually on survival. 
Thus, by bounded convergence,
\begin{equation*}
    \lim_{N\to\infty}\PP_{\delta_0}\bigl(Z_{n_N}^{(R)}>N\bigr)
    =\PP_{\delta_0}\bigl(Z_j^{(R)}>0\text{ for all }j\ge0\bigr)>0\,.
\end{equation*}
Taking~$r_2= \frac{1}{2}\lim_{N\to\infty}\PP_{\delta_0}\bigl(Z_{n_N}^{(R)}>N\bigr)$ proves~\eqref{eqn:BN_after_survival}. 
\end{proof}

We choose $\varepsilon_2>0$ such that the selected L\'evy process $\zeta$ satisfies $$r:=\PP(\zeta_1\ge\varepsilon_2)>0.$$
To see that such a choice is possible, suppose that $\PP(\zeta_1>0)=0$.
By stationary independent increments,
\begin{equation*}
    \PP(\zeta_{1/k}>0)^k\le \PP(\zeta_1>0)=0,\qquad k=1,2,\ldots.
\end{equation*}
Thus $\zeta$ is almost surely nonincreasing on the nonnegative rationals
and hence, by right-continuity, on $[0,\infty)$. Since $x_j\le x_1$ for $j\ge2$,
all particles of the BLP started from $\delta_0$ remain nonpositive.
Lemma~\ref{lem:manytoone} gives
\begin{equation*}
   \EE[e^{-\xi_t}\ind{\xi_t>0}]
   =\EE_{\delta_0}\biggl[\sum_{v\in\Uc_t}\ind{X_v(t)>0}\biggr]=0,
   \qquad t>0.
\end{equation*}
This contradicts $\xi_t/c_t\Rightarrow D_1$ with $\PP(D_1>0)>0$ by
\eqref{eq:xi-D} and Assumption~\ref{Assum:stable}.

With this chosen $\varepsilon_2$, we apply Lemma~\ref{lem: B_Nu_estimate} to prove Proposition~\ref{prop:est_good_event}. The proof relies on an estimation for the survival probability of a BLP with a killing barrier. 
We have the following lower bound from a companion paper \cite{DS26}, which is an analogue of results in BRWs \cite{BG10,Ma2018a}.

\begin{proposition}[\cite{DS26}] \label{prop_sur}
    Let~$b$ be as in~\eqref{eq:stable-scale}. Under Assumptions  \ref{Assum:boundary}, \ref{Assum:stable}, \ref{ass_int} and \ref{Assum:levy_pth_mom}, for $\varepsilon,x >0$, we have 
       $$\liminf_{t\to \infty}\frac{\log\rho(t,\varepsilon \frac{b_t}{t},x)}{b_t}\ge-\Big(\frac{C^*}{\varepsilon}\Big)^{\frac{1}{\alpha}}.$$
\end{proposition}
\begin{proof}[Proof of Proposition~\ref{prop:est_good_event}]
Combining Lemma~\ref{lem:AB_inclu} and Lemma~\ref{lem: B_Nu_estimate}, we derive that 
    \begin{align*}    \PP\bigl((A^{\Ys})^c\mid\Fc_1^{\Uc}\bigr)
    &\le \PP\biggl(\bigcap_{u\in\Uc_1^{\Ys}}B_N(u)^c
          \,\biggm|\,\Fc_1^{\Uc}\biggr)\\
    &=\prod_{u\in\Uc_1^{\Ys}}
         \bigl(1-\PP(B_N(u)\mid\Fc_1^{\Uc})\bigr)\\
    &\le\prod_{u\in\Uc_1^{\Ys}}
         \bigl(1-\rho\bigl(m_N,(1-\varepsilon_5)a_N,\varepsilon_2\bigr)\,r_2\ind{X_u(1)\ge\varepsilon_2}\bigr).
\end{align*}
By construction, $\Uc_1^{\Ys}=\{(i,\varnothing):1\le i\le N\}$ and the
positions $X_{(i,\varnothing)}(1)$ are independent copies of $\zeta_1$.
Taking expectations gives
\begin{equation}\label{eqn:AY_exp_bound}
\begin{aligned}
    \PP\bigl((A^{\Ys})^c\bigr)
    &\le \bigl(\EE[1-\rho\bigl(m_N,(1-\varepsilon_5)a_N,\varepsilon_2\bigr)\,r_2\ind{\zeta_1\ge\varepsilon_2}]\bigr)^N\\
    &=(1-\rho\bigl(m_N,(1-\varepsilon_5)a_N,\varepsilon_2\bigr)\,r_2 \, r)^N\\
    &\le \exp\{-Nr\rho\bigl(m_N,(1-\varepsilon_5)a_N,\varepsilon_2\bigr)\,r_2\}.
\end{aligned}
\end{equation}
Since $r$ and $r_2$ are positive constants, to complete the proof, it suffices to show that
\begin{equation*}
    \liminf_{N\to\infty}
    \frac{\log\rho\bigl(m_N,(1-\varepsilon_5)a_N,\varepsilon_2\bigr)}
         {\log N}>-1.
\end{equation*}

According to Proposition~\ref{prop_sur} with $x=\varepsilon_2$, for every $\varepsilon>0$,
\begin{equation}\label{eqn: prop_sur_apply}
\rho\left(m_N,\varepsilon\frac{b_{m_N}}{m_N},\varepsilon_2\right)
 \ge
 \exp\left\{-\left[\frac{C^*+o(1)}{\varepsilon}\right]^{1/\alpha}
 b_{m_N}\right\}.
\end{equation}
To apply Proposition~\ref{prop_sur} at time $m_N$, we compare
$(1-\varepsilon_5)a_N$ with $b_{m_N}/m_N$. Since $n_N\sim\log N/\log c$
and $\mathscr{L}$ is slowly varying,
\[
m_N=\frac{R n_N}{\varepsilon_5a_N}
    \sim\frac{(d\log N)^{\alpha+1}}{\mathscr{L}(d\log N)},
    \qquad
    d:=\left(\frac{R}{\varepsilon_5(1+\varepsilon_1)C^*\log c}\right)^{1/(\alpha+1)}.
\]
Hence by asymptotic inversion in~\eqref{eq:stable-scale} we have 
$b_{m_N}\sim d\log N$. 
Moreover, 
\begin{equation*}
    \frac{(1-\varepsilon_5)a_Nm_N}{b_{m_N}}
    =\frac{(1-\varepsilon_5)R n_N}{\varepsilon_5 b_{m_N}}
    \longrightarrow (1-\varepsilon_5)(1+\varepsilon_1)C^*d^\alpha.
\end{equation*}
Since $(1-\varepsilon_5)(1+\varepsilon_1)>1$, we can fix $\varepsilon$ such that
\begin{equation*}
    C^*d^\alpha<\varepsilon<(1-\varepsilon_5)(1+\varepsilon_1)C^*d^\alpha.
\end{equation*}
Since $z\mapsto\rho(t,z,x)$ is nondecreasing, combining \eqref{eqn: prop_sur_apply} and $b_{m_N}\sim d\log N$ we deduce that 
\begin{align*}
     \liminf_{N\to\infty}
    \frac{\log\rho\bigl(m_N,(1-\varepsilon_5)a_N,\varepsilon_2\bigr)}
         {\log N}
    &\ge\liminf_{N\to\infty}
    \frac{\log\rho\!\left(m_N,\varepsilon b_{m_N}/m_N,\varepsilon_2\right)}
         {\log N}\\
    &\ge -d\left(\frac{C^*}{\varepsilon}\right)^{1/\alpha}>-1.
\end{align*}
Then for any $0<\lambda<1-d(C^*/\varepsilon)^{1/\alpha}$,  \eqref{eqn:AY_exp_bound} yields
$\PP\bigl((A^{\Ys})^c\bigr)\le \exp\{-N^\lambda\}$.
\end{proof}

\subsection{Proof step 3: Combine previous estimates to obtain lower bound }

\begin{proof}[Proof of Proposition~\ref{thm_low}]
    According to Lemma \ref{lem:cou_low}, we have $ v_N^{\mathrm{BLP}} \ge \frac{\EE[L(\Ys_{T^{\Ys}})]}{\EE[T^{\Ys}]}$.  
 Now we bound $\EE[L(\Ys_{T^{\Ys}})]$.
By right-continuity of $t\mapsto L(\Ys_t)$ and the definition of $T^{\Ys}$ and $A^{\Ys}$,
\begin{equation}\label{eqn:recall_good_event}
 A^{\Ys}= \{L(\Ys_{T^{\Ys}}) \ge -(1+\varepsilon_1)C^*
       \frac{\mathscr L(\log N)}{(\log N)^\alpha} T^{\Ys}\}\supseteq  \{T^{\Ys}<H_N\}.
\end{equation}
Thus $T^{\Ys}=H_N$ on $(A^{\Ys})^c$, and
\begin{equation}\label{eq_low_1}
    L(\Ys_{T^{\Ys}})\ge -(1+\varepsilon_1)C^*
       \frac{\mathscr L(\log N)}{(\log N)^\alpha} T^{\Ys}-L(\Ys_{H_N})^-\,\mathbbm{1}_{(A^{\Ys})^c}\,.
\end{equation}
  By \eqref{eq_low_1} and $\EE[T^{\Ys}]\ge1$, we have 
\begin{equation}\label{v_Low}
\frac{(\log N)^{\alpha}}{\mathscr L(\log N)} v_N^{\mathrm{BLP}}
\ge -(1+\varepsilon_1)C^*
-\frac{(\log N)^{\alpha}}{\mathscr L(\log N)}
{\mathbb{E}\left[L(\Ys_{H_N})^-\mathbbm{1}_{(A^{\Ys})^c}\right]}.
\end{equation}
Hence it remains to estimate $\mathbb{E}[L(\Ys_{H_N})^-\mathbbm{1}_{(A^{\Ys})^c}]$.

By assumption~\ref{Assum:levy_pth_mom} we can choose $p>1$ such that $\EE[|\zeta_1|^p]<\infty$. By H\"older's inequality,
\begin{equation}\label{eq_bad_event_holder}
    \EE\!\left[L(\Ys_{H_N})^-\,\mathbbm{1}_{(A^{\Ys})^c}\right]
    \le \left( \EE\!\left[\bigl(L(\Ys_{H_N})^-\bigr)^p\right]
\right)^{1/p} \PP\bigl((A^{\Ys})^c\bigr)^{1-1/p}\,.
\end{equation}
By Proposition~\ref{prop:est_good_event}, for some $\lambda\in (0,1)$ and all sufficiently large $N$,
\begin{equation}\label{eq_bad_event}
    \mathbb{P}((A^{\Ys})^c)
    \le \exp{(-N^{{\lambda}})} .
\end{equation}

 Now we turn to estimate $\EE\!\left[\bigl(L(\Ys_{H_N})^-\bigr)^p\right]$. Recall that $\Ys$ evolves as $N$ i.i.d. L\'evy processes during $[0,1]$ and evolves as $N$-BLPs from time $1$. Thus a natural lower bound for $\Ys$ is $N$ independent copies of~$\zeta$.
 Applying Proposition~\ref{prop:NBLP-semigroup-order}\textup{(iv)}, we obtain
 \begin{equation*}    \EE\!\left[\bigl(L(\Ys_{H_N})^-\bigr)^p\right]
    \le \EE\!\left[\max_{1\le i\le N}\bigl|\zeta_{H_N}^{(i)}\bigr|^p\right]
    \le N\,\EE[|\zeta_{H_N}|^p]\,.
\end{equation*}
Split $[0,H_N]$ into $\lceil H_N\rceil$ equal subintervals. By convexity and stationarity of the increments,
\begin{equation*}
    \EE[|\zeta_{H_N}|^p]
    \le \lceil H_N\rceil^p\sup_{0\le t\le1}\EE[|\zeta_t|^p]
    \le C_p H_N^p\,.
\end{equation*}
Together with \eqref{v_Low}, \eqref{eq_bad_event_holder} and \eqref{eq_bad_event}, this yields that 
\begin{equation}\label{eq_Y1}
   \frac{(\log N)^{\alpha}}{\mathscr L(\log N)} v_N^{\mathrm{BLP}}
\ge -(1+\varepsilon_1)C^*-\frac{(\log N)^{\alpha}}{\mathscr L(\log N)} C_p^{1/p}N^{1/p}H_N  e^{-(1-1/p)N^\lambda} .
\end{equation}
Since $H_N=(\log N)^{1+\alpha+o(1)}$, we conclude the proof by letting $N\to\infty$ and then $\varepsilon_1\downarrow0$.
\end{proof}

 Combining Propositions  \ref{thm:exist}, \ref{thm_up} and \ref{thm_low}, we conclude this section with the following conclusion.

\begin{theorem}\label{v_finite}
For an $N$-BLP $\Xs^N$ with characteristics $(\sigma^2,a,\Lambda)$ and
initial state $\Xs_0^N=N\delta_0$, under~\eqref{eq:intro-construction}, \eqref{eq:assumption-kill} and Assumptions~\ref{Assum:supercritical}, \ref{Assum:boundary}, \ref{Assum:stable},  \ref{ass_int} and \ref{Assum:levy_pth_mom}, there exists
$v_N^{\mathrm{BLP}}\in\mathbb R$ such that
\begin{equation}
	\lim_{t\to \infty}\frac{M(\Xs_t^N)}{t}=	\lim_{t\to \infty}\frac{L(\Xs_t^N)}{t}=v_N^{\mathrm{BLP}} \qquad\text{almost surely and in }L^1.
\end{equation}

As $N\to \infty$,
\begin{equation}
	v_N^{\mathrm{BLP}}\sim -C^*\frac{\mathscr L(\log N)}{(\log N)^{\alpha}},
\end{equation}
where $C^*$ is defined in \eqref{eqn:def_C_star}.
\end{theorem}

\begin{remark}\label{rem:general-theta}
We can  restate our main theorem without imposing
Assumption~\ref{Assum:boundary} on the original process.
Fix~$\theta>0$ satisfying~\eqref{eq:intro-exponential} and suppose that
Theorem~\ref{v_finite} applies after the change of coordinates
$X'_u(t)=\theta X_u(t)-t\kappa(\theta)$.
Let~$\xi$ be the spine associated with~$W_\theta$ and define
$\mathscr{L}_\theta$, $c_t$ and~$C^*$ for the process
$(\xi_t-t\kappa(\theta)/\theta)_{t\ge0}$
as in~\eqref{eqn:def_L}--\eqref{eqn:def_C_star}.
Then
\begin{equation}\label{eqn:main_trans_NBLP}
    v_N^{\mathrm{BLP}}-\frac{\kappa(\theta)}{\theta}
    \sim -\theta^{\alpha-1}C^*   \frac{\mathscr{L}_\theta(\log N)}{(\log N)^\alpha},
    \qquad N\to\infty.
\end{equation}
Indeed, in the new coordinates the spine is~$\bigl(\theta\xi_t-t\kappa(\theta)\bigr)_{t\ge0}$, so normalizing it by~$\theta c_t$ leaves the limiting  process $D$ and hence~$C^*$ unchanged. By~\eqref{eqn:def_L}, the corresponding slowly varying function is~$\theta^\alpha\mathscr{L}_\theta(x/\theta)\sim\theta^\alpha\mathscr{L}_\theta(x)$. The asymptotic velocity of the $N$-BLP becomes
$\theta\bigl(v_N^{\mathrm{BLP}}-\kappa(\theta)/\theta\bigr)$,
so \eqref{eqn:main_trans_NBLP} follows from Theorem~\ref{v_finite}
after division by~$\theta$.

\end{remark}

\appendix
\section{Appendix}\label{sec:appendix}
\subsection{Proof of Proposition~\ref{prop:finite-rate-monotonicity}}\label{sec:rec_cons}

We now give a construction suited to the couplings in Proposition~\ref{prop:finite-rate-monotonicity}. Take $N$
independent copies $\zeta^1,\ldots,\zeta^N$
of $\zeta$. At time~$0$ and after reproduction and
selection at each update, we list the particles from
right to left. The $i$th particle on this list follows
the increments of~$\zeta^i$ until the next update.

To use this construction to couple systems with different initial states or truncation levels $b$,
we introduce an auxiliary level $c\ge b$ to determine the common
update times, thus these different
systems can use the
same decorated L\'evy processes and update times.

Although Proposition~\ref{prop:finite-rate-monotonicity} is stated
for initial states in~$\Pc_N$, we give the construction
below for all~$\xs\in\Pc_{\le N}$.
This allows us to use the same  argument to establish the required  coupling in the proof of
Proposition~\ref{prop:eg_NBBM}, where the lower system starts
from a single particle.

\emph{The common decorated L\'evy processes and the update times.}
Take $N$ independent copies $(B^i,\Delta^i)$, $1\le i\le N$, of
the Brownian motion and Poisson random measure in
Section~\ref{sec:construct_N,b_BLP}, and construct $\zeta^i$ from each
pair by the formula there. In particular, the jumps of $\zeta^i$
and the births associated with index $i$ are specified by the same
$\Delta^i$.
Let $(\Fc_t^{B,\Delta})$ be the completed right-continuous
augmentation of the filtration
\[
    \sigma\!\left(
      B_s^i,\ \Delta^i((0,s]\times A):
      1\le i\le N,\ 0\le s\le t,
      \ A\subseteq\Pc\text{ Borel},\ \Lambda(A)<\infty
    \right).
\]

Fix $0<b\le c<\infty$ and set
\[
    A_c:=\{\mathbf z\in\Pc:z_2\ge-c\},
    \qquad \Lambda(A_c)=\lambda_c<\infty.
\]
Starting from $T_0=0$, define by induction a sequence of $(\mathcal{F}_t^{B,\Delta})$-stopping times $(T_n ,n\ge 0)$: whenever $T_n<\infty$, 
\begin{equation}\label{eq:recursive-NBLP-clock}
    T_{n+1}:=\inf\left\{t>T_n:
       \sum_{i=1}^N\Delta^i((T_n,t]\times A_c)>0
    \right\},
\end{equation}
with $\inf\varnothing=\infty$.
\footnote{Formally, the definition of $T_n$ involves all $N$ Poisson random
measures, even when fewer than $N$ particles are alive. However, as we shall see in \eqref{eq:recursive-NBLP-candidates}, a mark corresponding to an inactive index does not trigger an update of
the system.}

\emph{Motion between updates.}
Start from $\overline{\Xs}^{N,(b)}_0=\xs\in\Pc_{\le N}$ and suppose that
\[
    \overline{\Xs}^{N,(b)}_{T_n}=\ys^{(n)}
    =(y_1^{(n)},\ldots,y_{m_n}^{(n)},-\infty,\ldots),
    \qquad T_n<\infty.
\]
For $1\le i\le m_n$, put
\[
    p_i^{(n)}(t):=y_i^{(n)}+\zeta_t^i-\zeta_{T_n}^i,
    \qquad t\ge T_n,
\]
and set
\begin{equation}\label{eq:recursive-NBLP-motion}
    \overline{\Xs}^{N,(b)}_t:=\sum_{i=1}^{m_n}\delta_{p_i^{(n)}(t)},
    \qquad T_n\le t<T_{n+1}.
\end{equation}
The index $i$ is the rank at $T_n$. Throughout this interval, that
particle continues to use $(\zeta^i,\Delta^i)$ even if its rank
changes. If $T_{n+1}=\infty$, this defines the rest of the path.

\emph{Reproduction and selection.}
At $T_{n+1}<\infty$, let $I$ and $\mathbf z\in A_c$ be the
almost surely unique index and mark such that $(T_{n+1},\mathbf z)$
is an atom of $\Delta^I$. Define the point measure of all particles
available for selection by
\begin{equation}\label{eq:recursive-NBLP-candidates}  C_{n+1}:=\sum_{i=1}^{m_n}\delta_{p_i^{(n)}(T_{n+1})}
      + \ind{I\le m_n} 
       \sum_{j\ge2} \ind{z_j\ge-b}
       \delta_{p_I^{(n)}(T_{n+1}-)+z_j}.
\end{equation}
The first sum records all existing particles after their jumps at
$T_{n+1}$. The second records children born from the particle with index
$I$, relative to its position just before $T_{n+1}$. It is empty if
$I>m_n$ or $z_2<-b$. The parent's jump $z_1$ is already included
in $p_I^{(n)}(T_{n+1})$ when $I\le m_n$.

Set
\begin{equation}\label{eq:recursive-NBLP-selection}
    \overline{\Xs}_{T_{n+1}}^{N,(b)}=\ys^{(n+1)}:=\operatorname{Top}_N(C_{n+1}),
    \qquad m_{n+1}:=\min\{N,C_{n+1}(\RR)\},
\end{equation}
where $\operatorname{Top}_N(C_{n+1})$ is the point measure of
the $m_{n+1}$ rightmost particles in~$C_{n+1}$.
We then reindex the retained particles from right to left
and repeat the construction. In the next interval, the particle of rank $i$ at
$T_{n+1}$ uses $(\zeta^i,\Delta^i)$ after $T_{n+1}$.
This rule applies at every $T_{n+1}$, including when no child
survives selection or $I>m_n$.

\begin{proposition}
\label{prop:finite-rate-recursion}
For every $0<b\le c<\infty$ and $\xs\in\Pc_N$, the process $\overline{\Xs}^{N,(b)}$ starting from $\overline{\Xs}^{N,(b)}_0=\xs$ has the law of the $(N,b)$-BLP
 of Section~\ref{sec:construct_N,b_BLP}. Consequently, the law of $\overline{\Xs}^{N,(b)}$ does not depend on $c\ge b$.

\end{proposition}

\begin{proof}

Fix $0<b\le c<\infty$.
If $\lambda_c=0$, then both
constructions give independent copies of $\zeta$ started
from the initial particle positions.
Assume henceforth that $\lambda_c>0$.

In the construction of
Section~\ref{sec:construct_N,b_BLP}, introduce observation times
$\widehat T_n$ as follows.
Set $\widehat T_0=0$. For $u\in\Uc$, denote by $\Delta^{(u)}$ the Poisson random
measure used to construct $(\zeta^u,\eta^u)$.
After $\widehat T_n$, define
\[
    \widehat T_{n+1}
    :=
    \inf\bigg\{
      t>\widehat T_n:
      \sum_{u\in\Uc_{\widehat T_n}^{N,(b)}}
      \Delta^{(u)}\!\left(
        (\widehat T_n-b_u,t-b_u]\times A_c
      \right)>0
    \bigg\},
\]
Since $\{\mathbf z:z_2\ge-b\}\subseteq A_c$, every level-$b$
birth occurs at an observation time.
Adding these observations does not change $\Xs^{N,(b)}$.

We prove by induction that
\[
    \left(
      T_n,\,
      \bigl(\overline{\Xs}^{N,(b)}_{t\wedge T_n}\bigr)_{t\ge0}
    \right)
    \overset d=
    \left(
      \widehat T_n,\,
      \bigl(\Xs^{N,(b)}_{t\wedge\widehat T_n}\bigr)_{t\ge0}
    \right).
\]
The assertion is immediate for $n=0$.
Suppose that the assertion holds at step $n$.
For the recursive construction, write
\[
    \Delta_n^i((0,s]\times A)
    :=\Delta^i((T_n,T_n+s]\times A),
    \qquad s\ge0,\qquad \forall \text{ Borel }A\subseteq\Pc
\]
In the recursive construction, the strong Markov property of $(B^i,\Delta^i)_{i=1}^N$
gives
\begin{equation}\label{eqn:cou_rec}
    \mathcal L\!\left(
      \bigl(
        \zeta^i_{T_n+\cdot}-\zeta^i_{T_n},
        \Delta_n^i
      \bigr)_{i=1}^N
      \,\middle|\,\Fc_{T_n}^{B,\Delta}
    \right)
    =
    \mathcal L\!\left(
      (\zeta^i,\Delta^i)_{i=1}^N
    \right).
\end{equation}

For the construction in Section~\ref{sec:construct_N,b_BLP},
write $\Uc_{\widehat T_n}^{N,(b)}=\{u_1,\ldots,u_N\}$,
listed by decreasing position at $\widehat T_n$. 
For $1\le i\le N$, define
\[
    \widehat\Delta_n^i((0,s]\times A)
    :=
    \Delta^{(u_i)}\bigl(
      (\widehat T_n-b_{u_i},\widehat T_n-b_{u_i}+s]
      \times A
    \bigr),
    \qquad s\ge0,\quad A\subseteq\Pc\text{ Borel}.
\]
Recall the filtration $(\Fc_t^\Uc)_{t\ge0}$ from
\eqref{eq:F^U}.\ Since $\widehat T_n$ is an $(\Fc_t^\Uc)$-stopping time
and $(u_1,\ldots,u_N)$ is
$\Fc_{\widehat T_n}^\Uc$-measurable,
the joint strong Markov property of the underlying
L\'evy processes and Poisson random measures gives
\begin{equation}\label{eqn:cou_tree}
    \mathcal L\!\left(
      \left(
        \zeta^{u_i}_{\widehat T_n-b_{u_i}+\cdot}
        -\zeta^{u_i}_{\widehat T_n-b_{u_i}},
        \widehat\Delta_n^i
      \right)_{i=1}^N
      \,\middle|\,\Fc_{\widehat T_n}^\Uc
    \right)
    =
    \mathcal L\!\left(
      (\zeta^i,\Delta^i)_{i=1}^N
    \right).
\end{equation}

By the induction hypothesis, we can couple the two constructions
so that
\[
    T_n=\widehat T_n,
    \qquad
    \overline{\Xs}^{N,(b)}_{t\wedge T_n}
    =
    \Xs^{N,(b)}_{t\wedge\widehat T_n},
    \qquad t\ge0.
\]
For the next interval, for each $1\le i\le N$, pair the particles of rank $i$
at $T_n=\widehat T_n$ in the two constructions. Since \eqref{eqn:cou_rec} and \eqref{eqn:cou_tree} hold, we can
use common L\'evy increments and Poisson random
measures to construct both systems up to and including
$T_{n+1}$.
 Then
\[
    T_{n+1}=\widehat T_{n+1}
    =
    T_n+\inf\left\{
      s>0:
      \sum_{i=1}^N\Delta_n^i((0,s]\times A_c)>0
    \right\}.
\]
Both constructions use the same starting positions
and the same index and mark at $T_{n+1}$.
Consequently,
\eqref{eq:recursive-NBLP-motion}--%
\eqref{eq:recursive-NBLP-selection} give
\[
    \overline{\Xs}^{N,(b)}_t
    =
    \Xs^{N,(b)}_t
    =
    \begin{cases}
      \displaystyle
      \sum_{i=1}^N\delta_{p_i^{(n)}(t)},
        & T_n\le t<T_{n+1},\\[6pt]
      \operatorname{Top}_N(C_{n+1}),
        & t=T_{n+1}.
    \end{cases}
\]
Thus, under this coupling, the stopping times and stopped
paths also agree at step $n+1$, proving the induction
assertion.

Note that
both $T_n$ and $\widehat T_n$ tend to infinity almost surely.
Letting $n\to\infty$ in the stopped-path laws proves
$\overline{\Xs}^{N,(b)}
    \overset d=
    \Xs^{N,(b)}.$
In particular, this path law does not depend on $c$.
\end{proof}

\begin{proof}[Proof of Proposition~\ref{prop:finite-rate-monotonicity}]
    (i)  Using the recursion
\eqref{eq:recursive-NBLP-clock}--\eqref{eq:recursive-NBLP-selection}
with~$c=b'$, we construct both systems on a common probability
space from the same family~$(B^i,\Delta^i)_{i=1}^N$.
Proposition~\ref{prop:finite-rate-recursion}
gives the required marginal laws.
It remains to show that, under this coupling, almost surely,
\begin{equation*}
    \Xs_t^{N,(b)}\prec\widetilde{\Xs}_t^{N,(b')}
    \qquad\text{for every }t\ge0.
\end{equation*}
We prove this by induction over the common update times
$(T_n)_{n\ge0}$.

For $T_0=0$ we have $\Xs_0^{N,(b)}=\xs\prec\ys=\widetilde{\Xs}_0^{N,(b')}$.
Suppose that 
\begin{equation*}
    \Xs_t^{N,(b)}\prec\widetilde{\Xs}_t^{N,(b')}
    \qquad\text{for every } 0\le t \le T_n.
\end{equation*}
Write~$X_i(T_n)$ and~$\widetilde X_i(T_n)$
for the $i$-th largest positions in the two systems at~$T_n$. Hence
\begin{equation*}
    X_i(T_n)\le\widetilde X_i(T_n)\,,
    \qquad 1\le i\le N\,.
\end{equation*}
By~\eqref{eq:recursive-NBLP-motion}, the two particles of rank~$i$
at~$T_n$ use the same increments until the next update. Thus for~$T_n\le t<T_{n+1}$,
\begin{equation*}
    X_i(T_n)+\zeta_t^i-\zeta_{T_n}^i
    \le \widetilde X_i(T_n)+\zeta_t^i-\zeta_{T_n}^i\,,
    \qquad 1\le i\le N\,.
\end{equation*}
Therefore, 
$\Xs_t^{N,(b)}\prec\widetilde{\Xs}_t^{N,(b')}$
throughout the interval $[T_n, T_{n+1})$.

Suppose that~$T_{n+1}<\infty$. Now we aim to prove $\Xs_{T_{n+1}}^{N,(b)}\prec\widetilde{\Xs}_{T_{n+1}}^{N,(b')}$. We prove this by showing that the candidates (see \eqref{eq:recursive-NBLP-candidates}) in both systems are ordered.

Let~$I$ and~$\mathbf{z}\in A_{b'}$ be the index and mark
of the atom triggering the common update at~$T_{n+1}$.
We compare the existing particles and the newborns
in~\eqref{eq:recursive-NBLP-candidates} separately.

For the existing particles, taking left limits in the
preceding inequality shows that each pair formed at~$T_n$
is still ordered just before~$T_{n+1}$.
At~$T_{n+1}$, both particles in pair~$I$ move by~$z_1$,
while all other existing particles stay in place.
Thus the order within each pair is preserved.

For the children, $b\le b'$ gives
\begin{equation*}
    \{j\ge2:z_j\ge-b\}
    \subseteq\{j\ge2:z_j\ge-b'\}\,.
\end{equation*}
For each~$j$ in the first set, the two children are born at displacement~$z_j$
from their respective parents' positions just before the update. Thus
\begin{equation*}
    X_I(T_n)+\zeta_{T_{n+1}-}^I-\zeta_{T_n}^I+z_j
    \le \widetilde X_I(T_n)+\zeta_{T_{n+1}-}^I-\zeta_{T_n}^I+z_j\,.
\end{equation*}
The candidates are thus ordered within each pair, and only the
level-$b'$ system can have unpaired candidates.
Therefore, retaining the~$N$ rightmost
candidates in each system as in~\eqref{eq:recursive-NBLP-selection} gives
\begin{equation*}
    \Xs_{T_{n+1}}^{N,(b)}\prec\widetilde{\Xs}_{T_{n+1}}^{N,(b')}\,.
\end{equation*}
This completes the induction step.

(ii) We construct both systems on a common probability
space from the same family~$(B^i,\Delta^i)_{i=1}^N$:
\begin{itemize}
    \item We construct $\Xs^{N,(b)}$ using the recursion
\eqref{eq:recursive-NBLP-clock}--\eqref{eq:recursive-NBLP-selection}
with~$c=b$.
\item In the lower system, we define the displacements
    $\zeta^{(1)},\ldots,\zeta^{(N)}$ recursively using the same
    update times~$T_n$. Set~$\zeta_0^{(i)}=0$ for all~$i$.

    At each finite~$T_n$, rank the particles from right to left
    according to their positions~$x_i+\zeta_{T_n}^{(i)}$. Order particles at the same position by increasing label. Let~$\pi_n(i)$ be the rank of particle~$i$.
    For each finite~$t$ with~$T_n<t\le T_{n+1}$, set
    \begin{equation*}
        \zeta_t^{(i)}
        :=\zeta_{T_n}^{(i)}
          +\zeta_t^{\pi_n(i)}-\zeta_{T_n}^{\pi_n(i)}\,,
        \qquad 1\le i\le N\,.
    \end{equation*}
\end{itemize}
By the strong Markov property of~$(B^i,\Delta^i)_{i=1}^N$
at the successive update times, the processes
$\zeta^{(1)},\ldots,\zeta^{(N)}$  are independent
copies of the selected L\'evy process started from~$0$.

In both systems the particle of rank~$j$ at~$T_n$ uses the increments
of~$\zeta^j$ up to the next update.
Since only~$\Xs^{N,(b)}$ produces children, the same argument
in~\textup{(i)} gives, almost surely,
\begin{equation*}
    \sum_{i=1}^N\delta_{x_i+\zeta_t^{(i)}}\prec\Xs_t^{N,(b)}
    \qquad\text{for every }t\ge0\,.
\end{equation*}

\end{proof}

\section*{Acknowledgements}
This work was initiated in 2024 thanks to a discussion with Bastien Mallein. The authors are grateful to him for this initial exchange and for several subsequent stimulating discussions at various stages of the project. We also thank \'Eric Brunet for pointing out the exponential model in \cite{BDMM07} to us.
\section*{Funding}
This work is supported by the National Key R\&D Program of China (2022YFA 1006500), the National Natural Science Foundation of China (Grant Nos.\ 12288201, 12631006, and 12301169), and CAS Scholarship.
\section*{Statement on AI use}
We began this research in 2024 and conducted it without
any AI assistance until June 2026. By that time, the
mathematical framework, the main ideas and the overall
structure of the paper were already in place, and the
proofs of the main results were largely complete.

Since June 2026, we have used ChatGPT (OpenAI) primarily
to assist us in reviewing the existing proofs, identifying
potential gaps and checking individual derivations.
We have also used it to assist with the
revision of the manuscript.

We take full responsibility for the mathematical correctness
and the entire content of this paper.
	\bibliographystyle{abbrv} \bibliography{biblio}
	
\end{document}